\documentclass[reqno,11pt,letterpaper]{amsart}
\usepackage[letterpaper,textwidth=6.0in,textheight=8.8in,centering]{geometry}
\usepackage{amsmath,amssymb,amsthm,mathtools,bm,mathrsfs}
\usepackage[T1]{fontenc}
\usepackage{lmodern}
\usepackage{xcolor}
\usepackage[numbers,sort&compress]{natbib}
\usepackage[colorlinks=true,linkcolor=.,citecolor=.,urlcolor=.]{hyperref}
\newtheorem{theorem}{Theorem}[section]
\newtheorem{lemma}[theorem]{Lemma}
\newtheorem{proposition}[theorem]{Proposition}
\newtheorem{corollary}[theorem]{Corollary}
\theoremstyle{remark}\newtheorem{remark}[theorem]{Remark}
\numberwithin{equation}{section}
\newcommand{\eps}{\varepsilon}
\newcommand{\brho}{\bar\rho}
\newcommand{\bc}{\bar c}
\newcommand{\bU}{\bar U}
\newcommand{\bp}{\bar p}
\newcommand{\bA}{\bar A}
\newcommand{\bB}{\bar B}
\newcommand{\bM}{\bar M}
\newcommand{\dd}{\,\mathrm d}
\newcommand{\norm}[2]{\left\|#1\right\|_{#2}}
\DeclareMathOperator{\diag}{diag}

\DeclareMathOperator{\curl}{curl}

\newcommand{\lra}[1]{\left\langle #1 \right\rangle}
\newcommand{\lrb}[1]{\left( #1 \right)}

\def\p{\partial}

\def\ga{\gamma}
\def\Ga{\Gamma}

\def\th{\theta}
\def\al{\alpha}

\def\de{\delta}
\def\la{\lambda}

\def\vphi{\varphi}
\def\Om{\Omega}
\def\Si{\Sigma}

\newcommand{\ml}[1]{\mathcal{#1}}
\newcommand{\mb}[1]{\mathbb{#1}}
\newcommand{\mr}[1]{\mathscr{#1}}
\newcommand{\mk}[1]{\mathfrak{#1}}
\def\n{\bm{n}}
\def\x{\bm{x}}

\def\u{\bm{u}}

\def\dB{\dot{B}}

\title[Three-dimensional transonic spiral flows]
{Three-dimensional smooth transonic spiral flows with nontrivial vorticity in annular cylinders}
\author[S.K. Weng]{Shangkun Weng}
\address[Shangkun Weng]{\newline School of Mathematics and Statistics,
Wuhan University, Wuhan, Hubei 430072, People's Republic of China}
\email{skweng@whu.edu.cn}

\author[W.G. Yang]{Wengang Yang\textsuperscript{*}}
\address[Wengang Yang]{\newline School of Mathematics and Statistics, Hubei Key Laboratory of Mathematics \& Intelligent Computation and Interdisciplinary Sciences, Wuhan University of Technology, Wuhan, Hubei 430070, People's Republic of China.}
\email{yangwg@whut.edu.cn}
\thanks{\textsuperscript{*}Corresponding author: Wengang Yang.
	Email: \href{mailto:yangwg@whut.edu.cn}{yangwg@whut.edu.cn}.}

\begin{document}
\raggedbottom
\begin{abstract}
We establish the existence and uniqueness of smooth transonic
spiral flows with nontrivial vorticity for the three-dimensional steady full Euler equations in annular cylinders. The key ingredient of the analysis is a coercive energy estimate for the coupled first-order system across the sonic cylinder. This is achieved by exploiting the underlying structure of the system and constructing a suitable radial weight for the system as a whole.
Combined with tangential estimates and the recovery of radial
derivatives, this yields the existence and uniqueness of solutions
in $H^4$ with a unique nearby sonic surface. The velocity crosses
the sonic surface obliquely at every point.
%The velocity crosses the sonic surface obliquely, and the surface has negative Gaussian curvature somewhere if it varies in the axial direction.
The method developed in this paper also applies to prescribed exit
pressure and a class of oblique exit velocity boundary conditions.
For certain oblique exit velocity conditions, the linearized
problem is shown to be ill-posed, thereby ruling out a
corresponding nonlinear structural stability result.
\end{abstract}
\date{}
\maketitle

\section{Introduction and main results}
The three-dimensional steady full Euler equations in Cartesian coordinates are
\begin{equation}\label{eq:euler-cart}
\begin{cases}
 \nabla\cdot(\rho\u)=0,\\
 \nabla\cdot(\rho\u\otimes\u)+\nabla p=0,\\
 \nabla\cdot\lrb{(E+p)\u}=0.
\end{cases}
\end{equation}
Here $\u=(u_1,u_2,u_3)$ is the velocity, $\rho>0$ is the density,
$p>0$ is the pressure, and $E$ is the total energy per unit volume. For a polytropic gas, the constitutive relations are
\begin{equation}\label{eq:const}
 p=A\rho^{\ga},\quad
 e=\frac{p}{(\ga-1)\rho},\quad
 E=\rho\lrb{\frac12|\u|^2+e},
\end{equation}
where $e$ is the specific internal energy, $\ga>1$ is the adiabatic
exponent, and $A>0$ is the entropy parameter.  

The local sound speed is $c=\sqrt{\ga p/\rho}$, and the Bernoulli function $B$ is given by
\begin{equation*}
 B=\frac{E+p}{\rho}
   =\frac12|\u|^2+\frac{\ga p}{(\ga-1)\rho}.
\end{equation*}

The Mach number $M\ge0$ is defined by
\begin{equation}\label{eq:mach}
 M^2=\frac{|\u|^2}{c^2}.
\end{equation}
The flow is subsonic, sonic, or supersonic when $M<1$, $M=1$, or
$M>1$, respectively.

In this paper, we study the existence, uniqueness, and structural stability
of smooth transonic spiral flows under general three-dimensional boundary
perturbations, including the location and regularity of the perturbed
sonic surface.
The background flows move inward through a cylindrical annulus, have
nonzero azimuthal velocity, and pass from subsonic to supersonic while
remaining radially subsonic. The domain and boundary conditions are
specified below.

\subsection{Problem presentation in cylindrical coordinates}
We formulate the boundary value problem in the annular cylinder and specify the radial background flow.
Let $r_0$ and $r_1$, with $0<r_0<r_1$, be the inner and outer radii,
and let $L>0$ be the axial period. The physical domain is the annular
cylinder
\[
 r_0<\sqrt{x_1^2+x_2^2}<r_1,
\]
with $x_3$ identified modulo $L$. Introduce cylindrical coordinates by
\begin{equation}\label{eq:cyl-coord}
 x_1=r\cos\th,\qquad x_2=r\sin\th,\qquad  x_3=x_3,
\end{equation}
the domain is written as
\begin{equation}\label{eq:dom}
 \Om=(r_0,r_1)\times\Si,\qquad
 \Si=\mb T_{2\pi}\times\mb T_L,
\end{equation}
where $\mb T_\ell=\mb R/(\ell\mb Z)$ denotes the one-dimensional
torus of period $\ell>0$. The two boundary cylinders are
\begin{equation}\label{eq:bc-cyl}
 \Ga_j=\{r=r_j\}\times\Si,\qquad j=0,1.
\end{equation}

%The orthonormal cylindrical frame consists of the radial, azimuthal,
%and axial unit vectors
%\begin{equation}\label{eq:cyl-frame}
% \bm e_r=(\cos\th,\sin\th,0),\quad
% \bm e_\th=(-\sin\th,\cos\th,0),\quad
% \bm e_3=(0,0,1).
%\end{equation}
We decompose the velocity as
\begin{equation}\label{eq:vel}
 \u=U_1\bm e_r+U_2\bm e_\th+U_3\bm e_3,
\end{equation}
where $U_1$, $U_2$, and $U_3$ are its radial, azimuthal, and axial
components, respectively. The unknown state is
\begin{equation}\label{eq:state-vec}
\ml U=(U_1,U_2,U_3,p,A)^T,
\end{equation}
where the superscript $T$ denotes transpose. We write $U_4=p$ and $U_5=A$. The density and Bernoulli function can be represented as 
\begin{align}
    \rho(\ml U)&=\lrb{\frac{U_4}{U_5}}^\frac{1}{\ga},\label{eq:rho}\\
B(\ml U)&=\frac{1}{2}\sum_{i=1}^{3}|U_i|^2+\frac{\ga}{\ga-1}U_4^\frac{\ga-1}{\ga}U_5^\frac{1}{\ga}.\label{eq:bern}
\end{align}

The steady Euler equations
\eqref{eq:euler-cart} for smooth positive states in cylindrical coordinates are

\begin{equation}\label{eq:euler}
\begin{cases}
 \displaystyle
 \left(U_1\p_r+\frac{1}{r}\,U_2\p_\th+U_3\p_3\right)U_1
       +\frac{1}{\rho}\p_rp-\frac{1}{r}\,U_2^2=0,\\[1mm]
 \displaystyle
 \left(U_1\p_r+\frac{1}{r}\,U_2\p_\th+U_3\p_3\right)U_2
       +\frac{1}{r\rho}\p_\th p+\frac{1}{r}\,U_1U_2=0,\\[1mm]
 \displaystyle
 \left(U_1\p_r+\frac{1}{r}\,U_2\p_\th+U_3\p_3\right)U_3
       +\frac{1}{\rho}\p_3p=0,\\[1mm]
 \displaystyle
 \left(U_1\p_r+\frac{1}{r}\,U_2\p_\th+U_3\p_3\right)p
       +\rho c^2\left(\p_rU_1+\frac{1}{r}\,U_1
             +\frac{1}{r}\p_\th U_2+\p_3U_3\right)=0,\\[1mm]
 \displaystyle
 \left(U_1\p_r+\frac{1}{r}\,U_2\p_\th+U_3\p_3\right)A=0.
\end{cases}
\end{equation}

Smooth radial transonic flows moving inward, of the form
\begin{equation}\label{eq:bg-state-intro}
 \bar{\ml U}(r)=(\bU_1(r),\bU_2(r),0,\bp(r),\bA)^T,
\end{equation}
have been constructed in \cite{WengXinYuan2021a}; see also
Proposition~1.1 of \cite{WengXinYuan2021b}. An overbar denotes evaluation at this background flow. We record its properties below. 

\begin{lemma}\label{lem:bg}
Let $\bar{\ml U}$ be a smooth radial solution of \eqref{eq:euler}
for $r_0\le r\le r_1$, with $\bU_3=0$, such that
\begin{equation}\label{eq:bg-pos}
 \bU_1(r)<0,\quad \bU_2(r)\ne0,\quad
 \brho(r)>0,\quad
 \bA>0.
\end{equation}
Assume that
\begin{equation}\label{eq:bg-rad}
 \bc^2(r)-\bU_1^2(r)>0\qquad(r_0\le r\le r_1),
\end{equation}
and that its total Mach number satisfies
\begin{equation}\label{eq:bg-trans}
 \bM^2(r_0)>1>\bM^2(r_1).
\end{equation}
Then $\bA$ and $\bB$ are constant, and
\begin{align}
 \frac{\brho'}{\brho}
   &=\frac1r\frac{1}{\bc^2-\bU_1^2}\,\left(\bU_1^2+\bU_2^2\right)>0,\label{eq:bg-rho}\\
 \bU_1'&=-\bU_1\left(\frac{1}{r}+\frac{\brho'}{\brho}\right),\label{eq:bg-U1}\\
 \bU_2'&=-\frac{1}{r}\,\bU_2,\label{eq:bg-U2}
\end{align}
Moreover,
\begin{equation}\label{eq:bg-mach}
 (\bM^2)'=-\frac{\brho'}{\brho}
                 \bigl(2+(\ga-1)\bM^2\bigr)<0.
\end{equation}
Consequently, there is exactly one $\bar r_c\in(r_0,r_1)$ such that
$\bM^2(\bar r_c)=1$.
\end{lemma}

Let $\eps>0$ be the perturbation amplitude, and let
$U_1^0,U_2^1,U_3^1,A^1,B^1$ be prescribed real-valued periodic
functions on $\Si$. The superscripts $0$ and $1$ indicate data on
the exit $\Ga_0$ and the entrance $\Ga_1$, respectively.
We prescribe
\begin{equation}\label{eq:bc-exit}
 U_1(r_0,\th,x_3)=\bU_1(r_0)+\eps U_1^0(\th,x_3),
\end{equation}
and
\begin{equation}\label{eq:bc-in}
\begin{cases}
 U_2(r_1,\th,x_3)=\bU_2(r_1)+\eps U_2^1(\th,x_3),\\
 U_3(r_1,\th,x_3)=\eps U_3^1(\th,x_3),\\
 A(r_1,\th,x_3)=\bA+\eps A^1(\th,x_3),\\
 B(r_1,\th,x_3)=\bB+\eps B^1(\th,x_3).
\end{cases}
\end{equation}

We normalize the prescribed data by
\begin{equation}\label{eq:data-bnd}
 \norm{U_1^0}{H^4(\Si)}+
 \norm{(U_2^1,U_3^1,A^1,B^1)}{H^4(\Si)}\le1.
\end{equation}
For arbitrary fixed $H^4$ data, their norm is absorbed into $\eps$.

\subsection{Main results and comments}

We first state the main stability result and its extensions
to two other exit conditions. A complementary result for
certain oblique exit conditions is then given.

\begin{theorem}\label{thm:main}
Fix a background satisfying the assumptions of Lemma~\ref{lem:bg}.
There exist constants $\eps_*>0$, $\de_0>0$ and $C>0$, depending
only on the background, $\ga$ and the periodic domain, such that
the following holds. For data satisfying \eqref{eq:data-bnd} and
$0<\eps\le\eps_*$, the boundary value problem \eqref{eq:euler},
\eqref{eq:bc-exit}, \eqref{eq:bc-in} has a solution satisfying
\begin{equation}\label{eq:main-est}
 \norm{\ml U-\bar{\ml U}}{H^4(\Om)}
 +\sum_{j=0}^1
   \norm{(\ml U-\bar{\ml U})|_{\Ga_j}}{H^4(\Si)}
 \le C\eps.
\end{equation}
The solution has $p>0$, $A>0$ and $U_1<0$ on $\overline\Om$, and
\begin{equation}\label{eq:rad-sub}
 c^2-U_1^2>0\qquad\text{on }\overline\Om.
\end{equation}
It is unique among solutions of the same problem satisfying
\begin{equation}\label{eq:uniq-nbhd}
 \norm{\ml U-\bar{\ml U}}{H^4(\Om)}\le\de_0.
\end{equation}
Moreover, the sonic points of this solution form a unique
periodic surface
\begin{equation}\label{eq:son-graph-main}
 r=s(\th,x_3),
\end{equation}
where $s:\Si\to(r_0,r_1)$ satisfies
\begin{equation}\label{eq:son-est-main}
 \norm{s-\bar r_c}{C^{2,\al}(\Si)}\le C\eps,
 \qquad 0<\al<1/2,
\end{equation}
with $C$ possibly depending on $\al$.
The flow is supersonic for $r<s(\th,x_3)$ and subsonic for
$r>s(\th,x_3)$.
The velocity crosses the sonic surface obliquely at every point,
so all sonic points are nonexceptional.
\end{theorem}

\begin{remark}\label{rem:outward}
The inward-flow result in Theorem~\ref{thm:main} does not
cover the corresponding outward-flow case. For outward flows,
the fluid moves from the supersonic region near the inner
boundary to the subsonic region near the outer boundary,
so the acoustic part changes from hyperbolic to elliptic
along the flow direction. Moreover, the radial multiplier
used here does not yield a positive definite interior
energy form for outward flows, since the factor
$-\bU_1\brho'/\brho$ becomes negative when $\bU_1>0$,
while $\brho'/\brho>0$ by \eqref{eq:bg-rho}. The outward-flow case is therefore left for future study.
\end{remark}

Corollary~\ref{cor:exit-prs} replaces the prescribed exit velocity by
pressure, whereas Corollary~\ref{cor:obl-exit} extends the radial
velocity condition to an oblique velocity condition. We give their
proofs in Section~\ref{sec:oth-bc}.

\begin{corollary}[Prescribed exit pressure]\label{cor:exit-prs}
Under the background assumptions of Theorem~\ref{thm:main}, retain
\eqref{eq:bc-in}. Let $p^0$ be a prescribed real-valued periodic
pressure perturbation on $\Si$, and replace \eqref{eq:bc-exit} by
\begin{equation}\label{eq:prs-exit}
 p(r_0,\th,x_3)=\bp(r_0)+\eps p^0(\th,x_3).
\end{equation}
Suppose that
\begin{equation}\label{eq:prs-data-bnd}
 \norm{p^0}{H^4(\Si)}
 +\norm{(U_2^1,U_3^1,A^1,B^1)}{H^4(\Si)}\le1.
\end{equation}
For sufficiently small $\eps>0$, the conclusions of
Theorem~\ref{thm:main} hold for this boundary value problem.
\end{corollary}

For the second extension, define the signed component Mach numbers by
\begin{equation}\label{eq:cmp-mach}
 \bM_i(r)=\frac{1}{\bc(r)}\bU_i(r),\qquad i=1,2,
 \qquad \bM^2=\bM_1^2+\bM_2^2.
\end{equation}
\begin{corollary}[Prescribed oblique velocity at the exit]
\label{cor:obl-exit}
Under the background assumptions of Theorem~\ref{thm:main}, let
$l_2,l_3\in\mb R$ be constants satisfying
\begin{equation}\label{eq:obl-adm}
 \left.
 (1-\bM_1^2)
 \left\{\frac{1}{\bM_1^2+\bM_2^2}
             (\bM_1l_2-\bM_2)^2+l_3^2\right\}
 \right|_{r=r_0}<1.
\end{equation}
Retain \eqref{eq:bc-in} and replace \eqref{eq:bc-exit} by
\begin{equation}\label{eq:obl-exit}
 U_1+l_2U_2+l_3U_3
 =\bU_1(r_0)+l_2\bU_2(r_0)+\eps U_1^0
 \qquad\text{on }\Ga_0.
\end{equation}
For data satisfying \eqref{eq:data-bnd} and sufficiently small
$\eps>0$, the conclusions of Theorem~\ref{thm:main} hold.
The constants may also depend on $(l_2,l_3)$ and on the
strict margin in \eqref{eq:obl-adm}.
\end{corollary}

Condition~\eqref{eq:obl-adm} gives a sufficient range of
oblique coefficients for the structural stability result
in Corollary~\ref{cor:obl-exit}. Since the inequality is
strict at $(l_2,l_3)=(0,0)$, this range contains a neighborhood
of the radial velocity condition, where \eqref{eq:obl-exit}
reduces to \eqref{eq:bc-exit}.

For certain coefficients outside this range, however,
the linearized problem is ill-posed: uniqueness fails,
and there are arbitrarily small exit data for which no
solution exists. The following theorem shows that this
failure of linear solvability also rules out the
corresponding nonlinear structural stability.

\begin{theorem}\label{thm:oblique-instability}
Fix a background satisfying Lemma~\ref{lem:bg}. There exist
an inner radius $r_0$ in the supersonic region, a coefficient
$l_2\in\mb R$ with $l_3=0$ for which \eqref{eq:obl-adm} fails,
and a nonzero smooth periodic function $U_1^0$ satisfying
\[
 \norm{U_1^0}{H^4(\Si)}\le1,
\]
such that the following holds. There do not exist a constant
$C>0$, a sequence $\eps_n\downarrow0$, and solutions
$\ml U^{\eps_n}$ of \eqref{eq:euler}, \eqref{eq:bc-in} and
\eqref{eq:obl-exit}, with zero entrance perturbations and
exit perturbation $\eps_n U_1^0$, satisfying
\[
 \norm{\ml U^{\eps_n}-\bar{\ml U}}{H^4(\Om)}
 \le C\eps_n.
\]
\end{theorem}

%The failure of stability above occurs for certain oblique coefficients outside the admissible range. For the boundary conditions covered by Theorem~\ref{thm:main} and Corollaries~\ref{cor:exit-prs} and~\ref{cor:obl-exit}, the stability conclusions remain valid at higher regularity.

%\begin{remark}[Higher regularity]\label{rem:high-reg}
%For every fixed integer $m\ge4$, the conclusions of
%Theorem~\ref{thm:main} and Corollaries~\ref{cor:exit-prs}
%and~\ref{cor:obl-exit} hold with $H^4$ replaced by $H^m$, provided
%that the prescribed boundary perturbations are sufficiently small in $H^m(\Si)$. %
%More precisely, if their combined $H^m$ norm is normalized
%to be at most one, then
%\begin{equation}\label{eq:main-high-reg}
% \norm{\ml U-\bar{\ml U}}{H^m(\Om)}+\sum_{j=0}^1
% \norm{(\ml U-\bar{\ml U})|_{\Ga_j}}{H^m(\Si)}
% \le C\eps.
%\end{equation}
%The constant $C$ and the smallness threshold may also depend on $m$.
%The proof uses the same basic energy estimate, tangential differentiation and recovery of radial
%derivatives as the $H^4$ argument; see the end of Subsection~\ref{ss:lin-solv}. We use $H^4$ in the main statement because it suffices for the nonlinear construction and the $C^{2,\al}$ description of the sonic surface below.
%\end{remark}

\subsection{Overview}

The present problem is closely related to earlier studies of smooth
transonic flows, particularly spiral flows under symmetric perturbations.
We review these developments and explain the main difficulties and the
choice of our analytical approach.

\subsubsection{Historical background}
The existence and stability of smooth transonic flows are basic problems
in the theory of steady compressible fluids; see the classical works of
Courant and Friedrichs \cite{CF1948}, Bers \cite{Bers1958} and Morawetz \cite{Morawetz1956,Morawetz2004}.
Even for irrotational flows, the potential equation changes from elliptic
to hyperbolic type through a degenerate sonic set. Early studies of flows
past profiles concerned the critical Mach number and the occurrence of
sonic points \cite{GilbargShiffman1954,Bers1958}. In contrast to the
problem of transonic shocks, where the discontinuity is an unknown free
boundary (see, e.g., \cite{LiXinYin2013,FangXin2021,WengXin2026a}),
the problem considered here is to maintain a smooth transition under
perturbations of the boundary data.

%Morawetz \cite{Morawetz1956} showed that smooth transonic flows past profiles are in general unstable under perturbations of the profile in the supersonic region with the velocity at infinity fixed. This result illustrates the importance of both the flow configuration and the boundary conditions for a smooth sonic transition; see also the survey \cite{Morawetz2004}.

Xie and Xin \cite{XieXin2007,XieXin2010} constructed global subsonic
flows and obtained subsonic--sonic limits in infinitely long two-dimensional
and axisymmetric nozzles. Compensated compactness for two-dimensional
sonic--subsonic potential flows was established in
\cite{ChenDSW2007}, and a compactness framework for
multidimensional steady Euler flows, including rotational and
non-isentropic flows, was developed in \cite{ChenHW2016,ChenHWX2019}.
Beyond such limiting procedures, the regularity of the flow at the sonic
set and the structure of the set itself are important issues.
Wang and Xin \cite{WangXin2016} studied the geometry and degeneracy
of sonic curves. They also constructed smooth transonic flows of
Meyer type in de Laval nozzles with suitably flat throats
\cite{WangXin2019}. Further global smooth sonic--supersonic flows
in a class of critical nozzles were obtained by Wang
\cite{Wang2022}. These works reveal the close relation between
the geometry of a nozzle, the direction of the velocity at sonic
points, and the degeneracy of the governing equations. 

%Three-dimensional full Euler flows with nontrivial swirl were studied in \cite{DengWangXiang2018}, while steady Euler flows with large vorticity and characteristic discontinuities were considered in \cite{ChenHWX2019}.

For smooth rotational transonic flows, Weng and Xin \cite{WengXin2024} constructed smooth transonic flows with positive acceleration and nonzero vorticity in de Laval nozzles with strictly convex throat for a quasi two-dimensional
Euler model. External forces provide another way to produce
smooth transonic backgrounds. Weng and Xin
\cite{WengXin2026b} established the existence and uniqueness of
three-dimensional transonic irrotational flows and Beltrami flows with a
nonconstant proportionality factor in cylinders with arbitrary cross
sections. These works are based on estimates for a second-order equation of Keldysh type for irrotational flows and an enlarged deformation--curl system
for Beltrami flows. Smooth transonic transitions have also been studied for the
steady Euler--Poisson system \cite{BaeDuanXie2016,BaeDuanXie2025,BaePark2025,WeiMZZ2021}. 
% Bae, Duan and Xie \cite{} established multidimensional subsonic flows, while Wei et al. \cite{} constructed smooth transonic steady states for the semiconductor hydrodynamic model. Accelerating flows with transonic $C^1$-transitions were studied in \cite{}.
%Related three-dimensional supersonic flows with nonzero vorticity and quasi-one-dimensional stability results were obtained in \cite{}.

Spiral flows provide a different class of backgrounds for studying smooth
transonic transitions. Radially symmetric flows with nonzero angular
velocity were described by Courant and Friedrichs
\cite[Section~104]{CF1948}. Weng, Xin and Yuan
\cite{WengXinYuan2021a} classified steady compressible radially symmetric
flows with nonzero angular velocity in an annulus. Unlike the Meyer-type
flows in \cite{WangXin2019}, whose velocity is normal to the sonic curve
at the throat, these spiral backgrounds have a nonzero angular velocity
on the sonic cylinder. Thus all sonic points of the background are
nonexceptional, and the acoustic part exhibits a Tricomi-type degeneracy. For a simple
acoustic degeneracy, the distinction between Tricomi and Keldysh
types is whether the sonic surface is noncharacteristic or
characteristic for the second-order acoustic part. Related circulatory and spiral flows for steady Euler and Euler--Poisson systems have also been studied in annular and cylindrical domains \cite{ChenMeiZhang2023,CuiLi2011,GaoLiuShengJDE2026,LiaoTan2026,WengYangZhang2024}.

%Time-periodic global classical solutions for radially symmetric unsteady flows with nonzero angular velocity in an annulus were studied by Gao, Liu and Sheng \cite{GaoLiuShengJDE2026}.

The work most closely related to the present paper is that of Weng, Xin
and Yuan \cite{WengXinYuan2021b}. They established the existence and uniqueness
of smooth transonic spiral flows with nonzero vorticity and nonconstant entropy under cylindrical and axisymmetric
perturbations. The analysis is based on the deformation--curl decomposition and a suitable multiplier for the resulting Tricomi-type mixed equation, with the choice of boundary conditions playing an essential role
in the energy estimate. These results suggest the question of whether
both symmetry restrictions can be removed while still allowing nonconstant
entropy and Bernoulli data. This is the problem addressed in the present
paper. 
%The axial periodicity avoids the additional difficulties associated with the intersection of the entrance and exit with axial end walls, but the interactions between the two tangential directions and the coupling of all flow variables remain to be treated.

\subsubsection{Main mathematical challenges}
The main analytical challenges arise from the change of type in the
acoustic part and the coupling of the full three-dimensional Euler
system. The acoustic part exhibits a Tricomi-type degeneracy at the
sonic cylinder, thus a basic challenge is to establish a coercive estimate across the sonic surface.

%while the strict radial subsonicity of the background ensures that the radial coefficient matrix remains invertible throughout the annulus. This allows the radial derivatives to be recovered from the equations, but neither standard elliptic theory nor hyperbolic evolution theory in the radial direction applies to the whole problem.

A further difficulty arises from the coupling of the acoustic and transport
parts. The momentum equations in \eqref{eq:euler} imply the identity
\begin{equation}\label{eq:crocco}
 \u\times\curl\u
   =\nabla B-\frac{1}{\ga-1}\rho^{\ga-1}\nabla A.
\end{equation}
Here $\curl\u=\nabla\times\u$ is the vorticity. This identity determines
only the vorticity component perpendicular to the velocity and involves
first derivatives of the Bernoulli function and entropy. A decomposition
of the acoustic and transport parts thus requires additional control of the remaining vorticity
component and care in matching the regularity of the variables. In \cite{WengXinYuan2021b}, the stream function and
additional regularity near the subsonic entrance are used to deal with
this derivative issue; see Remarks~1.7 and~3.7 therein. Without symmetry,
the coupling in both tangential directions must be controlled without
loss of derivatives.

The energy estimate must also be compatible with the boundary conditions.
Different flow variables are prescribed at the entrance and exit, and the
remaining boundary traces must be controlled. The theory of symmetric
positive first-order systems established by Friedrichs \cite{Friedrichs1958}
provides a framework for treating the interior and boundary quadratic forms
together. There are many studies on its application to mixed-type
boundary value problems \cite{CaoHuangWang2015,CaoHanHuangWang2026,Kuzmin2002,LupoMP2007,LupoMP2015,Otway2012}. For the present Euler system, symmetry of the
principal matrices alone does not ensure a positive interior form, and
interior positivity does not guarantee the required signs of the boundary
forms. Both types of positivity must persist under small perturbations
of the background in order to close the nonlinear iteration.

\subsubsection{Strategy of the proof}\label{ss:strategy}
To handle the full three-dimensional coupling, we work directly with
the five first-order equations for velocity, pressure and entropy,
rather than deriving a separate second-order mixed-type equation and
recovering the other variables through transport systems. The Bernoulli
equation, a consequence of these equations, is also used in the energy
estimate. By symmetrizing the principal matrices at nearby states, the
derivatives in both tangential directions can be treated by integration
by parts in the same energy identity. This formulation avoids the need
to solve a separate vorticity problem.

The key step is to construct a matrix multiplier for the whole system
that gives a coercive estimate across the sonic surface and is compatible
with the boundary conditions. The radial weight is determined by the
quadratic form obtained by combining the energy identities of the momentum
and pressure equations. It cancels the unfavorable mixed term and gives
positive control of all three velocity components. The Bernoulli and
entropy equations then supply the additional positive terms needed to
control the full state. Thus the transport structure enters the construction
of the energy itself. The positivity of the interior form comes from the
inward motion, the radial density monotonicity and the strict radial
subsonicity of the background, rather than from the sign of
$\bc^2-\bU_1^2-\bU_2^2$. The basic estimate therefore does not degenerate
at the sonic cylinder. Together with the positivity of the boundary forms
on the corresponding homogeneous boundary spaces, this gives an $L^2$
estimate for the entire linearized system and its boundary traces. This argument relies on the inward direction of the background flow; the same multiplier does not yield a positive definite interior form for outward flows.

To close the nonlinear iteration without loss of derivatives, the basic
estimate is extended to the variable-coefficient linear problems. In
variables adapted to the prescribed boundary data, the principal matrices
remain symmetric and the positivity of the quadratic forms persists under
small perturbations. Tangential differentiation preserves the form of the
boundary conditions, and the radial derivatives are then recovered using
the invertibility of the radial coefficient matrix. This gives control of
all five unknowns in $H^4$ and closes the iteration by a contraction in
$L^2$. The boundary forms also allow the same analysis to be applied to
prescribed exit pressure and a class of oblique exit velocity conditions.
For certain other oblique conditions, the linearized problem is ill-posed
and the nonlinear stability estimate in the main theorem cannot hold.

%\subsection{Notation and organization}
%An overbar on a flow variable denotes its background value; in particular, $\brho$, $\bc$, $\bB$, and $\bM$ are its density, sound speed, Bernoulli function, and total Mach number. Unless otherwise stated, the background satisfies Lemma~\ref{lem:bg}. In particular, $\bA$ and $\bB$ are constant. Since $\bU_1<0$, $\Ga_1$ is the entrance and $\Ga_0$ is the exit.

%For each nonnegative integer $m$, $H^m(\Om)$ and $H^m(\Si)$ denote the periodic Sobolev spaces with square-integrable weak derivatives up to order $m$; $H^0=L^2$. For a nonnegative integer $k$ and $0<\al<1$, $C^{k,\al}$ denotes the H\"older space with derivatives of order $k$ that are $\al$-H\"older continuous, and $C^0$ denotes the space of continuous functions with the supremum norm. Norms of vector-valued functions use the Euclidean norm of the components; a vertical bar with a boundary subscript denotes restriction to that boundary, and $[f]_{r_0}^{r_1}$ denotes $f(r_1)-f(r_0)$. Integrals and norms use the coordinate measures $\dd r\dd\th\dd x_3$ in $\Om$ and $\dd\th\dd x_3$ on $\Si$; every factor $r$ from the physical volume measure is written explicitly. Since $r_0>0$, the physical and coordinate Sobolev norms are equivalent. The letter $C$ denotes a positive constant whose value may change from line to line. Its dependence is specified when necessary. We use $c_0,c_1,\ldots$ for fixed positive constants within an argument, and reserve $c$ for the sound speed.

The rest of the paper is organized as follows. Section~\ref{sec:basic}
formulates the linearized boundary value problem, calculates its
characteristic roots, and proves the basic energy estimate.
Section~\ref{sec:nonlinear} establishes the higher-order estimates and
solvability of the linear problem, constructs the nonlinear solution,
and studies the sonic surface. Section~\ref{sec:oth-bc} proves the
extensions to other exit conditions and establishes
Theorem~\ref{thm:oblique-instability} using linear counterexamples
and a limiting argument.

\section{Perturbation equations and the basic energy estimate}
\label{sec:basic}
We derive the perturbation equations and establish the $L^2$ estimate
\eqref{eq:bg-L2} for the linearization at the background flow.
The estimate controls the solution across the sonic cylinder and its
traces on both boundary cylinders.

\subsection{Derivation of the perturbation equations}
\label{ss:phy-lin}
To separate the linear part of \eqref{eq:euler} from the nonlinear
terms, write the perturbation in the physical variables as
\begin{equation}\label{eq:V-def}
 V=\ml U-\bar{\ml U}=(V_1,V_2,V_3,V_4,V_5)^T.
\end{equation}
Thus $V_1,V_2,V_3$ are the velocity perturbations, $V_4=p-\bp$,
and $V_5=A-\bA$. 

Let $e_i$ be the $i$th coordinate vector in $\mb R^3$ and $I_k$ the $k\times k$ identity matrix. The
coefficient matrices, with the equations ordered as momentum, pressure
and entropy, are
\begin{equation}\label{eq:phy-mat}
 \ml A_i(\ml U)=
 \begin{pmatrix}
 U_i I_3&\rho^{-1}e_i&0\\
 \rho c^2e_i^T&U_i&0\\
 0&0&U_i
 \end{pmatrix},
 \qquad i=1,2,3.
\end{equation}
For their background values we write
\begin{equation}\label{eq:phy-bg-mat}
 \bar{\ml A}_i(r)
 =\ml A_i(\bar{\ml U}(r)),
 \qquad i=1,2,3.
\end{equation}
Hence \eqref{eq:euler} reads
\begin{equation}\label{eq:phy-sys}
 \ml A_1(\ml U)\p_r\ml U
 +\frac{1}{r}\ml A_2(\ml U)\p_\th\ml U
 +\ml A_3(\ml U)\p_3\ml U
 +G(\ml U,r)=0,
\end{equation}
where
\begin{equation}\label{eq:phy-G}
 G(\ml U,r)=(
 -\frac{1}{r} U_2^2,
 \frac{1}{r} U_1U_2,
 0,
 \frac{1}{r}\rho c^2U_1,
 0)^T.
\end{equation}

We first linearize the density and the Bernoulli function in
\eqref{eq:rho}--\eqref{eq:bern}.
For the density, differentiation of \eqref{eq:rho} gives
\begin{equation}\label{eq:rho-lin}
\begin{split}
 \dot\rho(V)
 :=\left.\frac{\mathrm d}{\mathrm dt}
       \left(\frac{\bp+tV_4}{\bA+tV_5}\right)^{1/\ga}
       \right|_{t=0}
 =\frac{1}{\bc^2}(V_4-\brho^\ga V_5).
\end{split}
\end{equation}
Consequently,
\begin{equation}\label{eq:rho-exp}
 \rho(\bar{\ml U}+V)
 =\brho+\dot\rho(V)+O(|V|^2).
\end{equation}
%For example, the linear part of the radial pressure force is
%\begin{equation}\label{eq:rad-prs-lin}
%\begin{split}
% &\left.\frac{\mathrm d}{\mathrm dt}\left\{\frac{\bp'+t\p_rV_4}{\rho(\bar{\ml U}+tV)}\right\}\right|_{t=0}=\frac{\p_rV_4}{\brho}-\frac{\brho'}{\brho^2}V_4+\brho^{\ga-2}\brho'V_5.
%\end{split}
%\end{equation}

Differentiating \eqref{eq:bern} at the background gives
\begin{equation}\label{eq:lin-B}
 \dB(V)=\bU_1V_1+\bU_2V_2
       +\frac{V_4}{\brho}
       +\frac{\brho^{\ga-1}}{\ga-1}V_5.
\end{equation}
Thus
\begin{equation}\label{eq:B-exp}
 B(\bar{\ml U}+V)=\bB+\dB(V)+O(|V|^2).
\end{equation}
The remainders in \eqref{eq:rho-exp} and \eqref{eq:B-exp}
are uniform for $r_0\le r\le r_1$ and $V$ in a sufficiently small fixed
neighborhood of zero.

The zeroth-order matrix $\bar{\ml A}_0(r)$ of the linearization is defined by
\begin{equation}\label{eq:phy-zero-def}
\begin{split}
 \bar{\ml A}_0V
 =\left.\frac{\mathrm d}{\mathrm dt}
 \left\{\ml A_1(\bar{\ml U}+tV)\bar{\ml U}'
               +G(\bar{\ml U}+tV,r)\right\}\right|_{t=0}.
\end{split}
\end{equation}
And we have
\begin{equation}\label{eq:phy-zero}
 \bar{\ml A}_0=
 \begin{pmatrix}
 \bU_1'&-\frac{2}{r}\bU_2&0&-\brho'/\brho^2
                              &\brho^{\ga-2}\brho'\\
 0&\frac{1}{r}\bU_1&0&0&0\\
 0&0&0&0&0\\
 \frac{1}{r}\brho\bc^2+\bp'&0&0
                      &\ga(\bU_1'+\frac{1}{r}\bU_1)&0\\
 0&0&0&0&0
 \end{pmatrix}.
\end{equation}
The entries of $\bar{\ml A}_0$ are the background functions
and their derivatives.

Define the linearized operator at the background by
\begin{equation}\label{eq:lin-op}
 \ml L V:=\bar{\ml A}_1\p_rV
 +\frac{1}{r}\bar{\ml A}_2\p_\th V
 +\bar{\ml A}_3\p_3V+\bar{\ml A}_0V.
\end{equation}
Subtracting the background equation from \eqref{eq:phy-sys}, we obtain
the exact perturbation equation
\begin{equation}\label{eq:nl-phy-mat}
 \ml L V=F(V,\p_rV,\p_\th V,\p_3V,r),
\end{equation}
where the nonlinear remainder is given by
\begin{equation}\label{eq:nl-phy-src}
\begin{split}
 F(V,\p_rV,\p_\th V,\p_3V,r)=&
 -\lrb{\ml A_1(\bar{\ml U}+V)-\bar{\ml A}_1}\p_rV
 -\frac{1}{r}\lrb{\ml A_2(\bar{\ml U}+V)-\bar{\ml A}_2}\p_\th V \\
 &-\lrb{\ml A_3(\bar{\ml U}+V)-\bar{\ml A}_3 }\p_3V
-\lrb{\ml A_1(\bar{\ml U}+V)-\bar{\ml A}_1 }\bar{\ml U}'\\
 &-G(\bar{\ml U}+V,r)+G(\bar{\ml U},r)+\bar{\ml A}_0V.
\end{split}
\end{equation}
Then there holds
\begin{equation}\label{eq:nl-phy-srcBnd}
 \begin{split}
 |F(V,\p_rV,\p_\th V,\p_3V,r)|
\le C|V|^2+C|V|
       \left(|\p_rV|+|\p_\th V|+|\p_3V|\right)
\end{split}
\end{equation}
for $V$ in the fixed neighborhood under consideration.

%By \eqref{eq:phy-zero-def}, the derivative-free terms of \eqref{eq:nl-phy-src} are quadratic in $V$.

%Writing $F=(F_1,\ldots,F_5)^T$ in \eqref{eq:nl-phy-src}, we obtain
%\begin{subequations}\label{eq:nl-src-cmp}
%\begin{align}
% F_1=& -\left(V_1\p_r+\frac{1}{r}V_2\p_\th +V_3\p_3\right)V_1 +\frac{V_2^2}{r} -\left(\frac{1}{\rho}-\frac{1}{\brho}\right)\p_rV_4-\bp'\left(\frac{1}{\rho}-\frac{1}{\brho} +\frac{\dot\rho(V)}{\brho^2}\right),\label{eq:nl-src1}\\
%F_2=&-\left(V_1\p_r+\frac{1}{r}V_2\p_\th+V_3\p_3\right)V_2-\frac{1}{r}V_1V_2-\frac{1}{r}\left(\frac{1}{\rho}-\frac{1}{\brho}\right)\p_\th V_4,\label{eq:nl-src2}\\
% F_3=&-\left(V_1\p_r+\frac{1}{r}V_2\p_\th+V_3\p_3\right)V_3-\left(\frac{1}{\rho}-\frac{1}{\brho}\right)\p_3V_4,                \label{eq:nl-src3}\\
% F_4=&-\left(V_1\p_r+\frac{1}{r}V_2\p_\th+V_3\p_3\right)V_4-\ga V_4\left(\p_rV_1+\frac{1}{r}V_1 +\frac{1}{r}\p_\th V_2+\p_3V_3\right),\label{eq:nl-src4}\\
% F_5=&-\left(V_1\p_r+\frac{1}{r}V_2\p_\th +V_3\p_3\right)V_5.\label{eq:nl-src5}
%\end{align}
%\end{subequations}
%The last term of \eqref{eq:nl-src1} is quadratic, since \eqref{eq:rho-lin} implies
%\begin{equation}\label{eq:inv-rho-rem}
%\frac{1}{\rho(\bar{\ml U}+V)}-\frac{1}{\brho}+\frac{\dot\rho(V)}{\brho^2}=O(|V|^2).
%\end{equation}

On the inner boundary, \eqref{eq:bc-exit} gives
\begin{equation}\label{eq:nl-V-exit}
 V_1=\eps U_1^0\qquad\text{on }\Ga_0.
\end{equation}
On the outer boundary, the velocity and entropy data give
\begin{equation}\label{eq:nl-V-in}
 V_2=\eps U_2^1,\quad
 V_3=\eps U_3^1,\quad
 V_5=\eps A^1,
\end{equation}
on $\Ga_1$, and the Bernoulli condition is exactly
\begin{equation}\label{eq:nl-B-bc}
 \dB(V)=\eps B^1
-\lrb{B(\bar{\ml U}+V)-\bB-\dB(V) }
 \qquad\text{on }\Ga_1.
\end{equation}
By \eqref{eq:B-exp}, the Bernoulli remainder in \eqref{eq:nl-B-bc} is $O(|V|^2)$.
In Subsection~\ref{ss:frz-sys} we use
$B-\bB$ as an unknown so that the prescribed Bernoulli boundary
value is incorporated directly into the iteration. The terms containing
first derivatives in \eqref{eq:nl-phy-src} will be kept
in the variable coefficient matrices. Only the zero-order remainder
is placed on the right-hand side of the iteration equations.

\subsection{The linear boundary value problem}
\label{ss:lin-char}

For the operator $\ml L$ defined in \eqref{eq:lin-op}, we now prescribe
$F=(F_1,\ldots,F_5)^T\in L^2(\Om)^5$ independently of $V$.
For boundary data $V_1^0,V_2^1,V_3^1,V_5^1,\dB^1\in L^2(\Si)$,
we seek a vector $V$, periodic in $\th$ and $x_3$, satisfying
\begin{subequations}\label{eq:lin-bvp}
\begin{align}
 &\ml L V=F
 &&\text{in }\Om,\label{eq:giv-src-mat}\\
 &V_1=V_1^0&&\text{on }\Ga_0,\label{eq:phy-exit}\\
 &(V_2,V_3,V_5,\dB(V))
 =(V_2^1,V_3^1,V_5^1,\dB^1)
 &&\text{on }\Ga_1.\label{eq:phy-in}
\end{align}
\end{subequations}
Here $\dB(V)$ is the linear expression in \eqref{eq:lin-B}.
The superscripts indicate the two boundary
cylinders. The five equations in \eqref{eq:giv-src-mat} are
\begin{subequations}\label{eq:phy-lin}
\begin{align}
 &\left(\bU_1\p_r+\frac{1}{r}\bU_2\p_\th\right)V_1
  +\bU_1'V_1-\frac{2}{r}\bU_2V_2
  +\frac{\p_rV_4}{\brho}
  -\frac{\brho'}{\brho^2}V_4
  +\brho^{\ga-2}\brho' V_5
  =F_1,\label{eq:phy-lin-1}\\
 &\left(\bU_1\p_r+\frac{1}{r}\bU_2\p_\th\right)V_2
  +\frac{1}{r}\bU_1V_2
  +\frac{1}{r}\frac{1}{\brho}\p_\th V_4
  =F_2,\label{eq:phy-lin-2}\\
 &\left(\bU_1\p_r+\frac{1}{r}\bU_2\p_\th\right)V_3
  +\frac{\p_3V_4}{\brho}
  =F_3,\label{eq:phy-lin-3}\\
 &\left(\bU_1\p_r+\frac{1}{r}\bU_2\p_\th\right)V_4
  +\brho\bc^2
     \left(\p_rV_1+\frac{1}{r}V_1
                +\frac{1}{r}\p_\th V_2+\p_3V_3\right)
  +\bp'V_1  +\ga\frac{(r \bU_1)'}{r}V_4
  =F_4,\label{eq:phy-lin-4}\\
 &\left(\bU_1\p_r+\frac{1}{r}\bU_2\p_\th\right)V_5
  =F_5.\label{eq:phy-lin-5}
\end{align}
\end{subequations}

We next compute the characteristic roots of this linear system.
For each fixed $r$ and each real pair $(\xi_2,\xi_3)\ne(0,0)$,
the roots relative to the radial direction are defined by
\begin{equation}\label{eq:char-eq}
 \det\left(-\la\bar{\ml A}_1
       +\frac{1}{r}\xi_2\bar{\ml A}_2
       +\xi_3\bar{\ml A}_3\right)=0.
\end{equation}
Substituting \eqref{eq:phy-mat} and $\bU_3=0$ gives
\begin{equation}\label{eq:char-det}
\begin{split}
 &\det\left(-\la\bar{\ml A}_1
       +\frac{1}{r}\xi_2\bar{\ml A}_2
       +\xi_3\bar{\ml A}_3\right)\\
 &\quad=\left(-\bU_1\la+\frac{1}{r}\bU_2\xi_2\right)^3
 \left\{\left(-\bU_1\la+\frac{1}{r}\bU_2\xi_2\right)^2
       -\bc^2\left(\la^2+\frac{1}{r^2}\xi_2^2+\xi_3^2\right)\right\}.
\end{split}
\end{equation}
The first factor gives the triple root
\begin{equation}\label{eq:char-tri}
 \la_1=\la_2=\la_3
 =\frac{1}{r}\frac{\bU_2}{\bU_1}\xi_2.
\end{equation}
The other two roots solve the quadratic equation
\begin{equation}\label{eq:char-quad}
\begin{split}
 &(\bU_1^2-\bc^2)\la^2
 -\frac{2}{r}\bU_1\bU_2\xi_2\la
+\frac{1}{r^2}(\bU_2^2-\bc^2)\xi_2^2
 -\bc^2\xi_3^2=0.
\end{split}
\end{equation}
Consequently,
\begin{equation}\label{eq:char-pair}
\begin{split}
 \la_{4,5}
 =&\frac{1}{\bU_1^2-\bc^2}
\lrb{\frac{1}{r}\bU_1\bU_2\xi_2
\pm\bc
 \sqrt{\frac{1}{r^2}(\bU_1^2+\bU_2^2-\bc^2)\xi_2^2
                  +(\bU_1^2-\bc^2)\xi_3^2}}.
\end{split}
\end{equation}
Thus the five roots are given by \eqref{eq:char-tri}
and \eqref{eq:char-pair}, with multiplicities counted.

For the background in Lemma~\ref{lem:bg},
$\bU_1^2-\bc^2<0$ throughout the closed interval, whereas $\bU_1^2+\bU_2^2-\bc^2$ changes its sign when crossing the sonic cylinder $r=r_c$. Thus for different regions and pairs $(\xi_2,\xi_3)$, the roots $\lambda_4,\lambda_5$ may be real, coincident, or nonreal. This calculation exhibits the change of type at the sonic cylinder. Since the normal coefficient
$\bc^2-\bU_1^2=\bU_2^2>0$ there, the sonic cylinder is noncharacteristic for the acoustic part. Thus it is a degeneracy of Tricomi type.

\subsection{The multiplier and energy estimate}
\label{ss:bas-eng}

We combine the momentum and pressure equations in \eqref{eq:phy-lin}
with the transport equations for entropy and the Bernoulli perturbation.
The latter, defined in \eqref{eq:lin-B}, satisfies
\begin{equation}\label{eq:lin-B-eq}
 \left(\bU_1\p_r+\frac{1}{r}\bU_2\p_\th\right)\dB(V)
 =\bU_1F_1+\bU_2F_2
        +\frac{\brho^{\ga-1}}{\ga-1}F_5.
\end{equation}
Indeed, differentiating \eqref{eq:lin-B}, and using
\eqref{eq:bg-U2}, gives
\begin{equation}\label{eq:lin-B-calc}
\begin{split}
 \left(\bU_1\p_r+\frac{1}{r}\bU_2\p_\th\right)\dB(V)
 =&\sum_{i=1}^2\bU_i
       \left(\bU_1\p_r
                    +\frac{1}{r}\bU_2\p_\th\right)V_i
       +\frac{1}{\brho}
        \left(\bU_1\p_r
                    +\frac{1}{r}\bU_2\p_\th\right)V_4\\
 &+\frac{\brho^{\ga-1}}{\ga-1}
        \left(\bU_1\p_r
                    +\frac{1}{r}\bU_2\p_\th\right)V_5
       +\bU_1\bU_1'V_1-\frac{1}{r}\bU_1\bU_2V_2\\
 &-\frac{\bU_1\brho'}{\brho^2}V_4
       +\bU_1\brho^{\ga-2}\brho' V_5.
\end{split}
\end{equation}
Substitution of \eqref{eq:phy-lin-1},
\eqref{eq:phy-lin-2} and \eqref{eq:phy-lin-5} into
\eqref{eq:lin-B-calc} proves
\eqref{eq:lin-B-eq}. This calculation does not require any
relation among the prescribed sources $F_i$.

\begin{lemma}\label{lem:bg-eng}
Let $\bar{\ml U}=(\bU_1,\bU_2,0,\bp,\bA)^T$
be a smooth radial Euler flow for $r_0\le r\le r_1$ satisfying
\begin{equation}\label{eq:eng-bg-hyp}
 \bU_1<0,\qquad \brho>0,\qquad \bA>0,
 \qquad \bc^2-\bU_1^2>0.
\end{equation}
Every $H^1(\Om)^5$ solution of $\ml L V=F$ with boundary conditions
\eqref{eq:phy-exit} and \eqref{eq:phy-in} satisfies
\begin{equation}\label{eq:bg-L2}
\begin{split}
 &\norm{V}{L^2(\Om)}
       +\sum_{j=0}^1\norm{V|_{\Ga_j}}{L^2(\Si)}
\leq C\left(
        \norm{F}{L^2(\Om)}
        +\norm{(V_1^0,V_2^1,V_3^1,V_5^1,\dB^1)}{L^2(\Si)}\right),
\end{split}
\end{equation}
where $C$ depends only on the fixed background and the domain.
\end{lemma}

\begin{proof}
Let $\mu(r)>0$ be a smooth function to be chosen.

\emph{Step 1. The four energy identities.}
We calculate the contribution of each equation separately and then
add the four identities.

Multiplying \eqref{eq:phy-lin-1} by $\mu V_1$, we first
integrate its transport terms. Periodicity in $\th$ gives
\begin{equation}\label{eq:1-trsp-parts}
\begin{split}
 &\int_\Om\mu V_1
       \left(\bU_1\p_r
                 +\frac{1}{r}\bU_2\p_\th\right)V_1\,r\dd r\dd\th\dd x_3\\
 %={}&\frac{1}{2}\left[\int_\Si r\mu\bU_1V_1^2\dd\th\dd x_3\right]_{r_0}^{r_1}
 %-\frac{1}{2}\int_\Om\frac{1}{r}(r\mu\bU_1)'V_1^2\,r\dd r\dd\th\dd x_3\\
 ={}&\frac{1}{2}\left[\int_\Si r\mu\bU_1V_1^2
                  \dd\th\dd x_3\right]_{r_0}^{r_1}
 -\frac{1}{2}\int_\Om\mu\bU_1
       \left(\frac{\mu'}{\mu}-\frac{\brho'}{\brho}\right)V_1^2\,r\dd r\dd\th\dd x_3.
\end{split}
\end{equation}
Writing the two pressure terms in \eqref{eq:phy-lin-1} as
$\p_r(V_4/\brho)$ and integrating by parts, we obtain
\begin{equation}\label{eq:1-prs-parts}
\begin{split}
 &\int_\Om\mu V_1\p_r
                         \left(\frac{V_4}{\brho}\right)\,r\dd r\dd\th\dd x_3\\
 =&\left[\int_\Si\frac{r\mu}{\brho}V_1V_4
                             \dd\th\dd x_3\right]_{r_0}^{r_1}
 -\int_\Om\mu\left\{
       \frac{V_4}{\brho}\p_rV_1
       +\left(\frac{\mu'}{\mu}+\frac{1}{r}\right)
                                 \frac{V_1V_4}{\brho}\right\}\,r\dd r\dd\th\dd x_3.
\end{split}
\end{equation}
Combining \eqref{eq:1-trsp-parts},
\eqref{eq:1-prs-parts} and \eqref{eq:bg-U1}, we obtain
\begin{equation}\label{eq:eng-1}
\begin{split}
 &\int_\Om\mu V_1F_1\,r\dd r\dd\th\dd x_3\\
 =&\left[\int_\Si r\mu
       \left(\frac{\bU_1}{2}V_1^2
                         +\frac{V_1V_4}{\brho}\right)
                            \dd\th\dd x_3\right]_{r_0}^{r_1}
 +\int_\Om\mu Q_\mu^1(V)\,r\dd r\dd\th\dd x_3,
\end{split}
\end{equation}
where
\begin{equation}\label{eq:Q-1}
\begin{split}
 Q_\mu^1(V)={}&
 -\frac{\bU_1}{2}
     \left(\frac{\brho'}{\brho}+\frac{2}{r}+\frac{\mu'}{\mu}\right)V_1^2
 -\frac{2}{r}\bU_2V_1V_2
 -\frac{\mu'}{\mu\brho}V_1V_4
       +\brho^{\ga-2}\brho'V_1V_5\\
 & -\frac{1}{r}\frac{1}{\brho}V_1V_4
       -\frac{V_4}{\brho}\p_rV_1.
\end{split}
\end{equation}

Multiplying \eqref{eq:phy-lin-2} and \eqref{eq:phy-lin-3} by
$\mu V_2$ and $\mu V_3$, respectively, we use \eqref{eq:1-trsp-parts}
for the transport terms and integrate the pressure terms by parts in
$\th$ and $x_3$, respectively. For $i=2,3$, this gives
\begin{equation}\label{eq:eng-23}
\begin{split}
 \int_\Om\mu V_iF_i\,r\dd r\dd\th\dd x_3
 =&\frac{1}{2}\left[\int_\Si r\mu\bU_1V_i^2
                         \dd\th\dd x_3\right]_{r_0}^{r_1}
 +\int_\Om\mu Q_\mu^i(V)\,r\dd r\dd\th\dd x_3,
\end{split}
\end{equation}
where
\begin{equation}\label{eq:Q-2}
\begin{split}
 Q_\mu^2(V)={}&
 \frac{\bU_1}{2}
     \left(\frac{\brho'}{\brho}+\frac{2}{r}-\frac{\mu'}{\mu}\right)V_2^2
       -\frac{1}{r}\frac{1}{\brho}V_4\p_\th V_2,
\end{split}
\end{equation}
and
\begin{equation}\label{eq:Q-3}
\begin{split}
 Q_\mu^3(V)={}&
 \frac{\bU_1}{2}
     \left(\frac{\brho'}{\brho}-\frac{\mu'}{\mu}\right)V_3^2
       -\frac{V_4}{\brho}\p_3V_3.
\end{split}
\end{equation}

Multiplying \eqref{eq:phy-lin-4} by $\mu V_4/(\brho^2\bc^2)$ and integrating by parts, we obtain
\begin{equation}\label{eq:eng-4}
\begin{split}
 \int_\Om\frac{\mu V_4F_4}{\brho^2\bc^2}\,r\dd r\dd\th\dd x_3
 =\frac{1}{2}\left[\int_\Si
         \frac{r\mu\bU_1}{\brho^2\bc^2}V_4^2
                         \dd\th\dd x_3\right]_{r_0}^{r_1}
 +\int_\Om\mu Q_\mu^4(V)\,r\dd r\dd\th\dd x_3,
\end{split}
\end{equation}
where
\begin{equation}\label{eq:Q-4}
\begin{split}
 Q_\mu^4(V)={}&
 -\frac{\bU_1}{2\bc^2}
       \left((\ga-2)\frac{\brho'}{\brho}+\frac{\mu'}{\mu}\right)
          \left(\frac{V_4}{\brho}\right)^2
 +\frac{\brho'}{\brho^2}V_1V_4\\
 &+\frac{1}{r}\frac{1}{\brho}V_1V_4
          +\frac{V_4}{\brho}\p_rV_1
 +\frac{1}{r}\frac{1}{\brho}V_4\p_\th V_2
          +\frac{V_4}{\brho}\p_3V_3.
\end{split}
\end{equation}

Let $Q_\mu(V)=\sum_{i=1}^4Q_\mu^i(V)$. After cancellation, we obtain
\begin{equation}\label{eq:ac-Q}
\begin{split}
 Q_\mu(V)=&
 -\frac{\bU_1}{2}
       \left(\frac{\brho'}{\brho}+\frac{2}{r}+\frac{\mu'}{\mu}\right)V_1^2
 +\frac{\bU_1}{2}
       \left(\frac{\brho'}{\brho}+\frac{2}{r}-\frac{\mu'}{\mu}\right)V_2^2\\
 &+\frac{\bU_1}{2}
       \left(\frac{\brho'}{\brho}-\frac{\mu'}{\mu}\right)V_3^2
 -\frac{\bU_1}{2\bc^2}
       \left((\ga-2)\frac{\brho'}{\brho}+\frac{\mu'}{\mu}\right)
                         \left(\frac{V_4}{\brho}\right)^2\\
&+\left(\frac{\brho'}{\brho}-\frac{\mu'}{\mu}\right)
                    \frac{V_1V_4}{\brho}
       -\frac{2}{r}\bU_2V_1V_2
       +\brho^{\ga-2}\brho'V_1V_5.
\end{split}
\end{equation}
Adding \eqref{eq:eng-1}, \eqref{eq:eng-23} for $i=2,3$,
and \eqref{eq:eng-4} gives
\begin{equation}\label{eq:ac-id}
\begin{split}
 &\int_\Om\mu\left(
       \sum_{i=1}^3V_iF_i+\frac{V_4F_4}{\brho^2\bc^2}\right)\,r\dd r\dd\th\dd x_3\\
 =&\int_\Om\mu Q_\mu(V)\,r\dd r\dd\th\dd x_3\\
&+\frac{1}{2}\left[\int_\Si r\mu
    \left\{\bU_1
       \left(\sum_{i=1}^3V_i^2
                    +\frac{V_4^2}{\brho^2\bc^2}\right)
                    +\frac{2V_1V_4}{\brho}\right\}
                     \dd\th\dd x_3\right]_{r_0}^{r_1}.
\end{split}
\end{equation}

\emph{Step 2. Choice of the radial weight.}
We use \eqref{eq:lin-B} to express the pressure component as
\begin{equation}\label{eq:prs-split}
 \frac{V_4}{\brho}
 =-(\bU_1V_1+\bU_2V_2)
   +\left(\dB(V)-\frac{\brho^{\ga-1}}{\ga-1}V_5\right).
\end{equation}
Substituting \eqref{eq:prs-split} into \eqref{eq:ac-Q}, we first
consider the terms containing only $V_1,V_2,V_3$.
The coefficient of
$(\bU_1V_1+\bU_2V_2)^2$ can be written as
\begin{equation}\label{eq:prs-sq-coef}
\begin{split}
 -\frac{\bU_1}{2\bc^2}
       \left((\ga-2)\frac{\brho'}{\brho}+\frac{\mu'}{\mu}\right)
=
 -\frac{(\ga-1)\bU_1}{2\bc^2}
                         \frac{\brho'}{\brho}
 -\frac{\bU_1}{2\bc^2}
              \left(\frac{\mu'}{\mu}-\frac{\brho'}{\brho}\right).
\end{split}
\end{equation}
We keep the square with the first, positive coefficient on the
right-hand side of \eqref{eq:prs-sq-coef}.
After expanding the square with the second coefficient, the remaining
coefficient of $V_1V_2$ is
\begin{equation}\label{eq:mix-coef}
\begin{split}
 &-\frac{2}{r}\bU_2
  +\bU_2\left(\frac{\mu'}{\mu}-\frac{\brho'}{\brho}\right)
  -\frac{\bU_1^2\bU_2}{\bc^2}
              \left(\frac{\mu'}{\mu}-\frac{\brho'}{\brho}\right)=
 \bU_2\left\{
 \left(1-\frac{\bU_1^2}{\bc^2}\right)
      \left(\frac{\mu'}{\mu}-\frac{\brho'}{\brho}\right)-\frac{2}{r}
             \right\}.
\end{split}
\end{equation}
We make \eqref{eq:mix-coef} vanish by requiring
\begin{equation}\label{eq:weight-diff}
 \frac{\mu'}{\mu}-\frac{\brho'}{\brho}
 =\frac{2}{r}\frac{1}{\bc^2-\bU_1^2}\bc^2
 =\frac{2\bc^2}{\bU_1^2+\bU_2^2}
                                      \frac{\brho'}{\brho},
\end{equation}
where the last equality follows from \eqref{eq:bg-rho}.
Thus we choose
\begin{equation}\label{eq:weight}
 \frac{\mu'}{\mu}
 =\frac{\brho'}{\brho}
       \left(1+\frac{2\bc^2}{\bU_1^2+\bU_2^2}\right),
\end{equation}
with the normalization
\begin{equation}\label{eq:weight-norm}
 \mu(r_0)=1.
\end{equation}
The function $\mu$ and its inverse are bounded for $r_0\le r\le r_1$.

After the square with the first coefficient in
\eqref{eq:prs-sq-coef} has been retained,
\eqref{eq:weight-diff} gives the remaining coefficient of $V_1^2$:
\begin{equation}\label{eq:rad-sq-coef}
\begin{split}
 &-\bU_1\frac{\brho'}{\brho}-\frac{1}{r}\bU_1
  +\frac{\bU_1}{2}\left(1-\frac{\bU_1^2}{\bc^2}\right)
             \left(\frac{\mu'}{\mu}-\frac{\brho'}{\brho}\right)
=-\bU_1\frac{\brho'}{\brho}.
\end{split}
\end{equation}
The corresponding coefficient of $V_2^2$ is
\begin{equation}\label{eq:ang-sq-coef}
 \frac{1}{r}\bU_1
 -\frac{\bU_1}{2}\left(1+\frac{\bU_2^2}{\bc^2}\right)
             \left(\frac{\mu'}{\mu}-\frac{\brho'}{\brho}\right)
=-\bU_1\frac{\brho'}{\brho},
\end{equation}
where we used \eqref{eq:weight-diff} and \eqref{eq:bg-rho}.

The axial coefficient is
\begin{equation}\label{eq:ax-coef}
 \frac{\bU_1}{2}
       \left(\frac{\brho'}{\brho}-\frac{\mu'}{\mu}\right)
 =\frac{(-\bU_1)\bc^2}{\bU_1^2+\bU_2^2}
                              \frac{\brho'}{\brho}>0.
\end{equation}

Retaining the terms containing $\dB(V)$ or $V_5$ in the substitution
of \eqref{eq:prs-split} into \eqref{eq:ac-Q}, we obtain
\begin{equation}\label{eq:Q-wtd}
\begin{split}
 Q_\mu(V)={}&
 (-\bU_1)\frac{\brho'}{\brho}
 \left\{V_1^2+V_2^2
   +\frac{\ga-1}{2\bc^2}(\bU_1V_1+\bU_2V_2)^2
   +\frac{\bc^2}{\bU_1^2+\bU_2^2}V_3^2\right\}\\
 &-\frac{\bU_1}{2}\frac{\brho'}{\brho}
       \left(\frac{\ga-1}{\bc^2}
                        +\frac{2}{\bU_1^2+\bU_2^2}\right)
       \left(\dB(V)-\frac{\brho^{\ga-1}}{\ga-1}V_5\right)^2\\
 &+\bU_1\frac{\brho'}{\brho}
       \left(\frac{\ga-1}{\bc^2}
                        +\frac{2}{\bU_1^2+\bU_2^2}\right)
       (\bU_1V_1+\bU_2V_2)
       \left(\dB(V)-\frac{\brho^{\ga-1}}{\ga-1}V_5\right)\\
 &-\frac{2\bc^2}{\bU_1^2+\bU_2^2}
       \frac{\brho'}{\brho}V_1
       \left(\dB(V)-\frac{\brho^{\ga-1}}{\ga-1}V_5\right)
   +\brho^{\ga-2}\brho'V_1V_5.
\end{split}
\end{equation}
The first term in \eqref{eq:Q-wtd} satisfies
\begin{equation}\label{eq:pos-core}
\begin{split}
 &(-\bU_1)\frac{\brho'}{\brho}
 \left\{V_1^2+V_2^2
   +\frac{\ga-1}{2\bc^2}(\bU_1V_1+\bU_2V_2)^2
   +\frac{\bc^2}{\bU_1^2+\bU_2^2}V_3^2\right\}
\ge C^{-1}\sum_{i=1}^3V_i^2.
\end{split}
\end{equation}
The second term in \eqref{eq:Q-wtd} is nonnegative.
Estimating the last three products by Young's inequality and absorbing
the velocity squares into \eqref{eq:pos-core}, we conclude that
\begin{equation}\label{eq:Q-low-bnd}
 Q_\mu(V)
 \ge c_0\sum_{i=1}^3V_i^2-C_0\bigl((\dB(V))^2+V_5^2\bigr)
\end{equation}
for fixed constants $c_0,C_0>0$. In particular, this coefficient
controlling $V_3$ remains positive even where the total speed is sonic.

\emph{Step 3. Control of the Bernoulli and entropy terms.}
We use \eqref{eq:lin-B-eq} and
\eqref{eq:phy-lin-5} to supply positive terms for the two
squares on the right-hand side of \eqref{eq:Q-low-bnd}.
By \eqref{eq:weight},
\begin{equation}\label{eq:trsp-weight-der}
\begin{split}
 -\frac{1}{2r}(r\mu\bU_1)'
 &=-\frac{\mu\bU_1}{2}
          \left(\frac{\mu'}{\mu}-\frac{\brho'}{\brho}\right)
=\frac{\mu(-\bU_1)\bc^2}{\bU_1^2+\bU_2^2}
                           \frac{\brho'}{\brho}>0.
\end{split}
\end{equation}

For positive constants $K_B,K_A$ to be chosen, multiply
\eqref{eq:lin-B-eq} and \eqref{eq:phy-lin-5} by
$K_B\mu\dB(V)$ and $K_A\mu V_5$, respectively. Integrating
as in \eqref{eq:1-trsp-parts} and using \eqref{eq:trsp-weight-der},
we obtain
\begin{equation}\label{eq:trsp-eng}
\begin{split}
&\int_\Om\mu\left\{K_B\dB(V)
       \left(\bU_1F_1+\bU_2F_2+\frac{\brho^{\ga-1}}{\ga-1}F_5\right)
       +K_AV_5F_5\right\}\,r\dd r\dd\th\dd x_3\\
=&\frac{1}{2}\left[\int_\Si r\mu\bU_1
           \bigl(K_B(\dB(V))^2+K_AV_5^2\bigr)\dd\th\dd x_3\right]_{r_0}^{r_1}\\
 &+\int_\Om\frac{\mu(-\bU_1)\bc^2}{\bU_1^2+\bU_2^2}
        \frac{\brho'}{\brho}\bigl(K_B(\dB(V))^2+K_AV_5^2\bigr)\,r\dd r\dd\th\dd x_3
\end{split}
\end{equation}

Choose constants $K_B,K_A>0$ large enough that
\begin{equation}\label{eq:trsp-const}
 \min\{K_B,K_A\}
 \min_{r_0\le r\le r_1}
       \left\{\frac{(-\bU_1)\bc^2}{\bU_1^2+\bU_2^2}
                           \frac{\brho'}{\brho}\right\}
 \ge C_0+1.
\end{equation}
The minimum is positive by \eqref{eq:eng-bg-hyp} and
\eqref{eq:bg-rho}, which does not require \eqref{eq:bg-trans}.
The interior term in the sum of \eqref{eq:ac-id} and
\eqref{eq:trsp-eng} is estimated using
\eqref{eq:Q-low-bnd} and \eqref{eq:trsp-const}:
\begin{equation}\label{eq:all-dir-lowBnd}
\begin{split}
 &Q_\mu(V)
 +\frac{(-\bU_1)\bc^2}{\bU_1^2+\bU_2^2}
       \frac{\brho'}{\brho}
                         \bigl(K_B(\dB(V))^2+K_AV_5^2\bigr)
\ge c_0\sum_{i=1}^3V_i^2+(\dB(V))^2+V_5^2.
\end{split}
\end{equation}
By \eqref{eq:prs-split},
\begin{equation}\label{eq:prs-ctrl}
 V_4^2\le C\left(\sum_{i=1}^3V_i^2+(\dB(V))^2+V_5^2\right).
\end{equation}
Combining \eqref{eq:all-dir-lowBnd} and
\eqref{eq:prs-ctrl}, and using the positive lower bound of
$\mu$, yields
\begin{equation}\label{eq:pos-full}
 \mu\left\{Q_\mu(V)
 +\frac{(-\bU_1)\bc^2}{\bU_1^2+\bU_2^2}
       \frac{\brho'}{\brho}
                         \bigl(K_B(\dB(V))^2+K_AV_5^2\bigr)\right\}
 \ge c_2|V|^2
\end{equation}
for a constant $c_2>0$ and every $V\in\mb R^5$.

Differentiating \eqref{eq:bern} with respect to the physical state yields
\begin{equation}\label{eq:dB-state}
 \nabla_{\ml U}B(\ml U)
 =\left(U_1,U_2,U_3,\frac{1}{\rho},
                   \frac{\rho^{\ga-1}}{\ga-1}\right).
\end{equation}

For use with variable coefficients, write these multiplications as a
matrix multiplier. At a general positive state $\ml U$, define
\begin{equation}\label{eq:H}
\begin{split}
 H(\ml U,r)={}&\mu(r)
  \diag\left(1,1,1,\frac{1}{\rho^2c^2},K_A\right)\\
  &+\mu(r)K_B
(\nabla_{\ml U}B)^T
  \begin{pmatrix}
   U_1&U_2&U_3&0&\rho^{\ga-1}/(\ga-1)
  \end{pmatrix}.
\end{split}
\end{equation}
Multiplication by \eqref{eq:phy-mat} gives
\begin{equation}\label{eq:H-prod}
\begin{split}
 H\ml A_i={}&\mu
 \begin{pmatrix}
 U_i I_3&e_i/\rho&0\\
 e_i^T/\rho&U_i/(\rho^2c^2)&0\\
 0&0&K_AU_i
 \end{pmatrix}
 +\mu K_BU_i (\nabla_{\ml U}B)^T \,\nabla_{\ml U}B.
\end{split}
\end{equation}
In particular,
\begin{equation}\label{eq:H-sym}
 H(\ml U,r)\ml A_i(\ml U)
 =\bigl(H(\ml U,r)\ml A_i(\ml U)\bigr)^T,
 \qquad i=1,2,3.
\end{equation}
The multiplier $H$ itself is generally not symmetric. It is invertible, since
the determinant of the rank-one perturbation in \eqref{eq:H} is
\begin{equation}\label{eq:H-det}
\begin{split}
 \det H
 =\frac{\mu^5K_A}{\rho^2c^2}
 \left\{1+K_B\left(
 U_1^2+U_2^2+U_3^2
       +\frac{\rho^{2\ga-2}}{(\ga-1)^2K_A}
                    \right)\right\}>0.
\end{split}
\end{equation}
We use the background matrix
\begin{equation}\label{eq:H-bg}
 \bar H(r)=H(\bar{\ml U}(r),r).
\end{equation}
The symmetry in \eqref{eq:H-sym} gives the radial integration
formula
\begin{equation}\label{eq:phy-rad-int}
\begin{split}
 &\int_\Om rV^T\bar H\bar{\ml A}_1\p_rV
                         \dd r\dd\th\dd x_3\\
=&\frac{1}{2}\left[\int_\Si rV^T\bar H\bar{\ml A}_1V
                         \dd\th\dd x_3\right]_{r_0}^{r_1}
 -\frac{1}{2}\int_\Om V^T(r\bar H\bar{\ml A}_1)'V
                         \dd r\dd\th\dd x_3.
\end{split}
\end{equation}

The two tangential integrals vanish by symmetry and periodicity,
since the background coefficients depend only on $r$.
Define the symmetric matrix
\begin{equation}\label{eq:phy-eng-mat}
 \bar{\ml M}(r)
 =r\bigl(\bar H\bar{\ml A}_0
               +\bar{\ml A}_0^T\bar H^T\bigr)
            -(r\bar H\bar{\ml A}_1)'.
\end{equation}
The calculations \eqref{eq:ac-Q},
\eqref{eq:trsp-weight-der} and \eqref{eq:H-prod}
give the following pointwise identity for every $V\in\mb R^5$:
\begin{equation}\label{eq:phy-eng-matQ}
\begin{split}
 \frac{1}{2}V^T\bar{\ml M}V
 =&r\mu Q_\mu(V)
 +\frac{r\mu(-\bU_1)\bc^2}{\bU_1^2+\bU_2^2}
       \frac{\brho'}{\brho}
       \Bigl(K_B(\dB(V))^2+K_AV_5^2\Bigr).
\end{split}
\end{equation}
Thus \eqref{eq:pos-full} is precisely the matrix inequality
\begin{equation}\label{eq:phy-eng-matPos}
 \bar{\ml M}(r)\ge 2r c_2 I_5.
\end{equation}
Using \eqref{eq:phy-rad-int}, symmetry and periodicity, we obtain
\begin{equation}\label{eq:eng-id}
\begin{split}
 2\int_\Om rV^T\bar H\ml L V\dd r\dd\th\dd x_3
 =&\int_\Om V^T\bar{\ml M}V\dd r\dd\th\dd x_3
 +\left[\int_\Si rV^T\bar H\bar{\ml A}_1V
                         \dd\th\dd x_3\right]_{r_0}^{r_1}.
\end{split}
\end{equation}

\emph{Step 4. Control of the two boundary traces.}
For arbitrary $V$, equations \eqref{eq:H-prod} and
\eqref{eq:lin-B} give
\begin{equation}\label{eq:rad-flux}
\begin{split}
 rV^T\bar H\bar{\ml A}_1V
 =r\mu\Bigg\{&\bU_1\left(
      \sum_{i=1}^3V_i^2
      +\frac{1}{\bc^2}\left(\frac{V_4}{\brho}\right)^2
      +K_B(\dB(V))^2+K_AV_5^2\right)
 +\frac{2V_1V_4}{\brho}\Bigg\}.
\end{split}
\end{equation}
First set $V_1=0$ at $r=r_0$. Formula \eqref{eq:rad-flux} becomes
\begin{equation}\label{eq:inner-flux}
\begin{split}
 -rV^T\bar H\bar{\ml A}_1V
 &=r\mu(-\bU_1)\left(
 V_2^2+V_3^2+\frac{1}{\bc^2}\left(\frac{V_4}{\brho}\right)^2
       +K_B(\dB(V))^2+K_AV_5^2\right)
 \ge C^{-1}|V|^2.
\end{split}
\end{equation}
For $V_1=V_1^0$, substituting into \eqref{eq:rad-flux} and
using Young's inequality for the mixed term $-2r\mu V_1^0V_4/\brho$
gives
\begin{equation}\label{eq:nz-exit-flux}
 -rV^T\bar H\bar{\ml A}_1V
 \ge c_1|V|^2-C_1|V_1^0|^2
 \qquad\text{on }\Ga_0.
\end{equation}

At $r=r_1$, the homogeneous conditions
$V_2=V_3=V_5=\dB(V)=0$ imply
$V_4/\brho=-\bU_1V_1$ by \eqref{eq:lin-B}. Hence
\begin{equation}\label{eq:outer-flux}
\begin{split}
 rV^T\bar H\bar{\ml A}_1V
 &=r\mu\bU_1
       \left(\frac{\bU_1^2}{\bc^2}-1\right)V_1^2
 \ge C^{-1}|V|^2.
\end{split}
\end{equation}
For nonzero entrance data, \eqref{eq:phy-in} and
\eqref{eq:lin-B} give the exact identity
\begin{equation}\label{eq:in-dec}
 \frac{V_4}{\brho}
 =-\bU_1V_1
 +\left(\dB^1-\bU_2V_2^1
           -\frac{\brho^{\ga-1}}{\ga-1}V_5^1\right).
\end{equation}
Substitution into \eqref{eq:rad-flux} gives the same positive
coefficient of $V_1^2$ as in \eqref{eq:outer-flux}, together with
the mixed term
\[
 2r\mu\left(1-\frac{\bU_1^2}{\bc^2}\right)V_1
 \left(\dB^1-\bU_2V_2^1-\frac{\brho^{\ga-1}}{\ga-1}V_5^1\right).
\]
All remaining terms are quadratic in the prescribed data. Applying
Young's inequality to the mixed term and using \eqref{eq:in-dec},
we obtain
\begin{equation}\label{eq:nz-in-flux}
\begin{split}
 rV^T\bar H\bar{\ml A}_1V
 \ge c_1|V|^2
 -C_1\bigl(|V_2^1|^2+|V_3^1|^2+|\dB^1|^2+|V_5^1|^2\bigr)
 \quad\text{on }\Ga_1.
\end{split}
\end{equation}

Combining \eqref{eq:eng-id},
\eqref{eq:phy-eng-matPos},
\eqref{eq:nz-exit-flux} and \eqref{eq:nz-in-flux}, and using
$\ml L V=F$, gives
\begin{equation}\label{eq:bg-eng-abs}
\begin{split}
 &C^{-1}\norm{V}{L^2(\Om)}^2
 +C^{-1}\sum_{j=0}^1\norm{V|_{\Ga_j}}{L^2(\Si)}^2\\
 &\quad\le C\norm{V}{L^2(\Om)}\norm{F}{L^2(\Om)}
       +C\norm{V_1^0}{L^2(\Si)}^2
       +C\norm{(V_2^1,V_3^1,V_5^1,\dB^1)}{L^2(\Si)}^2.
\end{split}
\end{equation}
Absorbing the source product in \eqref{eq:bg-eng-abs}
proves \eqref{eq:bg-L2}. The coefficients and their first
radial derivatives are bounded, so the integrations and traces in
\eqref{eq:eng-id} extend to $H^1$ functions by approximation.
\end{proof}

\begin{remark}\label{rem:eng-flow-reg}
Lemma~\ref{lem:bg-eng} does not require the total Mach number
to cross one. Indeed, the interior positivity in
\eqref{eq:pos-core} and \eqref{eq:pos-full} follows from
$-\bU_1>0$, $\brho'/\brho>0$, and
$\bc^2-\bU_1^2>0$. The two boundary forms
\eqref{eq:inner-flux} and \eqref{eq:outer-flux} use the same signs.
No denominator in the estimate contains
$\bc^2-\bU_1^2-\bU_2^2$.
Consequently the same estimate holds for inward radial backgrounds
which are everywhere subsonic or everywhere supersonic in total speed,
provided that the radial speed remains strictly subsonic and the
boundary conditions are those in \eqref{eq:lin-bvp}.
The constant depends on the fixed background and its strict margins.
\end{remark}

The matrices \eqref{eq:H} and \eqref{eq:phy-eng-mat}, with
$\mu,K_B,K_A$ chosen in \eqref{eq:weight},
\eqref{eq:weight-norm} and \eqref{eq:trsp-const},
will be used after the change of unknowns in Subsection~\ref{ss:frz-sys}. The precise
inequalities to be transferred are
\eqref{eq:phy-eng-matPos},
\eqref{eq:inner-flux} and \eqref{eq:outer-flux}.

\section{The nonlinear problem}
\label{sec:nonlinear}
We prove Theorem~\ref{thm:main} by extending \eqref{eq:bg-L2} to
the linear problems arising in the iteration. The resulting $H^4$
estimate \eqref{eq:H4-lin} yields the nonlinear solution and allows
us to locate its sonic surface.

\subsection{The linear problem for the iteration}
\label{ss:frz-sys}

The entrance data in \eqref{eq:bc-in} prescribe $B$.
To impose this condition directly at each iteration, we take
\begin{equation}\label{eq:W-def}
 W=(U_1-\bU_1,U_2-\bU_2,U_3,B-\bB,A-\bA)^T.
\end{equation}
Thus $W_4=B(\ml U)-\bB$, whereas $\dB(V)$ in
\eqref{eq:lin-B} is a linear function of the physical perturbation
$V=\ml U-\bar{\ml U}$. Using \eqref{eq:bern}, we recover the physical state from
\begin{equation}\label{eq:state-rec}
\begin{aligned}
 &U_i=\bU_i(r)+W_i,\quad i=1,2,3,\qquad B=\bB+W_4,\quad A=\bA+W_5,\\
 &\rho=\left\{\frac{\ga-1}{\ga A}
        \left(B-\frac12\,\left(U_1^2+U_2^2+U_3^2\right)\right)
       \right\}^{1/(\ga-1)},\qquad p=A\rho^\ga.
\end{aligned}
\end{equation}
The positive background density and entropy imply that
\eqref{eq:state-rec} defines a smooth map
$\ml U(W,r)$ for $|W|$ sufficiently small, uniformly for $r_0\le r\le r_1$. The sound speed is
\begin{equation*}
 c^2=(\ga-1)\left(B-\frac12\,\left(U_1^2+U_2^2+U_3^2\right)\right).
\end{equation*}
The original boundary conditions \eqref{eq:bc-exit} and
\eqref{eq:bc-in} become exactly
\begin{equation}\label{eq:W-ex-bc}
 \begin{cases}
 W_1=W_1^0,&r=r_0,\\
 W_k=W_k^1,&r=r_1,\quad k=2,3,4,5,
 \end{cases}
\end{equation}
where
\begin{equation}\label{eq:W-data}
 W_1^0=\eps U_1^0,\, W_i^1=\eps U_i^1,\,i=2,3,\,  W_4^1=\eps B^1,\,
 W_5^1=\eps A^1.
\end{equation}
Thus $W_4^1=\eps B^1$ gives the exact Bernoulli condition in \eqref{eq:bc-in}.

The Jacobian of \eqref{eq:state-rec} is
\begin{equation}\label{eq:J}
 J(W,r):=\frac{\p\ml U}{\p W}
 =\begin{pmatrix}
 1&0&0&0&0\\
 0&1&0&0&0\\
 0&0&1&0&0\\
 -\rho U_1&-\rho U_2&-\rho U_3&\rho&-\dfrac{\rho^\ga}{\ga-1}\\[1mm]
 0&0&0&0&1
 \end{pmatrix}.
\end{equation}
It follows that
\begin{equation}\label{eq:J-det}
 \det J=\rho>0.
\end{equation}
Both $J$ and $J^{-1}$ are uniformly bounded in this neighborhood.
Differentiating the identity $B(\ml U(W,r))=\bB+W_4$ gives
\begin{equation}\label{eq:B-J}
 B_{\ml U}(\ml U(W,r))J(W,r)=(0,0,0,1,0).
\end{equation}
Define
\begin{equation}\label{eq:J-bg}
 \bar J(r)=J(0,r).
\end{equation}
The fourth row of \eqref{eq:J} at the background gives
\begin{equation}\label{eq:bg-J-4}
 \frac{(\bar JW)_4}{\brho}
 =W_4-\bU_1W_1-\bU_2W_2
       -\frac{\brho^{\ga-1}}{\ga-1}W_5.
\end{equation}
Substituting \eqref{eq:bg-J-4} into the linear functional
\eqref{eq:lin-B}, we obtain
\begin{equation*}
 \begin{split}
 \dB(\bar JW)
 =\bU_1W_1+\bU_2W_2
   +\frac{(\bar JW)_4}{\brho}
   +\frac{\brho^{\ga-1}}{\ga-1}W_5=W_4.
 \end{split}
\end{equation*}
Thus the invertible substitution $V=\bar JW$ carries the linearized
Bernoulli boundary condition into the fourth component of
\eqref{eq:W-ex-bc}. For the nonlinear change of variables,
Taylor's formula instead gives
\begin{equation}\label{eq:V-W-exp}
 \ml U(W,r)-\bar{\ml U}(r)=\bar J(r)W+O(|W|^2).
\end{equation}

We regard $W$ and $r$ as independent arguments of $\ml U(W,r)$.
The partial derivative with respect to its second argument is
\begin{equation}\label{eq:state-part-r}
 \ml U_r(W,r)
 =\left(\bU_1',\bU_2',0,
       -\rho(U_1\bU_1'+U_2\bU_2'),0\right)^T.
\end{equation}
For a function $W=W(r,\th,x_3)$, the chain rule is
\begin{equation}\label{eq:state-chain-rule}
 \p_r\lrb{\ml U(W(r,\th,x_3),r)}
 =J(W,r)\p_rW+\ml U_r(W,r).
\end{equation}
The two tangential derivatives are $J(W,r)\p_\th W$ and
$J(W,r)\p_3W$, respectively. Substitution into
\eqref{eq:phy-sys} yields
\begin{equation}\label{eq:W-ex}
 \ml A_1(\ml U)J\p_rW
 +\frac{1}{r}\ml A_2(\ml U)J\p_\th W
 +\ml A_3(\ml U)J\p_3W+N(W,r)=0,
\end{equation}
where
\begin{equation}\label{eq:N-def}
 N(W,r)=\ml A_1(\ml U(W,r))\ml U_r(W,r)
       +G(\ml U(W,r),r).
\end{equation}
Using \eqref{eq:state-part-r} in \eqref{eq:N-def}, we obtain
\begin{equation}\label{eq:N}
 N(W,r)=\begin{pmatrix}
 -U_2\left(\bU_2'+\frac{1}{r}\,U_2\right)\\[1mm]
 U_1\left(\bU_2'+\frac{1}{r}\,U_2\right)\\[1mm]
 0\\
 \rho\left\{c^2\left(\bU_1'+\frac{1}{r}\,U_1\right)
          -U_1(U_1\bU_1'+U_2\bU_2')\right\}\\[1mm]
 0
 \end{pmatrix}.
\end{equation}
In particular, \eqref{eq:N} contains no derivatives of $W$.
Utilizing \eqref{eq:bg-rho}-\eqref{eq:bg-U2}, we obtain
\begin{equation}\label{eq:N-zero}
 N(0,r)=0.
\end{equation}

To put the linear zero-order term on the left of the iteration equation,
we define
\begin{equation}\label{eq:N-lin}
 \dot N(W,r)=N_W(0,r)W.
\end{equation}

To identify this linear term, we use \eqref{eq:V-W-exp}, which gives
$V=\bar JW$ at the linearized level. Since $\bar J$ depends only on $r$,
\begin{equation}\label{eq:lin-chg-exp}
 \begin{split}
 \ml L(\bar JW)
 =&\bar{\ml A}_1\bar J\p_rW
 +\frac{1}{r}\bar{\ml A}_2\bar J\p_\th W
 +\bar{\ml A}_3\bar J\p_3W+(\bar{\ml A}_0\bar J+\bar{\ml A}_1\bar J')W.
 \end{split}
\end{equation}
On the other hand, differentiating \eqref{eq:W-ex} at $W=0$
gives the same principal terms and the zero-order term $N_W(0,r)W$.
Comparison with \eqref{eq:lin-chg-exp} proves
\begin{equation}\label{eq:chain-D}
 N_W(0,r)=\bar{\ml A}_0\bar J+\bar{\ml A}_1\bar J'.
\end{equation}

Multiplying \eqref{eq:W-ex} by $rJ^TH$, with $H$ defined in
\eqref{eq:H}, we introduce
\begin{subequations}\label{eq:A-coef}
\begin{align}
 \mr A_i(W,r)&=rJ^TH\ml A_i(\ml U)J, \ \ i=1,2,3\label{eq:A1}\\
 %\mr A_2(W,r)&=J^TH\ml A_2(\ml U)J,\label{eq:A2}\\
 %\mr A_3(W,r)&=rJ^TH\ml A_3(\ml U)J,\label{eq:A3}\\
 \mr A_0(W,r)&=rJ^THN_W(0,r).\label{eq:A0}
\end{align}
\end{subequations}
Here $J=J(W,r)$ and $H=H(\ml U(W,r),r)$. By
\eqref{eq:H-sym},
\begin{equation}\label{eq:trf-sym}
 \mr A_i(W,r)^T=\mr A_i(W,r),
 \qquad i=1,2,3.
\end{equation}
We use the background values
\begin{equation}\label{eq:trf-bg}
 \bar{\mr A}_i(r)=\mr A_i(0,r),
 \qquad i=0,1,2,3.
\end{equation}
Subtracting $N(W,r)$ in \eqref{eq:N-def} from its linear part
in \eqref{eq:N-lin} and multiplying by $rJ^TH$ gives the source
\begin{equation}\label{eq:nl-src}
 F(W,r)=rJ(W,r)^TH(\ml U(W,r),r)
              \bigl(N_W(0,r)W-N(W,r)\bigr).
\end{equation}
The source in \eqref{eq:nl-src} is expressed after the change
of variables and multiplication by $rJ^TH$. It differs from the
physical source in \eqref{eq:nl-phy-src}.
Equations \eqref{eq:W-ex} and \eqref{eq:A-coef} give the
exact system
\begin{equation}\label{eq:W-nl-sys}
 \begin{split}
 &\mr A_1(W,r)\p_rW
 +\mr A_2(W,r)\p_\th W
 +\mr A_3(W,r)\p_3W
 +\mr A_0(W,r)W=F(W,r).
 \end{split}
\end{equation}
The source \eqref{eq:nl-src} contains no derivatives of $W$;
its quadratic estimate is proved in \eqref{eq:nl-src-H4}.

We next fix an input $\hat W\in H^4(\Om)^5$ of sufficiently small norm and define
\begin{equation}\label{eq:frz-coef}
 \hat{\mr A}_i(r,\th,x_3)
 =\mr A_i(\hat W(r,\th,x_3),r),
 \qquad i=0,1,2,3.
\end{equation}
With a given source $F$, the associated linear system is
\begin{equation}\label{eq:frz}
 \hat{\mr A}_1\p_rW
 +\hat{\mr A}_2\p_\th W
 +\hat{\mr A}_3\p_3W
 +\hat{\mr A}_0W=F
 \qquad\text{in }\Om,
\end{equation}
subject to
\begin{equation}\label{eq:frz-bc}
 \begin{cases}
 W_1=W_1^0&\text{on }\Ga_0,\\
 W_k=W_k^1&\text{on }\Ga_1,\quad k=2,3,4,5.
 \end{cases}
\end{equation}
For the linear theory, the functions in \eqref{eq:frz-bc}
are arbitrary prescribed data. In the nonlinear iteration they are
exactly \eqref{eq:W-data}, obtained from the original conditions
\eqref{eq:bc-exit} and \eqref{eq:bc-in}.
All integrals for \eqref{eq:frz} use coordinate measure; the factor
$r$ is already included in \eqref{eq:A-coef}. Smooth dependence
on $W$ gives
\begin{equation}\label{eq:coef-H4}
 \sum_{i=0}^3
 \norm{\hat{\mr A}_i-\bar{\mr A}_i}{H^4(\Om)}
 \le C\norm{\hat W}{H^4(\Om)}.
\end{equation}

\begin{lemma}\label{lem:bas-frz}
There exist $\de_*>0$ and $C>0$, depending only on the background,
$\ga$, and the domain, such that every $H^1$ solution of
\eqref{eq:frz} with \eqref{eq:frz-bc} and
$\norm{\hat W}{H^4(\Om)}\le\de_*$ satisfies
\begin{equation}\label{eq:L2-lin}
 \begin{split}
 &\norm W{L^2(\Om)}
 +\sum_{j=0}^1\norm{W|_{\Ga_j}}{L^2(\Si)}
\le C\left(
 \norm F{L^2(\Om)}+\norm{W_1^0}{L^2(\Si)}
 +\sum_{k=2}^5\norm{W_k^1}{L^2(\Si)}\right).
 \end{split}
\end{equation}
\end{lemma}
\begin{proof}
\emph{Step 1. Integration by parts for the linear system.}
We first take $W$ smooth. By \eqref{eq:trf-sym},
\begin{equation}\label{eq:frz-rad-int}
 \begin{split}
 \int_\Om W^T\hat{\mr A}_1\p_rW
                  \dd r\dd\th\dd x_3
=&\frac{1}{2}\left[\int_\Si W^T\hat{\mr A}_1W
                    \dd\th\dd x_3\right]_{r_0}^{r_1}\\
 &-\frac{1}{2}\int_\Om W^T(\p_r\hat{\mr A}_1)W
                    \dd r\dd\th\dd x_3.
 \end{split}
\end{equation}
This is the counterpart of \eqref{eq:phy-rad-int};
its coefficient already contains the factor $r$.
Periodicity gives
\begin{equation}\label{eq:frz-ang-int}
 \begin{split}
 &\int_\Om W^T\hat{\mr A}_2\p_\th W
                    \dd r\dd\th\dd x_3
=-\frac{1}{2}\int_\Om W^T(\p_\th\hat{\mr A}_2)W
                    \dd r\dd\th\dd x_3,
 \end{split}
\end{equation}
and
\begin{equation}\label{eq:frz-ax-int}
 \begin{split}
 &\int_\Om W^T\hat{\mr A}_3\p_3W
                    \dd r\dd\th\dd x_3
=-\frac{1}{2}\int_\Om W^T(\p_3\hat{\mr A}_3)W
                    \dd r\dd\th\dd x_3.
 \end{split}
\end{equation}
The zero-order term satisfies
\begin{equation}\label{eq:frz-zero-ordProd}
 2W^T\hat{\mr A}_0W
 =W^T(\hat{\mr A}_0+\hat{\mr A}_0^T)W.
\end{equation}
Multiplying \eqref{eq:frz} by $W^T$ and using
\eqref{eq:frz-rad-int}--\eqref{eq:frz-zero-ordProd}
yields
\begin{equation}\label{eq:frz-eng-exp}
 \begin{split}
 \int_\Om W^TF\dd r\dd\th\dd x_3
 =&\frac{1}{2}\int_\Om W^T\bigl(
 \hat{\mr A}_0+\hat{\mr A}_0^T
 -\p_r\hat{\mr A}_1
 -\p_\th\hat{\mr A}_2
 -\p_3\hat{\mr A}_3\bigr)W
                    \dd r\dd\th\dd x_3\\
 &+\frac{1}{2}\left[\int_\Si W^T\hat{\mr A}_1W
                    \dd\th\dd x_3\right]_{r_0}^{r_1}.
 \end{split}
\end{equation}
For a $C^1$ function $W$, define the symmetric matrix
\begin{equation}\label{eq:trf-eng-mat}
 \begin{split}
 \mr M(W)={}&\mr A_0(W,r)+\mr A_0(W,r)^T
 -\p_r \mr A_1(W,r)
 -\p_\th \mr A_2(W,r)
 -\p_3 \mr A_3(W,r).
 \end{split}
\end{equation}
Thus $\mr M(W)$ depends on $W$ and its first coordinate derivatives.
Set
\begin{align}
 \bar{\mr M}(r)
 &=\mr M(0)
 =\bar{\mr A}_0+\bar{\mr A}_0^T-\bar{\mr A}_1',
 \label{eq:trf-bg-engMat}\\
 \hat{\mr M}&=\mr M(\hat W).
 \label{eq:trf-frz-engMat}
\end{align}
Then \eqref{eq:frz-eng-exp} becomes
\begin{equation}\label{eq:frz-eng}
 \begin{split}
 \int_\Om W^TF\dd r\dd\th\dd x_3
 =\frac{1}{2}\int_\Om W^T\hat{\mr M}W
                    \dd r\dd\th\dd x_3
 +\frac{1}{2}\left[\int_\Si W^T\hat{\mr A}_1W
                    \dd\th\dd x_3\right]_{r_0}^{r_1}.
 \end{split}
\end{equation}

\emph{Step 2. Transfer of the positive background estimate.}
By \eqref{eq:chain-D} and \eqref{eq:A0},
\begin{equation}\label{eq:bg-zero-ordSum}
 \begin{split}
 \bar{\mr A}_0+\bar{\mr A}_0^T
 =r\bar J^T
 (\bar H\bar{\ml A}_0+\bar{\ml A}_0^T\bar H^T)\bar J
 +r\bar J^T\bar H\bar{\ml A}_1\bar J'
 +r(\bar J')^T\bar H\bar{\ml A}_1\bar J.
 \end{split}
\end{equation}
Here the last term uses the symmetry of
$\bar H\bar{\ml A}_1$ in \eqref{eq:H-sym}.
Differentiating \eqref{eq:A1} at the background gives
\begin{equation}\label{eq:bg-prin-der}
 \begin{split}
 \bar{\mr A}_1'
 =r(\bar J')^T\bar H\bar{\ml A}_1\bar J
 +\bar J^T(r\bar H\bar{\ml A}_1)'\bar J
 +r\bar J^T\bar H\bar{\ml A}_1\bar J'.
 \end{split}
\end{equation}
Subtracting \eqref{eq:bg-prin-der} from
\eqref{eq:bg-zero-ordSum}, the two terms containing
$\bar J'$ cancel. By the definition \eqref{eq:phy-eng-mat},
\begin{equation}\label{eq:eng-mat-conj}
 \boxed{\bar{\mr M}=\bar J^T\bar{\ml M}\bar J.}
\end{equation}
Thus \eqref{eq:phy-eng-matQ} identifies the quadratic form
in \eqref{eq:frz-eng} at the background with the quadratic form in \eqref{eq:pos-full}. The lower bound
\eqref{eq:phy-eng-matPos} and the invertibility in
\eqref{eq:J-det} imply
\begin{equation}\label{eq:bg-bulk}
 \bar{\mr M}\ge4c_1 I_5
\end{equation}
for some $c_1>0$. By \eqref{eq:trf-eng-mat},
\begin{equation}\label{eq:bulk-pert}
 \norm{\hat{\mr M}-\bar{\mr M}}{L^\infty(\Om)}
 \le C\norm{\hat W}{C^1(\overline\Om)}.
\end{equation}
Using $H^4(\Om)\hookrightarrow C^1(\overline\Om)$ and choosing
$\de_*$ sufficiently small, \eqref{eq:bg-bulk} and
\eqref{eq:bulk-pert} give
\begin{equation}\label{eq:bulk-pos}
 \hat{\mr M}\ge2c_1 I_5.
\end{equation}

\emph{Step 3. The boundary forms for the prescribed components.}
Write $\hat{\ml U}=\ml U(\hat W,r)$, and put a hat
on $U_i,\rho,c,J$ when they are evaluated at this input. The fourth
row of \eqref{eq:J} gives, for every $W\in\mb R^5$,
\begin{equation}\label{eq:frz-prs-cmp}
 \frac{(\hat JW)_4}{\hat\rho}
 =W_4-\sum_{i=1}^3\hat U_iW_i
       -\frac{\hat\rho^{\ga-1}}{\ga-1}W_5.
\end{equation}
Equation \eqref{eq:B-J} gives
\begin{equation}\label{eq:frz-B-J}
 B_{\ml U}(\hat{\ml U})\hat JW=W_4.
\end{equation}
Using \eqref{eq:H-prod}, \eqref{eq:A1}, and
\eqref{eq:frz-prs-cmp}--\eqref{eq:frz-B-J}, we first
compute the form for arbitrary $W$:
\begin{equation}\label{eq:frz-gen-flux}
 \begin{split}
 W^T\hat{\mr A}_1W=r\mu\Bigg\{&
 \hat U_1\left(\sum_{i=1}^3W_i^2+K_BW_4^2+K_AW_5^2\right)\\
 &+\frac{\hat U_1}{\hat c^2}
 \left(W_4-\sum_{i=1}^3\hat U_iW_i
       -\frac{\hat\rho^{\ga-1}}{\ga-1}W_5\right)^2\\
 &+2W_1\left(W_4-\sum_{i=1}^3\hat U_iW_i
       -\frac{\hat\rho^{\ga-1}}{\ga-1}W_5\right)\Bigg\}.
 \end{split}
\end{equation}
The multiplication in \eqref{eq:H-prod} is the same one used in
\eqref{eq:rad-flux}; here its argument is $\hat JW$ and the
Bernoulli derivative is evaluated at $\hat{\ml U}$. The factor
$r$ in \eqref{eq:frz-gen-flux} agrees with the factor in
\eqref{eq:rad-flux}.

At $r=r_0$, first set $W_1=0$ in \eqref{eq:frz-gen-flux}.
Then
\begin{equation}\label{eq:frz-ker0}
 \begin{split}
 -W^T\hat{\mr A}_1W
 =r\mu(-\hat U_1)\Bigg\{&W_2^2+W_3^2+K_BW_4^2+K_AW_5^2\\
 &+\frac{1}{\hat c^2}
 \left(W_4-\hat U_2W_2-\hat U_3W_3
       -\frac{\hat\rho^{\ga-1}}{\ga-1}W_5\right)^2\Bigg\}.
 \end{split}
\end{equation}
Since $\hat U_1<0$, the first four squares in
\eqref{eq:frz-ker0} control all the free boundary components.
For the actual condition $W_1=W_1^0$, substitution into
\eqref{eq:frz-gen-flux} gives
\begin{equation}\label{eq:frz-nz-innerExp}
 \begin{split}
 -\frac{W^T\hat{\mr A}_1W}{r\mu}
 ={}&(-\hat U_1)\Bigg\{(W_1^0)^2+W_2^2+W_3^2
                         +K_BW_4^2+K_AW_5^2\\
 &\quad+\frac{1}{\hat c^2}
 \left(W_4-\hat U_1W_1^0-\hat U_2W_2-\hat U_3W_3
       -\frac{\hat\rho^{\ga-1}}{\ga-1}W_5\right)^2\Bigg\}\\
 &-2W_1^0\left(W_4-\hat U_1W_1^0-\hat U_2W_2-\hat U_3W_3
       -\frac{\hat\rho^{\ga-1}}{\ga-1}W_5\right).
 \end{split}
\end{equation}
Absorbing the last product into the displayed square, with a remainder
bounded by $C|W_1^0|^2$, yields
\begin{equation}\label{eq:frz-bc0}
 -W^T\hat{\mr A}_1W
 \ge c_0|W|^2-C|W_1^0|^2
 \qquad\text{on }\Ga_0.
\end{equation}
This is the counterpart of \eqref{eq:nz-exit-flux}.

At $r=r_1$, setting $W_2=W_3=W_4=W_5=0$ in \eqref{eq:J} gives
\begin{equation}\label{eq:J-bc-ker}
 \hat JW=(W_1,0,0,-\hat\rho\hat U_1W_1,0)^T.
\end{equation}
Equivalently, substituting these zero values directly into
\eqref{eq:frz-gen-flux} gives
\begin{equation}\label{eq:frz-ker1}
 W^T\hat{\mr A}_1W
 =r\mu\hat U_1
       \left(\frac{\hat U_1^2}{\hat c^2}-1\right)W_1^2.
\end{equation}
The coefficient is uniformly positive because
$\hat U_1<0$ and $\hat c^2-\hat U_1^2>0$ for small inputs.
For the actual data $W_k=W_k^1$, $k=2,3,4,5$, expansion of
\eqref{eq:frz-gen-flux} in $W_1$ gives
\begin{equation}\label{eq:frz-nz-outerExp}
 \begin{split}
 \frac{W^T\hat{\mr A}_1W}{r\mu}
 ={}&\hat U_1\left(\frac{\hat U_1^2}{\hat c^2}-1\right)W_1^2\\
 &+2\left(1-\frac{\hat U_1^2}{\hat c^2}\right)W_1
 \left(W_4^1-\hat U_2W_2^1-\hat U_3W_3^1
       -\frac{\hat\rho^{\ga-1}}{\ga-1}W_5^1\right)\\
 &+\frac{\hat U_1}{\hat c^2}
 \left(W_4^1-\hat U_2W_2^1-\hat U_3W_3^1
       -\frac{\hat\rho^{\ga-1}}{\ga-1}W_5^1\right)^2\\
 &+\hat U_1\left((W_2^1)^2+(W_3^1)^2
                       +K_B(W_4^1)^2+K_A(W_5^1)^2\right).
 \end{split}
\end{equation}
The last two terms depend only on prescribed data. The product in the
second line is absorbed into the positive $W_1^2$ term, leaving the
same data norms. Hence
\begin{equation}\label{eq:frz-bc1}
 W^T\hat{\mr A}_1W
 \ge c_0|W|^2-C\sum_{k=2}^5|W_k^1|^2
 \qquad\text{on }\Ga_1.
\end{equation}
The calculation \eqref{eq:frz-nz-outerExp} corresponds
to the substitution of the Bernoulli condition in
\eqref{eq:nz-in-flux}.

\emph{Step 4. Combination of the three estimates.}
Insert \eqref{eq:bulk-pos}, \eqref{eq:frz-bc0}, and
\eqref{eq:frz-bc1} into \eqref{eq:frz-eng}. We obtain
\begin{equation}\label{eq:frz-abs}
 \begin{split}
 &2c_1\norm W{L^2(\Om)}^2
 +c_0\sum_{j=0}^1\norm{W|_{\Ga_j}}{L^2(\Si)}^2\\
 \le& 2\norm W{L^2(\Om)}\norm F{L^2(\Om)}
 +C\norm{W_1^0}{L^2(\Si)}^2
 +C\sum_{k=2}^5\norm{W_k^1}{L^2(\Si)}^2.
 \end{split}
\end{equation}
Absorbing the source product proves \eqref{eq:L2-lin}.
Since the fixed coefficients are $C^1$, the integration formulas
\eqref{eq:frz-rad-int}--\eqref{eq:frz-eng}
extend to $H^1$ functions by approximation and continuity of the trace.
\end{proof}

For the recovery of radial derivatives, the physical matrix in
\eqref{eq:phy-mat} satisfies
\begin{equation}\label{eq:rad-inv}
 \det\ml A_1(\ml U)=U_1^3(U_1^2-c^2)\ne0.
\end{equation}
The invertibility of $H$ and $J$, together with \eqref{eq:A1}, implies
that $\hat{\mr A}_1$ is invertible for small inputs and that
$\bar{\mr A}_1^{-1}(r)$ is uniformly bounded for $r_0\le r\le r_1$.
The nonzero factors in \eqref{eq:rad-inv} are preserved by
$\bU_1<0$ and \eqref{eq:bg-rad}, including at the sonic radius.

\subsection{Higher-order estimates and solvability}
\label{ss:lin-solv}

For the linear problem \eqref{eq:frz}--\eqref{eq:frz-bc},
we first derive a priori estimates and then construct a solution
by Fourier approximation in the two tangential variables.

\begin{proposition}\label{prop:lin}
There exist positive constants $\de_*$ and $C$, depending only on
the background, $\ga$, and $\Om$, such that, if
\begin{equation}\label{eq:lin-small-inp}
 \|\hat W\|_{H^4(\Om)}\leq\de_*,
\end{equation}
then for every $F\in H^4(\Om)^5$, $W_1^0\in H^4(\Si)$, and
$W_k^1\in H^4(\Si)$ for $k=2,3,4,5$, the problem
\eqref{eq:frz} with \eqref{eq:frz-bc} admits a unique
solution $W\in H^4(\Om)^5$. Moreover, its boundary values belong
to $H^4(\Si)^5$, and
\begin{equation}\label{eq:H4-lin}
 \begin{split}
 &\|W\|_{H^4(\Om)}
   +\sum_{j=0}^1\|W|_{\Ga_j}\|_{H^4(\Si)}
\leq C\left(
       \|F\|_{H^4(\Om)}
       +\|W_1^0\|_{H^4(\Si)}
       +\sum_{k=2}^5\|W_k^1\|_{H^4(\Si)}\right).
 \end{split}
\end{equation}
The constant $C$ is independent of the input, source, and boundary data
in the stated class.
\end{proposition}

\subsubsection{Higher-order a priori estimates}

Tangential differentiation of \eqref{eq:frz-bc} preserves the
prescribed components, as written in \eqref{eq:lin-1-tanBc}
below. No boundary values of $\p_rW$ are prescribed. We therefore
first apply Lemma~\ref{lem:bas-frz} to the tangential derivatives,
and then solve \eqref{eq:frz} for the radial derivatives by
\eqref{eq:rad-inv}. The two estimates will be combined in
Proposition~\ref{prop:lin-apr}.

We first take smooth coefficients and solutions. Shrink $\de_*$ so
that Lemma~\ref{lem:bas-frz} and the estimates below hold whenever
\begin{equation}\label{eq:lin-sm-inp}
 \|\hat W\|_{H^4(\Om)}\le 2\de_*.
\end{equation}
By \eqref{eq:coef-H4},
\begin{equation}\label{eq:lin-coef-small}
 \sum_{i=0}^3\|\hat{\mr A}_i-\bar{\mr A}_i\|_{H^4(\Om)}
 \le C\de_*.
\end{equation}
The full coefficient norms are bounded independently of the smooth
input satisfying \eqref{eq:lin-sm-inp}. Define
\begin{equation}\label{eq:tan-midx}
 \p_\tau^\al
 =\p_\th^{\al_1}\p_3^{\al_2},
 \qquad \al=(\al_1,\al_2)\in\mb N_0^2.
\end{equation}
Here $\mb N_0$ denotes the nonnegative integers and
$|\al|=\al_1+\al_2$.

\begin{lemma}[Tangential estimates]\label{lem:lin-tan}
Suppose that the smooth fixed input satisfies
\eqref{eq:lin-sm-inp}. Every smooth periodic solution of
\eqref{eq:frz}--\eqref{eq:frz-bc} satisfies
\begin{equation}\label{eq:lin-tan-bnd}
\begin{split}
 &\sum_{|\al|\le4}
   \|\p_\tau^\al W\|_{L^2(\Om)}
 +\sum_{j=0}^1\|W|_{\Ga_j}\|_{H^4(\Si)}\\
\le& C\left(
   \|F\|_{H^4(\Om)}+\|W_1^0\|_{H^4(\Si)}
   +\sum_{k=2}^5\|W_k^1\|_{H^4(\Si)}
   +\de_*\|W\|_{H^4(\Om)}\right).
\end{split}
\end{equation}
The constant $C$ depends only on the background, $\ga$, and $\Om$.
\end{lemma}
\begin{proof}
\emph{Step 1. Differentiate the equation and the prescribed data.}
%Differentiating \eqref{eq:frz} in either $\th$ or $x_3$ gives,
%for $t=\th,x_3$,
%\begin{equation}\label{eq:lin-1-tan}
% \begin{split}
% &\hat{\mr A}_1\p_r\p_tW +\hat{\mr A}_2\p_\th\p_tW +\hat{\mr A}_3\p_3\p_tW+\hat{\mr A}_0\p_tW\\
% =&\p_tF-(\p_t\hat{\mr A}_1)\p_rW -(\p_t\hat{\mr A}_2)\p_\th W -(\p_t\hat{\mr A}_3)\p_3W -(\p_t\hat{\mr A}_0)W.
% \end{split}
%\end{equation}

%There is no differentiated boundary coefficient in \eqref{eq:lin-1-tanBc}.

For a general tangential derivative of order $|\al|\leq4$, the equation is
\begin{equation}\label{eq:lin-tan-eq}
 \begin{split}
 &\hat{\mr A}_1\p_r\p_\tau^\al W
   +\hat{\mr A}_2\p_\th\p_\tau^\al W
   +\hat{\mr A}_3\p_3\p_\tau^\al W
   +\hat{\mr A}_0\p_\tau^\al W
 =\p_\tau^\al F+F_\al,
 \end{split}
\end{equation}
where the commutator terms are collected in
\begin{equation}\label{eq:lin-tan-comm}
 \begin{split}
 F_\al=&-\sum_{0<\beta\leq\al}\binom\al\beta
 \Bigl\{
  (\p_\tau^\beta \hat{\mr A}_1)
                    \p_r\p_\tau^{\al-\beta}W
 +(\p_\tau^\beta \hat{\mr A}_2)
                    \p_\th\p_\tau^{\al-\beta}W\\
 &+(\p_\tau^\beta \hat{\mr A}_3)
                    \p_3\p_\tau^{\al-\beta}W
 +(\p_\tau^\beta \hat{\mr A}_0)
                    \p_\tau^{\al-\beta}W\Bigr\}.
 \end{split}
\end{equation}
The inequality $\beta\leq\al$ is understood componentwise,
and $\binom{\al}{\beta}=\binom{\al_1}{\beta_1}\binom{\al_2}{\beta_2}$.
Since $\bar{\mr A}_i$ depends only on $r$, every differentiated
coefficient in \eqref{eq:lin-tan-comm} satisfies
\begin{equation*}
 \p_\tau^\beta \hat{\mr A}_i
 =\p_\tau^\beta(\hat{\mr A}_i-\bar{\mr A}_i),
 \qquad 0<|\beta|\leq4.
\end{equation*}
The boundary conditions for $\p_{\tau}^{\alpha}W$ follow directly from
\eqref{eq:frz-bc}:
\begin{equation}\label{eq:lin-1-tanBc}
 \begin{cases}
  \p_{\tau}^{\alpha}W_1=\p_{\tau}^{\alpha}W_1^0,&r=r_0,\\
  \p_{\tau}^{\alpha}W_k=\p_{\tau}^{\alpha}W_k^1,&r=r_1,\quad k=2,3,4,5.
 \end{cases}
\end{equation}

\emph{Step 2. Estimate the differentiated coefficients.}
We give the product estimates at order four. For this calculation,
let $E$ denote any one of the matrices $\hat{\mr A}_i-\bar{\mr A}_i$ and let
$\p^jZ$ denote the collection of coordinate derivatives of order $j$ of a function $Z$. The embeddings
$H^2(\Om)\subset L^\infty(\Om)$ and
$H^1(\Om)\subset L^4(\Om)$ give
\begin{align}
 \|\p E\,\p^4W\|_{L^2}
 &\leq\|\p E\|_{L^\infty}\|\p^4W\|_{L^2}
 \leq C\|E\|_{H^4}\|W\|_{H^4},
 \label{eq:lin-prod-14}\\
 \|\p^2E\,\p^3W\|_{L^2}
 &\leq\|\p^2E\|_{L^\infty}\|\p^3W\|_{L^2}
 \leq C\|E\|_{H^4}\|W\|_{H^4},
 \label{eq:lin-prod-23}\\
 \|\p^3E\,\p^2W\|_{L^2}
 &\leq\|\p^3E\|_{L^4}\|\p^2W\|_{L^4}
 \leq C\|E\|_{H^4}\|W\|_{H^4},
 \label{eq:lin-prod-32}\\
 \|\p^4E\,\p W\|_{L^2}
 &\leq\|\p^4E\|_{L^2}\|\p W\|_{L^\infty}
 \leq C\|E\|_{H^4}\|W\|_{H^4}.
 \label{eq:lin-prod-41}
\end{align}
The terms containing $\hat{\mr A}_0-\bar{\mr A}_0$ have one fewer derivative on
$W$. In particular, their highest coefficient derivative satisfies
\begin{equation*}
 \|\p_\tau^\al(\hat{\mr A}_0-\bar{\mr A}_0)W\|_{L^2}
 \leq C\|\hat{\mr A}_0-\bar{\mr A}_0\|_{H^4}\|W\|_{H^2},
 \qquad |\al|=4.
\end{equation*}
Equations \eqref{eq:lin-coef-small},
\eqref{eq:lin-tan-comm}, and
\eqref{eq:lin-prod-14}--\eqref{eq:lin-prod-41} therefore
give
\begin{equation}\label{eq:lin-tan-src}
 \|F_\al\|_{L^2(\Om)}
 \leq C\de_*\|W\|_{H^4(\Om)},
 \qquad |\al|\leq4.
\end{equation}
For example, in the term
\begin{equation*}
 (\p_\tau^\beta\hat{\mr A}_1)
       \p_r\p_\tau^{\al-\beta}W,
 \qquad 0<\beta\le\al,
\end{equation*}
the derivative order of $W$ is $1+|\al|-|\beta|\le4$.
Thus \eqref{eq:lin-tan-src} contains no fifth derivative of $W$.

\emph{Step 3. Apply the basic estimate to each tangential derivative.}
Applying \eqref{eq:L2-lin} to
\eqref{eq:lin-tan-eq} and to the differentiated boundary
conditions gives
\begin{equation}\label{eq:lin-tan-single}
 \begin{split}
 &\|\p_\tau^\al W\|_{L^2(\Om)}
 +\sum_{j=0}^1
   \|\p_\tau^\al W|_{\Ga_j}\|_{L^2(\Si)}\\
 \leq& C\left(
   \|\p_\tau^\al F\|_{L^2(\Om)}
   +\|\p_\tau^\al W_1^0\|_{L^2(\Si)}
   +\sum_{k=2}^5\|\p_\tau^\al W_k^1\|_{L^2(\Si)}
   +\de_*\|W\|_{H^4(\Om)}\right).
 \end{split}
\end{equation}

Sum \eqref{eq:lin-tan-single} over $|\al|\le4$ to obtain
\eqref{eq:lin-tan-bnd}. Its boundary $H^4$ norms are controlled by the sums
of the boundary terms in \eqref{eq:lin-tan-single}; the trace
map from interior $H^4$ alone gives only $H^{7/2}(\Si)$.
\end{proof}

\begin{lemma}[Recovery of radial derivatives]\label{lem:lin-rad}
Suppose that the smooth fixed input satisfies
\eqref{eq:lin-sm-inp}. Every smooth periodic solution of
\eqref{eq:frz} satisfies
\begin{equation}\label{eq:lin-full-tan}
 \|W\|_{H^4(\Om)}
 \le C\left(
   \sum_{|\al|\le4}\|\p_\tau^\al W\|_{L^2(\Om)}
   +\|F\|_{H^3(\Om)}\right).
\end{equation}
The constant $C$ depends only on the background, $\ga$, and $\Om$.
\end{lemma}
\begin{proof}
\emph{Step 1. Recover the first radial derivative.}
By \eqref{eq:rad-inv}, $\bar{\mr A}_1(r)^{-1}$ is smooth
and bounded for $r_0\le r\le r_1$. Rewrite \eqref{eq:frz} as
\begin{equation}\label{eq:lin-rad-rec}
 \bar{\mr A}_1\p_rW
 =F-\hat{\mr A}_2\p_\th W-\hat{\mr A}_3\p_3W-\hat{\mr A}_0W
      -(\hat{\mr A}_1-\bar{\mr A}_1)\p_rW.
\end{equation}
Thus
\begin{equation*}
 \begin{split}
 \|\p_rW\|_{L^2}
 \leq C\Bigl(&\|F\|_{L^2}
       +\|\p_\th W\|_{L^2}
       +\|\p_3W\|_{L^2}
       +\|W\|_{L^2}\Bigr)
       +C\de_*\|\p_rW\|_{L^2}.
 \end{split}
\end{equation*}
We choose $\de_*$ small enough to absorb the last term.

\emph{Step 2. Increase the number of radial derivatives at a fixed total order.}
Fix $1\leq k\leq4$, $1\leq m\leq k$,
and $|\al|=k-m$. Applying
$\p_r^{m-1}\p_\tau^\al$ to
\eqref{eq:lin-rad-rec} yields
\begin{equation}\label{eq:lin-rad-diffd}
 \begin{split}
 \bar{\mr A}_1\p_r^m\p_\tau^\al W
 ={}&\p_r^{m-1}\p_\tau^\al F
   -\hat{\mr A}_2\p_\th\p_r^{m-1}\p_\tau^\al W
   -\hat{\mr A}_3\p_3\p_r^{m-1}\p_\tau^\al W\\
 &-(\hat{\mr A}_1-\bar{\mr A}_1)\p_r^m\p_\tau^\al W
   +F_{m,\al},
 \end{split}
\end{equation}
where
\begin{equation}\label{eq:lin-rad-rem}
 \begin{split}
 F_{m,\al}={}&
 -[\p_r^{m-1}\p_\tau^\al,\bar{\mr A}_1]\p_rW
 -[\p_r^{m-1}\p_\tau^\al,\hat{\mr A}_1-\bar{\mr A}_1]\p_rW\\
 &-[\p_r^{m-1}\p_\tau^\al,\hat{\mr A}_2]\p_\th W
 -[\p_r^{m-1}\p_\tau^\al,\hat{\mr A}_3]\p_3W
 -\p_r^{m-1}\p_\tau^\al(\hat{\mr A}_0W).
 \end{split}
\end{equation}
Here $[\p^\beta,E]v=\p^\beta(Ev)-E\p^\beta v$.
Each term in a commutator in \eqref{eq:lin-rad-rem}
contains at least one derivative of its coefficient. Since the
differentiating operator has order $k-1$, at most $k-1$ derivatives
fall on $W$.

At $k=4$, the three possible products are estimated by
\begin{equation*}
\begin{split}
 \|\p \hat{\mr A}_i\,\p^3W\|_{L^2}
 &\leq\|\p \hat{\mr A}_i\|_{L^\infty}\|\p^3W\|_{L^2}
 \leq C\|W\|_{H^3},\\
 \|\p^2\hat{\mr A}_i\,\p^2W\|_{L^2}
 &\leq\|\p^2\hat{\mr A}_i\|_{L^\infty}\|\p^2W\|_{L^2}
 \leq C\|W\|_{H^3},\\
 \|\p^3\hat{\mr A}_i\,\p W\|_{L^2}
 &\leq\|\p^3\hat{\mr A}_i\|_{L^4}\|\p W\|_{L^4}
 \leq C\|W\|_{H^3}.
\end{split}
\end{equation*}
The estimates with $\hat{\mr A}_i$ replaced by $\bar{\mr A}_i$ or
$\hat{\mr A}_i-\bar{\mr A}_i$ follow from their $H^4$ bounds. The last term in
\eqref{eq:lin-rad-rem} satisfies
\begin{equation*}
 \|\p_r^{m-1}\p_\tau^\al(\hat{\mr A}_0W)\|_{L^2}
 \leq C\|\hat{\mr A}_0\|_{H^4}\|W\|_{H^{k-1}}.
\end{equation*}
For $k=1$ there is no commutator; the remainder is $-\hat{\mr A}_0W$.
For $k=2,3$, the products are estimated by the same embeddings.
Consequently,
\begin{equation}\label{eq:lin-rad-remEst}
 \sum_{|\al|=k-m}\|F_{m,\al}\|_{L^2(\Om)}
 \leq C\|W\|_{H^{k-1}(\Om)}.
\end{equation}

Multiplying \eqref{eq:lin-rad-diffd} by
$\bar{\mr A}_1^{-1}$ and using
\eqref{eq:lin-rad-remEst} gives
\begin{equation}\label{eq:lin-rad-indStep}
 \begin{split}
 \sum_{|\al|=k-m}
       \|\p_r^m\p_\tau^\al W\|_{L^2}\leq 
       &C\de_*
       \sum_{|\al|=k-m}
       \|\p_r^m\p_\tau^\al W\|_{L^2}\\
 &+ C\left(
       \sum_{|\beta|=k-m+1}
       \|\p_r^{m-1}\p_\tau^\beta W\|_{L^2}
       +\|F\|_{H^{k-1}}+\|W\|_{H^{k-1}}\right).
 \end{split}
\end{equation}
Choose $\de_*$ so that $C\de_*\le1/2$ and absorb the first
term on the right. For each $k$, apply
\eqref{eq:lin-rad-indStep} successively with
$m=1,\ldots,k$. This gives
\begin{equation}\label{eq:lin-rad-ind}
 \begin{split}
 &\sum_{m=0}^k\sum_{|\al|=k-m}
        \|\p_r^m\p_\tau^\al W\|_{L^2}
 \leq C\left(
       \sum_{|\al|=k}\|\p_\tau^\al W\|_{L^2}
       +\|F\|_{H^{k-1}}+\|W\|_{H^{k-1}}\right).
 \end{split}
\end{equation}

\emph{Step 3. Increase the total derivative order.}
At $k=1$, \eqref{eq:lin-rad-ind} bounds all first
coordinate derivatives by the first tangential derivatives,
$\|F\|_{L^2}$, and $\|W\|_{L^2}$. Applying the same identity
successively for $k=2,3,4$ gives
\begin{equation}\label{eq:lin-rad-allOrd}
 \|W\|_{H^k(\Om)}
 \le C\left(
    \sum_{|\al|\le k}\|\p_\tau^\al W\|_{L^2(\Om)}
    +\|F\|_{H^{k-1}(\Om)}\right),
 \qquad 1\le k\le4.
\end{equation}
Here the tangential sum includes $\|W\|_{L^2}$. Taking $k=4$
in \eqref{eq:lin-rad-allOrd} proves
\eqref{eq:lin-full-tan}.
\end{proof}

\begin{proposition}[A priori estimate]\label{prop:lin-apr}
Under \eqref{eq:lin-sm-inp}, every smooth periodic solution of
\eqref{eq:frz}--\eqref{eq:frz-bc} satisfies
\eqref{eq:H4-lin}. The constant is uniform over the stated
coefficient neighborhood and does not depend on higher norms of the
smooth coefficients or data.
\end{proposition}
\begin{proof}
Substitute \eqref{eq:lin-tan-bnd} into
\eqref{eq:lin-full-tan}. This gives
\begin{equation*}
\begin{split}
 \|W\|_{H^4(\Om)}
 \le{}&C\left(
 \|F\|_{H^4(\Om)}+\|W_1^0\|_{H^4(\Si)}
 +\sum_{k=2}^5\|W_k^1\|_{H^4(\Si)}\right)
 +C\de_*\|W\|_{H^4(\Om)}.
\end{split}
\end{equation*}
Choose $\de_*$ small enough to absorb the last term. Substituting
this bound for $\|W\|_{H^4}$ into
\eqref{eq:lin-tan-bnd} gives the boundary estimates in
\eqref{eq:H4-lin}.
\end{proof}

\subsubsection{Solvability of the linear problem}

We solve the projected problem \eqref{eq:lin-gal} and use the
uniform estimate \eqref{eq:lin-unif-gal} to pass to the limit.
For $N\ge1$, define the two scalar spaces
\begin{equation}\label{eq:four-space-th}
 E_{2,N}=\operatorname{span}_{\mb R}
 \{1,\cos(k\th),\sin(k\th):1\le k\le N\},
\end{equation}
\begin{equation}\label{eq:four-space-ax}
 E_{3,N}=\operatorname{span}_{\mb R}
 \left\{1,\cos\frac{2\pi l x_3}{L},
                \sin\frac{2\pi l x_3}{L}:1\le l\le N\right\}.
\end{equation}
Their products generate the scalar space
\begin{equation}\label{eq:four-space}
 E_N=\operatorname{span}_{\mb R}
       \{f(\th)g(x_3):f\in E_{2,N},\ g\in E_{3,N}\}
       \subset L^2(\Si;\mb R).
\end{equation}
Each space in \eqref{eq:four-space-th}--\eqref{eq:four-space-ax}
has dimension $2N+1$. Hence
\begin{equation}\label{eq:four-dim}
 d_N:=\dim_{\mb R}E_N=(2N+1)^2.
\end{equation}
For the five unknown components we use
\begin{equation}\label{eq:four-vec-space}
 E_N^5=\{(v_1,v_2,v_3,v_4,v_5)^T:v_k\in E_N,\ 1\le k\le5\}
       \subset L^2(\Si;\mb R^5).
\end{equation}
Choose a real orthonormal basis $\{\psi_i\}_{i=1}^{d_N}$ of $E_N$.
For real scalar functions $f,g\in L^2(\Si)$, write
\[
  \lra{f,g}_\Si=\int_\Si f g\dd\th\dd x_3.
\]
When $f$ is scalar and $g$ is vector- or matrix-valued, the pairing
is taken componentwise.
The orthogonal projection is
\begin{equation}\label{eq:four-prj}
\begin{aligned}
 \Pi_N:L^2(\Si;\mb R)&\longrightarrow E_N,\\
 f&\longmapsto
 \sum_{i=1}^{d_N}\lra{\psi_i,f}_\Si\psi_i.
\end{aligned}
\end{equation}
The same notation denotes its componentwise action from
$L^2(\Si;\mb R^5)$ to $E_N^5$. For functions on $\Om$,
\eqref{eq:four-prj} is applied at each fixed $r$.
The projection is independent of $r$ and the Fourier truncation
commutes with both tangential derivatives. Thus
\begin{equation}\label{eq:four-der-comm}
 \p_r^m\p_\tau^\al\Pi_N f
 =\Pi_N\p_r^m\p_\tau^\al f.
\end{equation}
Orthogonality also gives
\begin{equation}\label{eq:four-ctr}
 \|\Pi_N f\|_{L^2(\Si)}\le\|f\|_{L^2(\Si)}.
\end{equation}
Combining \eqref{eq:four-der-comm} and
\eqref{eq:four-ctr} gives the same inequality for the
Sobolev norms used below.

We seek a smooth $E_N^5$-valued function $W_N$ on the closed radial interval satisfying
\begin{equation}\label{eq:lin-gal}
\begin{cases}
 \Pi_N\bigl(\hat{\mr A}_1\p_rW_N
       +\hat{\mr A}_2\p_\th W_N
       +\hat{\mr A}_3\p_3W_N
       +\hat{\mr A}_0W_N\bigr)=\Pi_NF,\quad
       r_0<r<r_1,\\
 W_{1,N}=\Pi_NW_1^0,\quad r=r_0,\\
 W_{k,N}=\Pi_NW_k^1,\quad r=r_1,\, k=2,3,4,5.
\end{cases}
\end{equation}

\begin{lemma}[The projected problem]\label{lem:lin-gal}
Let $\hat W,F,W_1^0,W_k^1$, $k=2,3,4,5$, be smooth periodic
functions on their respective closed domains, and assume
\eqref{eq:lin-sm-inp}. For each $N\ge1$, the problem
\eqref{eq:lin-gal} has a unique real solution $W_N$ with values in $E_N^5$, smooth up to both endpoints. Moreover,
\begin{equation}\label{eq:lin-unif-gal}
\begin{split}
 &\|W_N\|_{H^4(\Om)}
 +\sum_{j=0}^1\|W_N|_{\Ga_j}\|_{H^4(\Si)}\\
 \le& C\left(
 \|F\|_{H^4(\Om)}+\|W_1^0\|_{H^4(\Si)}
 +\sum_{k=2}^5\|W_k^1\|_{H^4(\Si)}\right).
\end{split}
\end{equation}
Both $\de_*$ and $C$ are independent of $N$. The constant $C$
depends only on the background flow, $\ga$, and $\Om$, and is
independent of higher norms of the smooth input and data.
\end{lemma}
\begin{proof}
\emph{Step 1. Solve the finite system for arbitrary initial values.}
Since $\p_rW_N(r,\cdot)\in E_N^5$, its coefficient in
\eqref{eq:lin-gal} is the operator
\begin{equation}\label{eq:lin-prj-radDef}
\begin{aligned}
 \mr A_{1,N}(r):E_N^5&\longrightarrow E_N^5,\\
 v&\longmapsto\Pi_N\bigl(\hat{\mr A}_1(r,\cdot)v\bigr).
\end{aligned}
\end{equation}
For every $v\in L^2(\Si;\mb R^5)$, the background coefficients
can be moved outside the integrals in \eqref{eq:four-prj}:
\begin{equation}\label{eq:lin-prj-bg}
 \Pi_N(\bar{\mr A}_1v)=\bar{\mr A}_1\Pi_Nv.
\end{equation}
The identity \eqref{eq:lin-prj-bg} holds also with
$\bar{\mr A}_1^{-1}$ in place of $\bar{\mr A}_1$.
For $v\in E_N^5$, use $\Pi_Nv=v$ in
\eqref{eq:lin-prj-radDef} to obtain
\begin{equation}\label{eq:lin-prj-radMat}
 \mr A_{1,N}
 =\bar{\mr A}_1
   +\Pi_N(\hat{\mr A}_1-\bar{\mr A}_1)\Pi_N
 \quad\hbox{on }E_N^5.
\end{equation}
All operator norms on $E_N^5$ in this proof are induced by the
$L^2(\Si;\mb R^5)$ norm. In particular,
\begin{equation}\label{eq:lin-prj-small}
\begin{split}
 &\|\bar{\mr A}_1^{-1}\Pi_N
       (\hat{\mr A}_1-\bar{\mr A}_1)\Pi_N
       \|_{E_N^5\to E_N^5}\\
\le&
 \sup_{r_0\le r\le r_1}\|\bar{\mr A}_1^{-1}(r)\|
 \|\hat{\mr A}_1-\bar{\mr A}_1\|_{L^\infty(\Om)}
 \le C\de_*.
\end{split}
\end{equation}
Choose $\de_*$ so that $C\de_*\le1/2$. Rearranging
\eqref{eq:lin-prj-radMat} and using
\eqref{eq:lin-prj-small}, for every $v\in E_N^5$ we get
\begin{equation}\label{eq:lin-prj-lowBnd}
 \|v\|_{L^2(\Si)}
 \le 2\sup_r\|\bar{\mr A}_1^{-1}(r)\|
          \|\mr A_{1,N}v\|_{L^2(\Si)}.
\end{equation}
Thus $\mr A_{1,N}$ is injective on $E_N^5$. Since its domain
and target are the same finite-dimensional space, it is invertible,
and \eqref{eq:lin-prj-lowBnd} gives
\begin{equation}\label{eq:lin-prj-inv}
 \sup_{N,r}\|\mr A_{1,N}(r)^{-1}\|_{E_N^5\to E_N^5}
 \le 2\sup_r\|\bar{\mr A}_1^{-1}(r)\|.
\end{equation}

Expand the unknown as
\begin{equation}\label{eq:lin-four-exp}
 W_N(r,\th,x_3)
 =\sum_{j=1}^{d_N}q_j(r)\psi_j(\th,x_3),
 \qquad q_j(r)\in\mb R^5.
\end{equation}
The basis is independent of $r$, so
\begin{equation}\label{eq:lin-four-radDer}
 \p_rW_N=\sum_{j=1}^{d_N}q_j'(r)\psi_j.
\end{equation}
Testing the first equation of \eqref{eq:lin-gal} against
$\psi_i,\,i=1,\ldots,d_N$, and substituting \eqref{eq:lin-four-exp}--\eqref{eq:lin-four-radDer}
gives
\begin{equation}\label{eq:lin-four-ode}
\begin{aligned}
 \sum_{j=1}^{d_N}\Bigl\{&
   \lra{\psi_i,\hat{\mr A}_1\psi_j}_\Si q_j'(r)\\
 &+\lra{\psi_i,\hat{\mr A}_2\p_\th\psi_j
          +\hat{\mr A}_3\p_3\psi_j+\hat{\mr A}_0\psi_j}_\Si q_j(r)
 \Bigr\}=\lra{\psi_i,F}_\Si.
\end{aligned}
\end{equation}
The $(i,j)$ block multiplying $q'_j$ in the $i$th equation is
$\lra{\psi_i,\hat{\mr A}_1\psi_j}_\Si$.
The full derivative matrix has size $5d_N\times5d_N$, and orthonormality gives
\begin{equation*}
 \left\|\sum_{j=1}^{d_N}q_j\psi_j\right\|_{L^2(\Si;\mb R^5)}^2
 =\sum_{j=1}^{d_N}|q_j|^2.
\end{equation*}
Thus \eqref{eq:lin-prj-inv} also bounds the inverse
of the full derivative matrix in \eqref{eq:lin-four-ode}. The linear ordinary
differential system \eqref{eq:lin-four-ode} therefore has a unique
solution up to both radial endpoints for every initial coefficient vector
\begin{equation}\label{eq:lin-four-init}
\begin{aligned}
 q&=(q_1^0,\ldots,q_{d_N}^0)^T\in\mb R^{5d_N},\\
 q_j(r_0)&=q_j^0,\qquad j=1,\ldots,d_N.
\end{aligned}
\end{equation}

\emph{Step 2. Choose the initial vector to satisfy both boundary conditions.}
For the homogeneous system \eqref{eq:lin-four-ode}, let $W_N^q$
be the solution with initial coefficients \eqref{eq:lin-four-init}.
Define the linear map
\begin{equation}\label{eq:lin-fin-bcMap}
\begin{aligned}
 \ml T_N:\mb R^{5d_N}&\longrightarrow E_N\times E_N^4,\\
 q&\longmapsto
 \left((W_N^q)_1|_{\Ga_0},
            \bigl((W_N^q)_k|_{\Ga_1}\bigr)_{k=2}^5\right).
\end{aligned}
\end{equation}
The target consists of one $E_N$ function on $\Ga_0$ and four
$E_N$ functions on $\Ga_1$. Consequently,
\begin{equation}\label{eq:lin-bc-mapDim}
 \dim\mb R^{5d_N}=\dim(E_N\times E_N^4)=5d_N.
\end{equation}
If $\ml T_Nq=0$, then
\begin{equation}\label{eq:lin-prj-zeroBc}
\begin{cases}
 (W_N^q)_1=0,&r=r_0,\\
 (W_N^q)_k=0,&r=r_1,\quad k=2,3,4,5.
\end{cases}
\end{equation}
For real vector fields $v,G\in L^2(\Si;\mb R^5)$, set
$\lra{v,G}_\Si=\int_\Si v\cdot G\dd\th\dd x_3$.
By orthogonality,
\begin{equation}\label{eq:lin-prj-test}
 \lra{v,\Pi_N G}_\Si=\lra{\Pi_N v,G}_\Si=\lra{v,G}_\Si,
 \qquad v\in E_N^5.
\end{equation}
Apply \eqref{eq:lin-prj-test} with $v=W_N^q$ to the homogeneous
projected equation. Integration in $r$ gives precisely
\eqref{eq:frz-eng}, with $W=W_N^q$ and $F=0$. By
\eqref{eq:bulk-pos}, \eqref{eq:frz-bc0},
\eqref{eq:frz-bc1}, and
\eqref{eq:lin-prj-zeroBc},
\begin{equation}\label{eq:lin-prj-zeroEng}
 C^{-1}\|W_N^q\|_{L^2(\Om)}^2
 +C^{-1}\sum_{j=0}^1\|W_N^q|_{\Ga_j}\|_{L^2(\Si)}^2\le0.
\end{equation}
Thus $W_N^q=0$. The uniqueness of the expansion
\eqref{eq:lin-four-exp} gives $q=0$. The map
\eqref{eq:lin-fin-bcMap} is injective, and
\eqref{eq:lin-bc-mapDim} implies that it is surjective.

For a nonzero source, first solve \eqref{eq:lin-four-ode} with
zero initial coefficients and denote this particular solution by $W_N^*$.
Choose $q$ from the now invertible map \eqref{eq:lin-fin-bcMap}:
\begin{equation*}
 \ml T_Nq
 =\left(\Pi_NW_1^0-W_{1,N}^*|_{\Ga_0},
       \bigl(\Pi_NW_k^1-W_{k,N}^*|_{\Ga_1}\bigr)_{k=2}^5\right).
\end{equation*}
Then $W_N=W_N^*+W_N^q$ satisfies \eqref{eq:lin-gal}.
Equation \eqref{eq:lin-prj-zeroEng} applied to the difference
of two solutions proves uniqueness.

\emph{Step 3. Obtain estimates independent of the projection dimension.}
By \eqref{eq:four-der-comm}, the differentiated projected
equation is
\begin{equation}\label{eq:lin-prj-tan}
\begin{split}
 \Pi_N\bigl(&\hat{\mr A}_1\p_r\p_\tau^\al W_N
 +\hat{\mr A}_2\p_\th\p_\tau^\al W_N
 +\hat{\mr A}_3\p_3\p_\tau^\al W_N
 +\hat{\mr A}_0\p_\tau^\al W_N\bigr)
 =\Pi_N(\p_\tau^\al F+F_{\al,N}),
\end{split}
\end{equation}
where $F_{\al,N}$ is defined by
\eqref{eq:lin-tan-comm} with $W_N$ in place of $W$.
Equation \eqref{eq:lin-tan-src} gives
\begin{equation*}
 \|F_{\al,N}\|_{L^2(\Om)}
 \le C\de_*\|W_N\|_{H^4(\Om)}.
\end{equation*}
The vector $\p_\tau^\al W_N$ belongs to $E_N^5$ at every $r$.
Use \eqref{eq:lin-prj-test} with this vector as the test
function. The integrations giving \eqref{eq:frz-eng} and
\eqref{eq:lin-tan-single} therefore apply to
\eqref{eq:lin-prj-tan}. Its prescribed boundary
values are the projections of the differentiated data in
\eqref{eq:lin-1-tanBc}. By
\eqref{eq:four-ctr} and summation over $|\al|\le4$,
\begin{equation}\label{eq:lin-prj-tanBnd}
\begin{split}
 &\sum_{|\al|\le4}\|\p_\tau^\al W_N\|_{L^2(\Om)}
 +\sum_{j=0}^1\|W_N|_{\Ga_j}\|_{H^4(\Si)}\\
 \le& C\left(
 \|F\|_{H^4(\Om)}+\|W_1^0\|_{H^4(\Si)}
 +\sum_{k=2}^5\|W_k^1\|_{H^4(\Si)}
 +\de_*\|W_N\|_{H^4(\Om)}\right).
\end{split}
\end{equation}

For the radial derivatives, \eqref{eq:lin-gal} and
\eqref{eq:lin-prj-bg} give
\begin{equation}\label{eq:lin-prj-nor}
\begin{split}
 \bar{\mr A}_1\p_rW_N
 ={}&\Pi_NF
 -\Pi_N\bigl(\hat{\mr A}_2\p_\th W_N
             +\hat{\mr A}_3\p_3W_N
             +\hat{\mr A}_0W_N\bigr)\\
 &-\Pi_N\bigl((\hat{\mr A}_1-\bar{\mr A}_1)
                   \p_rW_N\bigr).
\end{split}
\end{equation}
Apply $\p_r^{m-1}\p_\tau^\al$ to
\eqref{eq:lin-prj-nor}, with
$1\le m\le k\le4$ and $|\al|=k-m$.
Equations \eqref{eq:four-der-comm} and
\eqref{eq:four-ctr} give
\begin{equation*}
\begin{split}
 &\left\|\bar{\mr A}_1^{-1}\Pi_N
   \bigl((\hat{\mr A}_1-\bar{\mr A}_1)
          \p_r^m\p_\tau^\al W_N\bigr)\right\|_{L^2}
\le C\de_*
       \|\p_r^m\p_\tau^\al W_N\|_{L^2}.
\end{split}
\end{equation*}
The remaining products are the projections of those in
\eqref{eq:lin-rad-rem}. Their norms are bounded by
\eqref{eq:lin-rad-remEst} and
\eqref{eq:four-ctr}. Hence the induction
\eqref{eq:lin-rad-indStep}--\eqref{eq:lin-rad-allOrd}
gives
\begin{equation}\label{eq:lin-prj-radBnd}
 \|W_N\|_{H^4(\Om)}
 \le C\left(
 \sum_{|\al|\le4}\|\p_\tau^\al W_N\|_{L^2(\Om)}
 +\|F\|_{H^3(\Om)}\right).
\end{equation}
Substitute \eqref{eq:lin-prj-tanBnd} into
\eqref{eq:lin-prj-radBnd} and absorb the resulting
$C\de_*\|W_N\|_{H^4}$ term. Returning to
\eqref{eq:lin-prj-tanBnd} proves
\eqref{eq:lin-unif-gal}. Every constant used in this step
comes from the coefficient bounds, \eqref{eq:four-ctr},
and Lemmas~\ref{lem:lin-tan}--\ref{lem:lin-rad}; it is
independent of $N$.
\end{proof}

\begin{proof}[Proof of Proposition~\ref{prop:lin}]
\emph{Step 1. Pass to the limit in the projected equation for smooth data.}
First assume that the fixed input and all data are smooth. By
Lemma~\ref{lem:lin-gal}, a subsequence satisfies
\begin{equation}\label{eq:lin-weak-int}
 W_N\rightharpoonup W\quad\hbox{in }H^4(\Om)^5.
\end{equation}
The same subsequence can be chosen so that
\begin{equation}\label{eq:lin-weak-bc}
 W_N|_{\Ga_j}\rightharpoonup W_j^b
 \quad\hbox{in }H^4(\Si)^5,
 \qquad j=0,1.
\end{equation}
Fix $K\ge1$ and a test function
\begin{equation}\label{eq:lin-lim-testSpace}
 \vphi\in C_c^\infty((r_0,r_1);E_K^5).
\end{equation}
For $N\ge K$, $\Pi_N\vphi=\vphi$. Testing
\eqref{eq:lin-gal} and using
\eqref{eq:lin-prj-test} gives
\begin{equation}\label{eq:lin-prj-weakEq}
\begin{split}
 \int_\Om\vphi^T\bigl(
 &\hat{\mr A}_1\p_rW_N
 +\hat{\mr A}_2\p_\th W_N
 +\hat{\mr A}_3\p_3W_N
 +\hat{\mr A}_0W_N\bigr)
                   \dd r\dd\th\dd x_3
 =\int_\Om\vphi^TF\dd r\dd\th\dd x_3.
\end{split}
\end{equation}
The coefficients are fixed as $N$ varies. For example,
\begin{equation*}
 \hat{\mr A}_1\p_rW_N
 \rightharpoonup\hat{\mr A}_1\p_rW
 \quad\hbox{in }L^2(\Om)^5.
\end{equation*}
The other terms of \eqref{eq:lin-prj-weakEq} converge
in the same way by \eqref{eq:lin-weak-int}. The limit therefore
satisfies \eqref{eq:frz} when tested against
\eqref{eq:lin-lim-testSpace}. Finite Fourier sums are dense in
the smooth periodic test functions, so \eqref{eq:frz} holds in
$\Om$ in the sense of distributions.

\emph{Step 2. Identify the boundary values and retain the estimate.}
The trace map $H^4(\Om)^5\to H^{7/2}(\Si)^5$ is continuous.
Equation \eqref{eq:lin-weak-int} thus gives
\begin{equation}\label{eq:lin-int-traceLim}
 W_N|_{\Ga_j}\rightharpoonup W|_{\Ga_j}
 \quad\hbox{in }H^{7/2}(\Si)^5.
\end{equation}
Equation \eqref{eq:lin-weak-bc} gives the weak limit $W_j^b$
in the same space. Uniqueness of the weak limit yields
\begin{equation}\label{eq:lin-trace-id}
 W_j^b=W|_{\Ga_j},\qquad j=0,1.
\end{equation}
In particular, the traces of $W$ belong to $H^4(\Si)^5$.
The Fourier projections of the prescribed data satisfy
\begin{align}
&\Pi_NW_1^0\longrightarrow W_1^0
 \quad\hbox{in }H^4(\Si),\label{eq:lin-prj-exitLim}\\
 &\Pi_NW_k^1\longrightarrow W_k^1
 \quad\hbox{in }H^4(\Si),
 \qquad k=2,3,4,5.\label{eq:lin-prj-inLim}
\end{align}
Thus \eqref{eq:lin-gal},
\eqref{eq:lin-trace-id}, and
\eqref{eq:lin-prj-exitLim}--\eqref{eq:lin-prj-inLim}
give precisely \eqref{eq:frz-bc}. Finally,
\begin{equation}\label{eq:lin-lim-est}
\begin{split}
 &\|W\|_{H^4(\Om)}
 +\sum_{j=0}^1\|W|_{\Ga_j}\|_{H^4(\Si)}
\le\liminf_{N\to\infty}
 \left(\|W_N\|_{H^4(\Om)}
       +\sum_{j=0}^1\|W_N|_{\Ga_j}\|_{H^4(\Si)}\right).
\end{split}
\end{equation}
Combining \eqref{eq:lin-lim-est} with
\eqref{eq:lin-unif-gal} proves \eqref{eq:H4-lin}
for smooth input and data.

\emph{Step 3. Approximate the input and data in their stated spaces.}
For the input and data of Proposition~\ref{prop:lin}, take smooth
periodic approximations satisfying
\begin{align}
 \hat W^{(l)}\longrightarrow\hat W
 \quad\hbox{in }H^4(\Om)^5,\label{eq:lin-sm-inpLim}\\
 F^{(l)}\longrightarrow F,
 \quad\hbox{in }H^4(\Om)^5,\label{eq:lin-sm-srcLim}
\end{align}
and
\begin{equation}\label{eq:lin-sm-dataLim}
\begin{cases}
 W_1^{0,(l)}\longrightarrow W_1^0&\text{in }H^4(\Si),\\
 W_k^{1,(l)}\longrightarrow W_k^1&\text{in }H^4(\Si),
                  \quad k=2,3,4,5.
\end{cases}
\end{equation}
By \eqref{eq:lin-small-inp} and
\eqref{eq:lin-sm-inpLim}, after discarding finitely many terms,
\begin{equation}\label{eq:lin-smth-marg}
 \|\hat W^{(l)}\|_{H^4(\Om)}\le2\de_*.
\end{equation}
This is the neighborhood already allowed in
\eqref{eq:lin-sm-inp}. Steps 1 and 2 therefore supply a solution
$W^{(l)}$ of the unprojected problem with these smooth coefficients and
data. Define
\begin{equation}\label{eq:lin-sm-coef}
 \hat{\mr A}_i^{(l)}
 =\mr A_i(\hat W^{(l)},r),
 \qquad i=0,1,2,3.
\end{equation}
Smooth dependence of \eqref{eq:A-coef} gives
\begin{equation*}
 \hat{\mr A}_i^{(l)}\longrightarrow\hat{\mr A}_i
 \quad\hbox{in }H^4(\Om)\text{ and }C^1(\overline\Om).
\end{equation*}
The estimate \eqref{eq:H4-lin} is uniform by
\eqref{eq:lin-smth-marg}. Hence a subsequence of $W^{(l)}$
and its traces converges weakly in the spaces of
\eqref{eq:lin-weak-int}--\eqref{eq:lin-weak-bc}.
For the radial product, write
\begin{equation}\label{eq:lin-var-coefSplit}
\begin{split}
 \hat{\mr A}_1^{(l)}\p_rW^{(l)}
 =\hat{\mr A}_1\p_rW^{(l)}+(\hat{\mr A}_1^{(l)}-\hat{\mr A}_1)\p_rW^{(l)}.
\end{split}
\end{equation}
The second term satisfies
\begin{equation*}
\begin{split}
 \|(\hat{\mr A}_1^{(l)}-\hat{\mr A}_1)
                         \p_rW^{(l)}\|_{L^2}\le
 \|\hat{\mr A}_1^{(l)}-\hat{\mr A}_1\|_{L^\infty}
 \|\p_rW^{(l)}\|_{L^2}\longrightarrow0.
\end{split}
\end{equation*}
The first term in \eqref{eq:lin-var-coefSplit} converges
weakly to $\hat{\mr A}_1\p_rW$. Applying the same
split to the other three terms gives \eqref{eq:frz} in the limit.
Equations \eqref{eq:lin-sm-dataLim} and
\eqref{eq:lin-int-traceLim}--\eqref{eq:lin-trace-id}
give \eqref{eq:frz-bc}. The argument of
\eqref{eq:lin-lim-est} preserves \eqref{eq:H4-lin}. The uniqueness follows directly from Lemma~\ref{lem:bas-frz}.

%If $W$ and $\tilde W$ solve the same linear problem, their difference satisfies \eqref{eq:frz} with zero source and homogeneous \eqref{eq:frz-bc}. Lemma~\ref{lem:bas-frz} gives
%\begin{equation*}
%\|W-\tilde W\|_{L^2(\Om)}=0.
%\end{equation*}
%This proves Proposition~\ref{prop:lin}.
\end{proof}

%For completeness, the same estimates give the higher regularity stated in Remark~\ref{rem:high-reg}. Fix an integer $m\ge4$; the constants may also depend on $m$. Assume that the input is small in $H^m(\Om)$ and that the source and boundary data belong to the corresponding $H^m$ spaces. Replace $4$ by $m$ in the tangential differentiation and radial induction above. Since the background coefficients depend only on $r$, the commutator terms satisfy
%\begin{equation*}
% \|F_\al\|_{L^2(\Om)}
% \le C\|\hat W\|_{H^m(\Om)}\|W\|_{H^m(\Om)},
% \qquad 1\le|\al|\le m,
%\end{equation*}
%with $F_\al$ defined in \eqref{eq:lin-tan-comm}. The three dimensional Sobolev product estimates used in \eqref{eq:lin-prod-14}--\eqref{eq:lin-prod-41} remain valid for $m\ge4$. For fixed $m$, the last term is absorbed by choosing the $H^m$ input small enough. The projected construction then gives the analogue of \eqref{eq:H4-lin} at order $m$. The nonlinear source contains no derivatives of the input, so the iteration below can be carried out in an $H^m$ ball, with the same $L^2$ contraction. This proves the stated extension; it does not require an additional boundary condition.

\subsection{The nonlinear iteration}
\label{ss:nl-iter}

We construct the solution in Theorem~\ref{thm:main} using
the exact system \eqref{eq:W-nl-sys} and the reconstruction
\eqref{eq:state-rec}. Decrease $\de_*$, if necessary, so
that Proposition~\ref{prop:lin} applies whenever
$\|\hat W\|_{H^4(\Om)}\leq\de_*$ and
\eqref{eq:state-rec} remains in the positive-state
neighborhood used to define $J$ and $H$.

\subsubsection{Estimates for the source and the iteration map}

For $0<\de\leq\de_*$, define
\begin{equation}\label{eq:iter-space}
 \ml X_\de
 =\left\{W\in H^4(\Om;\mb R^5):
                  \|W\|_{H^4(\Om)}\leq\de\right\}.
\end{equation}
We estimate the source \eqref{eq:nl-src} on $\ml X_\de$ and impose
\eqref{eq:W-ex-bc} on the output of the iteration.

\begin{lemma}\label{lem:nl-src}
There is a constant $C$, uniform for $0<\de\leq\de_*$, such that
the source in \eqref{eq:nl-src} satisfies
\begin{equation}\label{eq:nl-src-H4}
 \|F(W,r)\|_{H^4(\Om)}
 \leq C\|W\|_{H^4(\Om)}^2,
\end{equation}
for any $W\in\ml X_\de$. Furthermore, for $\hat W^{(1)},\hat W^{(2)}\in\ml X_\de$,
\begin{equation}\label{eq:nl-src-L2}
 \begin{split}
 &\|F(\hat W^{(1)},r)-F(\hat W^{(2)},r)\|_{L^2(\Om)}
\leq C\de
       \|\hat W^{(1)}-\hat W^{(2)}\|_{L^2(\Om)}.
 \end{split}
\end{equation}
For each $i=0,1,2,3$, the coefficient matrices satisfy
\begin{equation}\label{eq:nl-coef-diff}
 \begin{split}
 &\|\mr A_i(\hat W^{(1)},r)
                 -\mr A_i(\hat W^{(2)},r)\|_{L^2(\Om)}\leq C
       \|\hat W^{(1)}-\hat W^{(2)}\|_{L^2(\Om)}.
 \end{split}
\end{equation}
\end{lemma}

\begin{proof}
\emph{Step 1. The source vanishes to second order.}
Equations \eqref{eq:N-zero}, \eqref{eq:N-lin}, and
\eqref{eq:nl-src} imply
\begin{equation*}
 F(0,r)=0.
\end{equation*}
In differentiating \eqref{eq:nl-src}, the derivative of
$rJ^TH$ multiplies $\dot N-N$, which vanishes at $W=0$, whereas
\[
 \p_W(\dot N-N)(0,r)=N_W(0,r)-N_W(0,r)=0.
\]
Consequently,
\begin{equation}\label{eq:nl-src-linZero}
 F_W(0,r)=0.
\end{equation}
Taylor's formula gives the explicit expression
\begin{equation}\label{eq:nl-src-tay}
 F_i(W,r)
 =\sum_{k,l=1}^5 W_kW_l
   \int_0^1(1-t)
       \p_{W_k}\p_{W_l}F_i(tW,r)\dd t,
 \qquad i=1,\ldots,5.
\end{equation}
The coefficient functions in \eqref{eq:nl-src-tay} have
uniform $H^4(\Om)$ bounds on $\ml X_{\de_*}$. Since products
of $H^4(\Om)$ functions remain in $H^4(\Om)$,
\begin{equation}\label{eq:nl-src-prod}
 \begin{split}
 \|F(W,r)\|_{H^4}
 &\leq C\sum_{k,l=1}^5\|W_kW_l\|_{H^4}
\leq C\|W\|_{H^4}^2.
 \end{split}
\end{equation}
This proves \eqref{eq:nl-src-H4}.
The factors in \eqref{eq:nl-src-tay} depend on $W$ and $r$,
with no derivatives of $W$. Thus
\eqref{eq:nl-src-prod} estimates all five components at
order four.

\emph{Step 2. Differences of sources and coefficients.}
By \eqref{eq:nl-src-linZero},
\begin{equation*}
 \begin{split}
 &F(\hat W^{(1)},r)-F(\hat W^{(2)},r)\\
=&\int_0^1
\lrb{F_W\bigl(\hat W^{(2)}
          +t(\hat W^{(1)}-\hat W^{(2)}),r\bigr)
 -F_W(0,r)}
 (\hat W^{(1)}-\hat W^{(2)})\dd t.
 \end{split}
\end{equation*}
The matrix in parentheses satisfies the pointwise bound
\[
 \left|
 F_W\bigl(\hat W^{(2)}
          +t(\hat W^{(1)}-\hat W^{(2)}),r\bigr)
 -F_W(0,r)
 \right|
 \leq C\bigl(|\hat W^{(1)}|+|\hat W^{(2)}|\bigr).
\]
Hence
\begin{equation}\label{eq:nl-src-diffBnd}
 \begin{split}
 &\|F(\hat W^{(1)},r)-F(\hat W^{(2)},r)\|_{L^2}
\leq C
 \left(\|\hat W^{(1)}\|_{L^\infty}
       +\|\hat W^{(2)}\|_{L^\infty}\right)
 \|\hat W^{(1)}-\hat W^{(2)}\|_{L^2}.
 \end{split}
\end{equation}
The embedding $H^4(\Om)\hookrightarrow L^\infty(\Om)$ proves
\eqref{eq:nl-src-L2}. For the coefficients, the corresponding
formula is
\begin{equation*}
 \begin{split}
 &\mr A_i(\hat W^{(1)},r)
                   -\mr A_i(\hat W^{(2)},r)\\
 =&\int_0^1
 (\mr A_i)_W\bigl(\hat W^{(2)}
          +t(\hat W^{(1)}-\hat W^{(2)}),r\bigr)
          \lrb{\hat W^{(1)}-\hat W^{(2)}}\dd t.
 \end{split}
\end{equation*}
Uniform boundedness of $(\mr A_i)_W$ gives
\eqref{eq:nl-coef-diff}.
\end{proof}

For $\hat W\in\ml X_\de$, define
$\ml T(\hat W)=W$ by the linear boundary value problem
\begin{equation}\label{eq:iter-eq}
 \begin{split}
 &\hat{\mr A}_1\p_rW
  +\hat{\mr A}_2\p_\th W
  +\hat{\mr A}_3\p_3W
  +\hat{\mr A}_0W
=F(\hat W,r)
             \quad\text{in }\Om,
 \end{split}
\end{equation}
where $\hat{\mr A}_i=\mr A_i(\hat W,r)$, with
\begin{equation}\label{eq:iter-exit}
 W_1=\eps U_1^0
             \qquad\text{on }\Ga_0
\end{equation}
and
\begin{equation}\label{eq:iter-in}
W_k=\eps U_k^1,\,k=2,3,\,\, W_4=\eps B^1,\,W_5=\eps A^1,
\end{equation}
on $\Ga_1$.  These are exactly the values in \eqref{eq:W-data}, obtained from
\eqref{eq:bc-exit}--\eqref{eq:bc-in} by \eqref{eq:W-def}.

\begin{lemma}\label{lem:iter-map}
For $0<\de\leq\de_*$, the problem
\eqref{eq:iter-eq}--\eqref{eq:iter-in} has a unique
solution for every $\hat W\in\ml X_\de$. There are constants
$C_1\geq1$ and $C_2$, independent of $\de$, $\eps$, and the input in
$\ml X_\de$, such that
\begin{equation}\label{eq:iter-out}
 \begin{split}
 &\|\ml T(\hat W)\|_{H^4(\Om)}
   +\sum_{j=0}^1
       \|\ml T(\hat W)|_{\Ga_j}\|_{H^4(\Si)}
\leq C_1\eps+C_2\de^2.
 \end{split}
\end{equation}
In particular, take
\begin{equation}\label{eq:iter-rad}
 \de=2C_1\eps.
\end{equation}
For sufficiently small $\eps$,
\begin{equation}\label{eq:iter-self-map}
 \ml T(\ml X_\de)\subset\ml X_\de.
\end{equation}
\end{lemma}

\begin{proof}
By \eqref{eq:nl-src-H4}, the right-hand side of
\eqref{eq:iter-eq} belongs to $H^4(\Om)$. Proposition
\ref{prop:lin} gives existence, uniqueness, and
\begin{equation}\label{eq:iter-lin-est}
 \begin{split}
 &\|\ml T(\hat W)\|_{H^4(\Om)}
   +\sum_{j=0}^1
       \|\ml T(\hat W)|_{\Ga_j}\|_{H^4(\Si)}\\
 \leq& C\|F(\hat W,r)\|_{H^4(\Om)}
 +C\eps\|(U_1^0,U_2^1,U_3^1,A^1,B^1)\|_{H^4(\Si)}.
 \end{split}
\end{equation}
Combining \eqref{eq:iter-lin-est},
\eqref{eq:nl-src-H4}, and \eqref{eq:data-bnd} proves
\eqref{eq:iter-out}. Choose $\eps$ so that the radius
\eqref{eq:iter-rad} satisfies $\de\leq\de_*$ and
$C_2\de\leq1/2$. Then
\[
 \|\ml T(\hat W)\|_{H^4}
 \leq C_1\eps+C_2\de^2
 \leq\frac{\de}{2}+\frac{\de}{2}
 =\de,
\]
which proves \eqref{eq:iter-self-map}.
\end{proof}

\subsubsection{Convergence of the iteration}

To obtain a fixed point, we show that the map in
\eqref{eq:iter-self-map} is a contraction in $L^2(\Om)$.
Choose $\de$ by
\eqref{eq:iter-rad} and take $\eps$ small enough that
\eqref{eq:iter-self-map} holds.
We equip \eqref{eq:iter-space} with the distance
\begin{equation}\label{eq:iter-dist}
 d(W,\tilde W)=\|W-\tilde W\|_{L^2(\Om)}.
\end{equation}
The $H^4$ bound is retained in the definition of the set.

\begin{lemma}\label{lem:iter-ctr}
The space $(\ml X_\de,d)$ is complete. For
$\hat W^{(1)},\hat W^{(2)}\in\ml X_\de$, set
$W^{(j)}=\ml T(\hat W^{(j)})$, $j=1,2$. Then
\begin{equation}\label{eq:nl-ctr}
 \begin{split}
 &\|W^{(1)}-W^{(2)}\|_{L^2(\Om)}
  +\sum_{j=0}^1
      \|(W^{(1)}-W^{(2)})|_{\Ga_j}\|_{L^2(\Si)}
\leq C\de
       \|\hat W^{(1)}-\hat W^{(2)}\|_{L^2(\Om)}.
 \end{split}
\end{equation}
For $\de$ sufficiently small, $\ml T$ has a unique fixed point
in $\ml X_\de$.
\end{lemma}

\begin{proof}
\emph{Step 1. The equation for the difference of two outputs.}
Subtracting \eqref{eq:iter-eq} for the two inputs implies that $Y=W^{(1)}-W^{(2)}$ satisfies
\begin{equation}\label{eq:nl-diff-eq}
 \begin{split}
 &\lrb{\hat{\mr A}_1^1\p_r+\hat{\mr A}_2^1 \p_\th+\hat{\mr A}_3^1 \p_3 +\hat{\mr A}_0^1} Y=F(\hat W^{(1)},r)-F(\hat W^{(2)},r)-\ml R,
 \end{split}
\end{equation}
where
$\hat{\mr A}_i^j:=\mr A_i(\hat W^{(j)},r)$ for $i=0,1,2,3,\,j=1,2$, and
\begin{equation*}
 \ml R:=\lrb{(\hat{\mr A}_1^1-\hat{\mr A}_1^2)\p_r+(\hat{\mr A}_2^1-\hat{\mr A}_2^2)\p_\th+(\hat{\mr A}_3^1-\hat{\mr A}_3^2)\p_3+(\hat{\mr A}_0^1-\hat{\mr A}_0^2)}W^{(2)}.
\end{equation*}

The two outputs have identical prescribed boundary values, so
\begin{equation}\label{eq:nl-diff-bc}
 \begin{cases}
 Y_1=0,&\text{on }\Ga_0,\\
 Y_k=0,&\text{on }\Ga_1,\quad k=2,3,4,5.
 \end{cases}
\end{equation}
Parenthesized superscripts distinguish the two solutions. The boundary
superscripts in \eqref{eq:W-data} identify $r=r_0$ or $r=r_1$.

\emph{Step 2. Estimate every term on the right-hand side.}
By \eqref{eq:iter-self-map} and $H^4(\Om)\hookrightarrow
W^{1,\infty}(\Om)$,
\begin{equation}\label{eq:iter-grad-bnd}
 \|W^{(2)}\|_{W^{1,\infty}(\Om)}\leq C\de.
\end{equation}
%For example, the radial product in \eqref{eq:nl-diff-eq} satisfies
%\begin{equation}\label{eq:iter-rad-diffProd}
% \begin{split}
% &\left\|
% \bigl(\mr A_1(\hat W^{(1)},r)
%       -\mr A_1(\hat W^{(2)},r)\bigr)\p_rW^{(2)}
% \right\|_{L^2}\\
%v \leq&\|\mr A_1(\hat W^{(1)},r)-\mr A_1(\hat W^{(2)},r)\|_{L^2}\|\p_rW^{(2)}\|_{L^\infty}\\
%\leq& C\de\|\hat W^{(1)}-\hat W^{(2)}\|_{L^2}.
% \end{split}
%\end{equation}
%The same product estimate, with $\p_\th W^{(2)}$, $\p_3W^{(2)}$, and $W^{(2)}$, controls the other three coefficient differences by \eqref{eq:nl-coef-diff} and\eqref{eq:iter-grad-bnd}.

Lemma~\ref{lem:bas-frz}
therefore gives
\begin{equation}\label{eq:iter-diff-est}
 \begin{split}
 &\|Y\|_{L^2(\Om)}
  +\sum_{j=0}^1
      \|Y|_{\Ga_j}\|_{L^2(\Si)}\leq C
       \|F(\hat W^{(1)},r)-F(\hat W^{(2)},r)\|_{L^2}\\
 &\quad+C\|W^{(2)}\|_{W^{1,\infty}}
       \sum_{i=0}^3
       \|\mr A_i(\hat W^{(1)},r)
                   -\mr A_i(\hat W^{(2)},r)\|_{L^2}\\
 &\quad\leq C\de
       \|\hat W^{(1)}-\hat W^{(2)}\|_{L^2}.
 \end{split}
\end{equation}
This proves \eqref{eq:nl-ctr}. All derivatives of the
outputs in \eqref{eq:nl-diff-eq} are first derivatives
controlled by \eqref{eq:iter-grad-bnd}; no derivative of the
input difference is used in \eqref{eq:iter-diff-est}.

\emph{Step 3. Completeness and the fixed point.}
Let $W^{(l)}\in\ml X_\de$ be Cauchy for the distance
\eqref{eq:iter-dist}. For a subsequence,
\begin{equation*}
 \begin{aligned}
 W^{(l)}&\longrightarrow W
                  &&\text{in }L^2(\Om),\\
 W^{(l)}&\rightharpoonup W
                  &&\text{in }H^4(\Om).
 \end{aligned}
\end{equation*}
The weak limit in $H^4$ is the strong $L^2$ limit, and
\begin{equation*}
 \|W\|_{H^4(\Om)}
 \leq\liminf_{l\to\infty}\|W^{(l)}\|_{H^4(\Om)}
 \leq\de.
\end{equation*}
Thus $W\in\ml X_\de$, proving completeness.

Decrease $\eps$ in \eqref{eq:iter-rad} so that the coefficient
$C\de$ in \eqref{eq:nl-ctr} is at most $1/2$. Starting
from $W^{(0)}=0$, define
\begin{equation}\label{eq:iter-seq}
 W^{(l+1)}=\ml T(W^{(l)}).
\end{equation}
A standard argument shows that the sequence $W^{(l)}$ converges in $L^2$ to some
$W\in\ml X_\de$ and $W=\ml T(W)$. The uniqueness of the fixed point follows from the contraction.

%By \eqref{eq:iter-self-map}, all iterates belong to $\ml X_\de$, and \eqref{eq:nl-ctr} gives
%\begin{equation*}
% \|W^{(l+1)}-W^{(l)}\|_{L^2}\leq2^{-l}\|W^{(1)}-W^{(0)}\|_{L^2}.
%\end{equation*}
%Hence the sequence converges in $L^2$ to some $W\in\ml X_\de$. Applying \eqref{eq:nl-ctr} to $W^{(l)}$ and $W$ shows
%\[
 %\|\ml T(W^{(l)})-\ml T(W)\|_{L^2}
 %\leq\frac{1}{2}\|W^{(l)}-W\|_{L^2}\longrightarrow0.
%\]
%Together with \eqref{eq:iter-seq}, this proves $W=\ml T(W)$. Two fixed points satisfy
%\[
% \|W-\tilde W\|_{L^2}
% \leq\frac{1}{2}\|W-\tilde W\|_{L^2},
%\]
%and therefore coincide.
\end{proof}

\subsubsection{Recovery of the Euler solution}  We now revert to the original quantity $\ml U$ and proceed to prove the existence and uniqueness estimate of the solution asserted in Theorem~\ref{thm:main}.

\emph{Step 1. Recover the equations and boundary conditions.}
By Lemmas~\ref{lem:iter-map} and \ref{lem:iter-ctr},
there is a fixed point $W\in\ml X_\de$. Substitute
\eqref{eq:nl-src} into \eqref{eq:iter-eq} with
$\hat W=W$. The definitions \eqref{eq:A-coef} give
\begin{equation}\label{eq:fix-point-id}
 \begin{split}
 &rJ^TH\bigl(
     \ml A_1J\p_rW
       +r^{-1}\ml A_2J\p_\th W
       +\ml A_3J\p_3W+\dot N(W,r)\bigr)\\
 &\qquad=rJ^TH\bigl(\dot N(W,r)-N(W,r)\bigr).
 \end{split}
\end{equation}
Here $J=J(W,r)$, $H=H(\ml U(W,r),r)$, and
$\ml A_i=\ml A_i(\ml U(W,r))$.
By \eqref{eq:J-det} and \eqref{eq:H-det}, $rJ^TH$ is
invertible. Cancelling $\dot N(W,r)$ in
\eqref{eq:fix-point-id} gives
\begin{equation}\label{eq:fix-point-ex}
 \ml A_1J\p_rW
 +r^{-1}\ml A_2J\p_\th W
 +\ml A_3J\p_3W+N(W,r)=0.
\end{equation}
For the map $\ml U(W,r)$ in \eqref{eq:state-rec},
the chain rule \eqref{eq:state-chain-rule} holds. Substitution of
\eqref{eq:N-def} and \eqref{eq:state-chain-rule} into \eqref{eq:fix-point-ex} yields
\begin{equation*}
 \ml A_1(\ml U)\p_r\ml U
 +r^{-1}\ml A_2(\ml U)\p_\th\ml U
 +\ml A_3(\ml U)\p_3\ml U
 +G(\ml U,r)=0.
\end{equation*}
By \eqref{eq:phy-sys}, this is the Euler system
\eqref{eq:euler}. Furthermore, \eqref{eq:W-def} and
\eqref{eq:iter-exit}--\eqref{eq:iter-in} recover the boundary value exactly.
%give
%\begin{equation*}
% \begin{cases}
% U_1-\bU_1=\eps U_1^0,&\text{on }\Ga_0,\\
 %U_2-\bU_2=\eps U_2^1,&\text{on }\Ga_1,\\
 %U_3=\eps U_3^1,&\text{on }\Ga_1,\\
 %B(\ml U)-\bB=\eps B^1,&\text{on }\Ga_1,\\
 %A-\bA=\eps A^1,&\text{on }\Ga_1.
 %\end{cases}
%\end{equation*}
%Thus the Bernoulli value in \eqref{eq:bc-in} is recovered exactly.

\emph{Step 2. Estimate the physical state.}
At the fixed point, \eqref{eq:iter-out} and
\eqref{eq:iter-rad} imply
\begin{equation*}
 \|W\|_{H^4(\Om)}
 +\sum_{j=0}^1\|W|_{\Ga_j}\|_{H^4(\Si)}
 \leq C\eps.
\end{equation*}
The reconstruction satisfies the exact identity
\begin{equation}\label{eq:phy-state-diff}
 \ml U(W,r)-\bar{\ml U}(r)
   =\int_0^1J(tW,r)W\dd t.
\end{equation}
Product and composition estimates applied to
\eqref{eq:phy-state-diff} give
\begin{equation}\label{eq:nl-phy-est}
 \begin{split}
 &\|\ml U-\bar{\ml U}\|_{H^4(\Om)}
   +\sum_{j=0}^1
       \|(\ml U-\bar{\ml U})|_{\Ga_j}\|_{H^4(\Si)}\\
 &\quad\leq C\left(
       \|W\|_{H^4(\Om)}
       +\sum_{j=0}^1\|W|_{\Ga_j}\|_{H^4(\Si)}
             \right)\leq C\eps.
 \end{split}
\end{equation}
This proves \eqref{eq:main-est}. By Sobolev embedding, the strict
background inequalities in \eqref{eq:bg-pos}--\eqref{eq:bg-rad}
also give $p,A>0$, $U_1<0$, and \eqref{eq:rad-sub} for small $\eps$.

\emph{Step 3. Uniqueness in a fixed neighborhood of the background.}
Let $\ml U^{(1)},\ml U^{(2)}$ be two solutions with the same
prescribed data and
\[
 \|\ml U^{(j)}-\bar{\ml U}\|_{H^4(\Om)}
 \leq\de_0,\qquad j=1,2.
\]
Define $W^{(j)}$ by \eqref{eq:W-def}. Smoothness of
\eqref{eq:bern} on the positive-state neighborhood gives
\begin{equation*}
 \|W^{(j)}\|_{H^4(\Om)}
 \leq C_0\de_0,\qquad j=1,2.
\end{equation*}
Take $C_0\de_0\leq\de_*$. Their difference satisfies
\eqref{eq:nl-diff-eq} with
$\hat W^{(j)}=W^{(j)}$ and the homogeneous conditions
\eqref{eq:nl-diff-bc}.
Using \eqref{eq:nl-src-diffBnd},
\eqref{eq:nl-coef-diff}, and \eqref{eq:L2-lin}, we obtain
\begin{equation}\label{eq:uniq-est}
 \begin{split}
 &\|W^{(1)}-W^{(2)}\|_{L^2(\Om)}\\[-1mm]
 &\quad\leq C\left(
        \|W^{(1)}\|_{H^4(\Om)}
       +\|W^{(2)}\|_{H^4(\Om)}\right)
        \|W^{(1)}-W^{(2)}\|_{L^2(\Om)}\\
 &\quad\leq2CC_0\de_0
        \|W^{(1)}-W^{(2)}\|_{L^2(\Om)}.
 \end{split}
\end{equation}
Choose $\de_0$ so that $2CC_0\de_0<1$. Then
$W^{(1)}=W^{(2)}$, and \eqref{eq:state-rec} implies
$\ml U^{(1)}=\ml U^{(2)}$.
%The estimate \eqref{eq:L2-lin} uses the ordinary traces of the competing $H^4$ solutions; no separate $H^4(\Si)$ bound on their traces is needed for this argument. Finally, decrease $\eps_*$ so that \eqref{eq:nl-phy-est} places the constructed solution in this $\de_0$ neighborhood.

The difference equation \eqref{eq:nl-diff-eq} also
gives continuous dependence on the prescribed boundary data.
For two solutions in the $\de_0$ neighborhood, the coefficient and
source estimates in \eqref{eq:uniq-est} are unchanged.
Applying \eqref{eq:L2-lin} and absorbing the source differences as in
\eqref{eq:uniq-est} yields
\begin{equation}\label{eq:nl-cont-dep}
 \begin{split}
 &\|W^{(1)}-W^{(2)}\|_{L^2(\Om)}
  +\sum_{j=0}^1
       \|(W^{(1)}-W^{(2)})|_{\Ga_j}\|_{L^2(\Si)}\\
 &\quad\leq C\left(
       \|(W^{(1)}_1-W^{(2)}_1)|_{\Ga_0}\|_{L^2(\Si)}
       +\sum_{k=2}^5
       \|(W^{(1)}_k-W^{(2)}_k)|_{\Ga_1}\|_{L^2(\Si)}
             \right).
 \end{split}
\end{equation}
%By \eqref{eq:W-def}, the five terms on the right are precisely the differences of the prescribed velocity, Bernoulli, and entropy values.

\emph{Step 4. The sonic surface.}
It remains to establish the results concerning the sonic surface in Theorem~\ref{thm:main}. 
By \eqref{eq:mach}, \eqref{eq:main-est}, and the embedding
$H^4(\Om)\subset C^{2,\al}(\overline\Om)$,
\begin{equation}\label{eq:mach-C2}
 \norm{M^2-\bM^2}{C^{2,\al}(\overline\Om)}\le C\eps.
\end{equation}
By \eqref{eq:bg-mach}, fix $c_0>0$ with
$(\bM^2)'\le-2c_0$ for $r_0\le r\le r_1$.
Equation \eqref{eq:mach-C2} and the strict endpoint inequalities in
\eqref{eq:bg-trans} imply, for small $\eps$,
\begin{equation}\label{eq:son-mono}
 \p_r M^2\le -c_0<0\quad\text{in }\overline\Om,\qquad
 M^2(r_0,\th,x_3)>1>M^2(r_1,\th,x_3)\quad\text{on }\Si.
\end{equation}
For each $(\th,x_3)\in\Si$ there is therefore a unique
$s(\th,x_3)\in(r_0,r_1)$ satisfying
\begin{equation}\label{eq:son-level}
 M^2(s(\th,x_3),\th,x_3)=1.
\end{equation}
Uniqueness gives periodicity in both variables. By \eqref{eq:son-mono},
\[
 \begin{cases}
 M^2(r,\th,x_3)>1,&r_0\le r<s(\th,x_3),\\
 M^2(r,\th,x_3)<1,&s(\th,x_3)<r\le r_1 .
 \end{cases}
\]
Since $\bM^2(\bar r_c)=1$, the mean value
theorem and \eqref{eq:mach-C2} give
\begin{equation}\label{eq:son-dist}
 |s-\bar r_c|
 \le C|\bM^2(s)-\bM^2(\bar r_c)|
 = C|\bM^2(s)-M^2(s,\th,x_3)|\le C\eps.
\end{equation}

The implicit function theorem gives $s\in C^{2,\al}(\Si)$.
For $i,j\in\{\th,3\}$, differentiating \eqref{eq:son-level}
once and twice gives
\begin{align}
 s_i&=-\frac{\p_i M^2}{\p_rM^2},\label{eq:son-1}\\
 s_{ij}&=-\frac{1}{\p_r M^2}
 \bigl(\p_{ij}M^2+(\p_{ri}M^2)s_j
          +(\p_{rj}M^2)s_i+(\p_{rr}M^2)s_i s_j\bigr),
 \label{eq:son-2}
\end{align}
where all derivatives of $M^2$ are evaluated at
$r=s(\th,x_3)$. Since $\p_i\bM^2=0$,
\eqref{eq:mach-C2}, \eqref{eq:son-mono} and \eqref{eq:son-1}
first give $\sup_{\Si}|s_i|\le C\eps$.

Since all tangential derivatives of $\bM^2$ vanish,
\eqref{eq:mach-C2} and the uniform lower bound in
\eqref{eq:son-mono} yield
\begin{equation}\label{eq:son-coeff}
\begin{aligned}
 &\norm{(\p_iM^2)|_{r=s}}{C^{0,\al}(\Si)}
 +\norm{(\p_{ri}M^2)|_{r=s}}{C^{0,\al}(\Si)}
 +\norm{(\p_{ij}M^2)|_{r=s}}{C^{0,\al}(\Si)}
 \le C\eps,\\
 &\norm{(\p_rM^2)^{-1}|_{r=s}}{C^{0,\al}(\Si)}
 +\norm{(\p_{rr}M^2)|_{r=s}}{C^{0,\al}(\Si)}
 \le C,
\end{aligned}
\end{equation}
for $i,j\in\{\th,3\}$. Here we have used the uniform bound
$\sup_{\Si}|s_i|\le C\eps$ to restrict the Hölder estimates
to $r=s(\th,x_3)$.

Writing $\|\cdot\|_{0,\al}$ for the $C^{0,\al}(\Si)$ norm,
we obtain from \eqref{eq:son-1}, \eqref{eq:son-2} and
\eqref{eq:son-coeff} that
\[
 \sum_{i\in\{\th,3\}}\|s_i\|_{0,\al}
 +\sum_{i,j\in\{\th,3\}}\|s_{ij}\|_{0,\al}
 \le C\eps.
\]
Together with \eqref{eq:son-dist}, this proves
\[
 \norm{s-\bar r_c}{C^{2,\al}(\Si)}
 \le C\eps,
\]
as asserted in \eqref{eq:son-est-main}.

In the cylindrical frame, the position on the graph is
$\x=s\bm e_r+x_3\bm e_3$. Its tangent vectors are
\begin{equation}\label{eq:son-tangents}
 \bm T_\th=\p_\th\x=s_\th\bm e_r+s\bm e_\th,\qquad
 \bm T_3=\p_3\x=s_3\bm e_r+\bm e_3 .
\end{equation}
The corresponding unit normal is
\begin{equation}\label{eq:son-normal}
 \n=\frac{\bm e_r-(s_\th/s)\bm e_\th-s_3\bm e_3}{\sqrt{1+(s_\th/s)^2+s_3^2}},
 \qquad \n\cdot\bm e_r>0.
\end{equation}
The velocity in \eqref{eq:vel} is now evaluated on $r=s(\th,x_3)$.
By \eqref{eq:main-est} and \eqref{eq:son-dist}, for $i=1,2,3$,
\[
 |U_i(s,\th,x_3)-\bU_i(\bar r_c)|
 \le |U_i(s,\th,x_3)-\bU_i(s)|
       +\|\bU_i'\|_{L^\infty}|s-\bar r_c|\le C\eps .
\]
Using \eqref{eq:son-est-main} in \eqref{eq:son-tangents}--\eqref{eq:son-normal} gives
\begin{equation}\label{eq:son-nor-vel}
\begin{aligned}
 \u\cdot\n
 &=\frac{U_1-(s_\th/s)U_2-s_3 U_3}
              {\sqrt{1+(s_\th/s)^2+s_3^2}}
   =\bU_1(\bar r_c)+O(\eps)<0,\\
 \u\cdot\bm T_\th
 &=U_1s_\th+sU_2=\bar r_c\bU_2(\bar r_c)+O(\eps)\ne0.
\end{aligned}
\end{equation}
The first relation gives the crossing from the subsonic side to the
supersonic side. The second gives a nonzero tangential velocity at
every sonic point, so all sonic points are nonexceptional in the
terminology of \cite{WengXinYuan2021b}. In particular, since $|\u|=c$
on the graph,
\[
 c^2-(\u\cdot\n)^2=|\u-(\u\cdot\n)\n|^2>0 .
\]
Write $(n_1,n_2,n_3)$ for the cylindrical components of $\n$.
Resolving the momentum equations into the normal and tangential
directions in \eqref{eq:phy-mat} gives
\begin{equation}\label{eq:son-nor-det}
\begin{aligned}
 \det\left(\sum_{i=1}^3 n_i\ml A_i(\ml U)\right)
 &=(\u\cdot\n)^3
   \det\begin{pmatrix}
    \u\cdot\n&1/\rho\\ \rho c^2&\u\cdot\n
   \end{pmatrix}\\
 &=(\u\cdot\n)^3\bigl((\u\cdot\n)^2-c^2\bigr)\ne0.
\end{aligned}
\end{equation}
Thus the sonic surface is noncharacteristic for the full Euler system.

\section{Two other exit conditions}
\label{sec:oth-bc}
We prove Corollaries~\ref{cor:exit-prs} and~\ref{cor:obl-exit}
and then establish Theorem~\ref{thm:oblique-instability}.
The latter is based on linear counterexamples and a limiting
argument for the nonlinear problem.

\subsection{Prescribed pressure at the exit}
\label{ss:prs-exit}
For the pressure condition \eqref{eq:prs-exit}, we verify the exit estimate and use the pressure perturbation as the first unknown in the iteration.
On the homogeneous pressure boundary space $V_4=0$, the flux
\eqref{eq:rad-flux} satisfies
\begin{equation}\label{eq:prs-exit-flux}
 -rV^T\bar H\bar{\ml A}_1V
 =r\mu(-\bU_1)
 \left\{\sum_{i=1}^3V_i^2+K_B(\dB(V))^2+K_AV_5^2\right\}
 \ge C^{-1}|V|^2.
\end{equation}
The entrance conditions are unchanged. In this subsection we use $p-\bp$ as the first component of $W$ and set
\begin{equation}\label{eq:prs-var}
 W=(p-\bp,U_2-\bU_2,U_3,B-\bB,A-\bA)^T.
\end{equation}
The pressure and entropy determine $\rho=(p/A)^{1/\ga}$, and
\begin{equation}\label{eq:prs-rec}
 U_1=-\left\{2B-\frac{2\ga p}{(\ga-1)\rho}
                        -U_2^2-U_3^2\right\}^{1/2}.
\end{equation}
The quantity under the square root is $\bU_1^2>0$ at the background.
Hence the map $\ml U=\ml U(W,r)$ is smooth and its
Jacobian $J=\p_{W}\ml U$ satisfies
\begin{equation}\label{eq:prs-jac-det}
 \det J=-\frac{1}{U_1}\ne0,
 \qquad
 \frac{\p B}{\p\ml U}J=(0,0,0,1,0).
\end{equation}
The prescribed components are $W_1$ on $\Ga_0$ and
$W_2,\ldots,W_5$ on $\Ga_1$.

To verify interior positivity in these variables, define
\begin{equation}\label{eq:prs-N}
 N(W,r)
 =\ml A_1(\ml U(W,r))
     \p_r\ml U(W,r)
     +G(\ml U(W,r),r),
\end{equation}
where the radial derivative is taken with $W$ fixed.
Expanding $\ml L(\bar JW)$ as in \eqref{eq:lin-chg-exp} and using the
background equation, we obtain
\begin{equation}\label{eq:prs-chain-rule}
 N(0,r)=0,
 \qquad
 N_{W}(0,r)
 =\bar{\ml A}_0\bar J
    +\bar{\ml A}_1(\bar J)'.
\end{equation}
Use the principal matrices
$rJ^TH\ml A_1J$,
$J^TH\ml A_2J$, and
$rJ^TH\ml A_3J$, denoted by
$\mr A_1,\mr A_2,
\mr A_3$, and put
$\mr A_0
=rJ^THN_{W}(0,r)$.
The principal matrices are symmetric, and the background volume matrix is
\begin{equation}\label{eq:prs-eng-cong}
 \overline{\mr A}_0
 +\overline{\mr A}_0^T
 -(\overline{\mr A}_1)'
 =\bar J^{\,T}
      \bar{\ml M}\bar J>0.
\end{equation}
Here the derivatives of $\bar J$ cancel by
\eqref{eq:prs-chain-rule}.

At an arbitrary nearby state, a vector $w$ with $w_1=0$ satisfies
$(Jw)_4=0$, and hence
\begin{equation}\label{eq:prs-frz-exit}
 -w^T\mr A_1w
 =r\mu(-U_1)
 \left\{\sum_{i=1}^3(Jw)_i^2+K_Bw_4^2+K_Aw_5^2\right\}
 \ge C^{-1}|w|^2.
\end{equation}
For $w_2=w_3=w_4=w_5=0$, one has
$Jw=(-w_1/(\rho U_1),0,0,w_1,0)^T$, so
\begin{equation}\label{eq:prs-frz-in}
 w^T\mr A_1w
 =\frac{1}{\rho^2U_1^2}\,r\mu U_1
          \left(\frac{1}{c^2}U_1^2-1\right)w_1^2
 \ge C^{-1}|w|^2.
\end{equation}
Nonzero data are handled by substitution and Young's inequality,
as in \eqref{eq:nz-exit-flux} and \eqref{eq:nz-in-flux}.

The transformed source is
\begin{equation}\label{eq:prs-nl-src}
 F(W,r)
 =rJ^TH
   \left\{N_{W}(0,r)W
                         -N(W,r)\right\}.
\end{equation}
It has no constant or linear term at zero and satisfies the same
quadratic and difference estimates as in Lemma~\ref{lem:nl-src}.
The radial matrix is invertible, the volume and boundary forms are
positive, and the boundary spaces are fixed component spaces.
Consequently, the differentiated estimates and projected construction
in Subsection~\ref{ss:lin-solv} apply, followed by the
iteration in Subsection~\ref{ss:nl-iter}.
The sonic-surface conclusions follow from the argument
at the end of section~\ref{ss:nl-iter}.

\subsection{An oblique velocity condition at the exit}
\label{ss:obl-exit}
For Corollary~\ref{cor:obl-exit}, we must determine when the exit boundary form is strictly positive
on the homogeneous space
\begin{equation}\label{eq:obl-lin-exit}
 V_1+l_2V_2+l_3V_3=0.
\end{equation}
The constants $K_B,K_A$ in \eqref{eq:H} may be enlarged in this
subsection. Enlarging them preserves the interior estimate in
\eqref{eq:pos-full}.

\begin{lemma}\label{lem:obl-flux}
There are positive constants $K_B,K_A$ for which
\begin{equation}\label{eq:obl-flux-pos}
 -rV^T\bar H\bar{\ml A}_1V\ge c_0|V|^2,
 \qquad V_1+l_2V_2+l_3V_3=0,\qquad r=r_0,
\end{equation}
with $c_0>0$, if and only if \eqref{eq:obl-adm} holds.
The constants $K_B,K_A$ may be chosen above any fixed lower bounds.
\end{lemma}

\begin{proof}
All background quantities in this proof are evaluated at $r_0$.
The boundary condition and \eqref{eq:lin-B} give
\begin{equation}\label{eq:obl-elim}
 \begin{cases}
 V_1=-l_2V_2-l_3V_3,\\[1mm]
 \displaystyle
 \frac{1}{\brho}V_4
 =\dB(V)-\frac{1}{\ga-1}\brho^{\ga-1}V_5
  +(\bU_1l_2-\bU_2)V_2+\bU_1l_3V_3.
 \end{cases}
\end{equation}
First set $\dB(V)=V_5=0$. Substitution into
\eqref{eq:rad-flux} yields
\begin{equation}\label{eq:obl-red-flux}
 -rV^T\bar H\bar{\ml A}_1V
 =r\mu(-\bU_1)\ml Q_l(V_2,V_3),
\end{equation}
where direct expansion gives
\begin{equation}\label{eq:obl-Q-exp}
\begin{split}
 \ml Q_l(V_2,V_3)={}&
 \lrb{1+\bM_2^2
 +\frac{1}{\bM_1}\,2(1-\bM_1^2)\bM_2l_2
 -(1-\bM_1^2)l_2^2 }V_2^2\\
 &+2(1-\bM_1^2)
       \left(\frac{1}{\bM_1}\bM_2-l_2\right)l_3V_2V_3
 +\lrb{1-(1-\bM_1^2)l_3^2 }V_3^2.
\end{split}
\end{equation}
Completing the square gives the more useful expression
\begin{equation}\label{eq:obl-Q-sq}
\begin{split}
 \ml Q_l(V_2,V_3)={}&
 \frac{\bM_1^2+\bM_2^2}{\bM_1^2}V_2^2+V_3^2
 -(1-\bM_1^2)
 \lrb{\left(l_2-\frac{\bM_2}{\bM_1}\right)V_2+l_3V_3 }^2.
\end{split}
\end{equation}
By the weighted Cauchy inequality,
\begin{equation}\label{eq:obl-cauchy}
\begin{split}
 &\lrb{\lrb{l_2-\frac{\bM_2}{\bM_1} }V_2+l_3V_3 }^2
\le \lrb{\frac{(\bM_1l_2-\bM_2)^2}{\bM_1^2+\bM_2^2}
                 +l_3^2 }\lrb{\frac{\bM_1^2+\bM_2^2}{\bM_1^2}V_2^2+V_3^2 }.
\end{split}
\end{equation}
Thus \eqref{eq:obl-adm} implies
\begin{equation}\label{eq:obl-Q-pos}
 \ml Q_l(V_2,V_3)\ge c_0(V_2^2+V_3^2)
\end{equation}
for some $c_0>0$.
Conversely, equality holds in \eqref{eq:obl-cauchy} for
\begin{equation}\label{eq:obl-bad-vec}
 (V_2,V_3)=
 \left(\frac{\bM_1l_2-\bM_2}{\bM_1^2+\bM_2^2}
          \bM_1,\ l_3\right).
\end{equation}
If \eqref{eq:obl-adm} fails, this vector is nonzero and
\eqref{eq:obl-Q-sq} is nonpositive. Choosing $V_1,V_4$ by
\eqref{eq:obl-elim} with $\dB(V)=V_5=0$ proves that
\eqref{eq:obl-flux-pos} is impossible for any $K_B,K_A$.

It remains to include $\dB(V)$ and $V_5$. The same substitution,
without setting them to zero, gives
\begin{equation}\label{eq:obl-full-exp}
\begin{split}
 -rV^T\bar H\bar{\ml A}_1V
 =&r\mu(-\bU_1)\Bigg\{\ml Q_l(V_2,V_3)
       +K_B(\dB(V))^2+K_AV_5^2
 +\frac{1}{\bc^2}
   \left(\dB(V)-\frac{\brho^{\ga-1}V_5}{\ga-1}\right)^2\\
 &-2\left(\dB(V)-\frac{\brho^{\ga-1}V_5}{\ga-1}\right)
 \lrb{\left(\frac{\bU_2}{\bc^2}
        +l_2\frac{1-\bM_1^2}{\bU_1}\right)V_2
 +\frac{1-\bM_1^2}{\bU_1}l_3V_3 }\Bigg\}.
\end{split}
\end{equation}
For fixed $l_2,l_3$, Young's inequality bounds the absolute value of
the last product by
\begin{equation}\label{eq:obl-cross-bnd}
 \frac{c_0}{2}(V_2^2+V_3^2)
       +C_0\bigl((\dB(V))^2+V_5^2\bigr).
\end{equation}
Choose $K_B,K_A\ge C_0+1$, also above the values required in
\eqref{eq:trsp-const}. Equations
\eqref{eq:obl-Q-pos}--\eqref{eq:obl-cross-bnd} then
control $V_2,V_3,\dB(V),V_5$ by the exit flux.
The identities \eqref{eq:obl-elim} also control $V_1,V_4$.
This proves \eqref{eq:obl-flux-pos}.
\end{proof}

Assume \eqref{eq:obl-adm} and choose $K_B,K_A$ as in Lemma~\ref{lem:obl-flux}. The weight $\mu$
is unchanged. The volume positivity in \eqref{eq:pos-full} is
preserved, since the additional Bernoulli and entropy contributions
have positive coefficients. At the entrance, the homogeneous values
$V_2=V_3=\dB(V)=V_5=0$ still give \eqref{eq:outer-flux}.
For nonzero exit data, write
\begin{equation}\label{eq:obl-nz-dec}
 V=(-l_2V_2-l_3V_3,V_2,V_3,V_4,V_5)^T
                    +(V_1^0,0,0,0,0)^T.
\end{equation}
The flux is a bounded quadratic form, so Lemma~\ref{lem:obl-flux}
and Young's inequality give
\begin{equation}\label{eq:obl-nz-flux}
 -rV^T\bar H\bar{\ml A}_1V
 \ge c_0|V|^2-C|V_1^0|^2.
\end{equation}
Here and in the rest of this subsection, the constants may also
depend on $l_2,l_3$. Thus the basic linear estimate includes the new
exit condition.

Returning to the variables $W$ of \eqref{eq:W-def}, set
\begin{equation}\label{eq:obl-Z}
 Z_1=W_1+l_2W_2+l_3W_3,
 \qquad Z_j=W_j,\quad j=2,3,4,5.
\end{equation}
Then $W=T_lZ$, where the constant invertible matrix is
\begin{equation}\label{eq:obl-T}
 T_l=
 \begin{pmatrix}
 1&-l_2&-l_3&0&0\\
 0&1&0&0&0\\
 0&0&1&0&0\\
 0&0&0&1&0\\
 0&0&0&0&1
 \end{pmatrix}.
\end{equation}
The exact boundary conditions become
\begin{equation}\label{eq:obl-Z-bc}
 \begin{cases}
 Z_1=\eps U_1^0,&\text{on }\Ga_0,\\
 (Z_2,Z_3,Z_4,Z_5)=\eps(U_2^1,U_3^1,B^1,A^1),&\text{on }\Ga_1.
 \end{cases}
\end{equation}
In the equations for $W$, substitute $W=T_lZ$ and multiply by $T_l^T$.
The new coefficients and source are
\begin{equation}\label{eq:obl-trf}
 \mr A_i^l(Z,r)=T_l^T\mr A_i(T_lZ,r)T_l,
 \quad i=0,1,2,3,
 \qquad F^l(Z,r)=T_l^TF(T_lZ,r).
\end{equation}
The principal matrices remain symmetric. Since $T_l$ is constant,
the background volume matrix satisfies
\begin{equation}\label{eq:obl-vol-cong}
 \overline{\mr A}_0^l+(\overline{\mr A}_0^l)^T
       -(\overline{\mr A}_1^l)'
 =T_l^T\left\{\bar{\mr A}_0+\bar{\mr A}_0^T
                   -\bar{\mr A}_1'\right\}T_l>0.
\end{equation}
The exit and entrance inequalities hold on the fixed spaces
$Z_1=0$ and $Z_2=Z_3=Z_4=Z_5=0$, respectively. They persist for
small $H^4$ inputs by continuity of the coefficients. The radial
matrix remains invertible, and the constant matrix $T_l$ commutes
with every tangential derivative and Fourier projection.

The proof of Proposition~\ref{prop:lin} therefore gives
\eqref{eq:H4-lin} for the transformed linear problem.
By \eqref{eq:obl-trf}, $F^l$ inherits the estimates
\eqref{eq:nl-src-H4} and \eqref{eq:nl-src-diffBnd}.
The self-mapping and contraction estimates
\eqref{eq:iter-self-map} and \eqref{eq:nl-ctr} now give
existence and local uniqueness for \eqref{eq:obl-exit}. The norms of $W$ and
$Z$ are equivalent, with constants depending on $l_2,l_3$; converting
back to $\ml U$ gives \eqref{eq:main-est}.
The sonic-surface conclusions follow from the argument
at the end of section~\ref{ss:nl-iter}.

\subsection{Linear counterexamples and failure of nonlinear structural stability}
\label{ss:lin-nonuniq}

We keep the background flow and the entrance fixed and choose an exit
in the supersonic region. The following proposition shows that both
uniqueness and solvability can fail for the linearized problem.

\begin{proposition}\label{prop:lin-nonuniq}
Fix a background satisfying Lemma~\ref{lem:bg}, with outer radius
$r_1$ and sonic radius $\bar r_c$. In any nonempty open interval
strictly inside its supersonic region, one can choose a new inner radius
$r_0$ such that on the resulting annulus $\ml L V=0$ has a
nonzero smooth periodic solution $V^*$ satisfying
\begin{equation}\label{eq:ker-bc}
 \begin{cases}
 V_2=V_3=V_5=\dB(V)=0,&r=r_1,\\
 V_1+l_2V_2+l_3V_3=0,&r=r_0,
 \end{cases}
\end{equation}
where
\begin{equation}\label{eq:ker-coef}
 l_2=-\frac{\bM_1(r_0)\bM_2(r_0)}{1-\bM_1^2(r_0)},
 \qquad l_3=0.
\end{equation}
This pair does not satisfy \eqref{eq:obl-adm}. 
For the same radius and coefficients, the problem $\ml L V=0$
with zero entrance data admits no solution in $H^1(\Om)^5$
for certain arbitrarily small smooth periodic exit data.
\end{proposition}

The homogeneous conditions in \eqref{eq:ker-bc} are the linearization
of the unperturbed entrance data
\begin{equation}\label{eq:ker-orig-in}
 (U_2,U_3,B,A)|_{r=r_1}=(\bU_2(r_1),0,\bB,\bA)
\end{equation}
and the oblique exit data
\begin{equation}\label{eq:ker-orig-exit}
 U_1+l_2U_2+l_3U_3
 =\bU_1(r_0)+l_2\bU_2(r_0)
 \qquad\text{at }r=r_0.
\end{equation}

\begin{proof}
\emph{Step 1. Reduce the homogeneous linearized equations.}
The background is irrotational because $(r\bU_2)'=0$ and its other
velocity components depend only on $r$, with $\bU_3=0$.
For a function $\phi(r,\th)$ independent of $x_3$, set
\begin{equation}\label{eq:ker-pot-state}
 V_1=\p_r\phi,\,
V_2=\frac{1}{r}\p_\th\phi,\,
 V_3=0,\,
 V_4=-\brho\left(\bU_1\p_r\phi
                       +\frac{1}{r}\bU_2\p_\th\phi\right),\,
 V_5=0.
\end{equation}
Then \eqref{eq:lin-B} gives $\dB(V)=0$.
Since the velocity perturbation is also irrotational, the linearized
momentum equations follow by differentiating the Bernoulli relation.
The entropy equation is satisfied as well. The density perturbation is
$\dot\rho(V)=\bc^{-2}V_4$, and substitution into the linearized
mass equation gives
\begin{equation}\label{eq:ker-pot-eq}
\begin{split}
 &\p_r\left\{
 r\brho(1-\bM_1^2)\p_r\phi
       -\brho\bM_1\bM_2\p_\th\phi\right\}
 +\p_\th\left\{
 -\brho\bM_1\bM_2\p_r\phi
       +\frac{1}{r}\brho(1-\bM_2^2)\p_\th\phi\right\}=0.
\end{split}
\end{equation}
Together with the entropy equation, this is equivalent to the
linearized pressure equation. Thus, for perturbations of the form
\eqref{eq:ker-pot-state}, $\ml L V=0$ is equivalent to
\eqref{eq:ker-pot-eq}.
For these perturbations the radial mass flux satisfies
\[
 \dot{(\rho U_1)}(V)
 =\brho V_1+\bU_1\dot\rho(V)
 =\brho\bigl((1-\bM_1^2)V_1-\bM_1\bM_2V_2\bigr).
\]
Thus the coefficient in \eqref{eq:ker-coef} makes the homogeneous exit
condition equivalent to zero perturbation of the radial mass flux.

\emph{Step 2. Separate the angular variable.}
To remove the angular derivative from the radial flux in
\eqref{eq:ker-pot-eq}, shift the angular coordinate by $f(r)$, where
\begin{equation}\label{eq:ker-ang-shift}
 f'(r)=\frac{1}{r}\frac{1}{1-\bM_1^2(r)}
                  \bM_1(r)\bM_2(r),
 \qquad f(r_1)=0.
\end{equation}
With this choice, the exit coefficient in \eqref{eq:ker-coef}
is $l_2=-r_0f'(r_0)$. For an integer $k\ge1$, take
\begin{equation}\label{eq:ker-mode}
 \phi(r,\th)=X_k(r)\cos\bigl(k(\th+f(r))\bigr).
\end{equation}
Its two derivatives are
\begin{equation}\label{eq:ker-mode-der}
 \begin{cases}
 \p_r\phi=X_k'\cos\bigl(k(\th+f)\bigr)
                  -kf'X_k\sin\bigl(k(\th+f)\bigr),\\
 \p_\th\phi=-kX_k\sin\bigl(k(\th+f)\bigr).
 \end{cases}
\end{equation}
By \eqref{eq:ker-ang-shift}, the first flux in
\eqref{eq:ker-pot-eq} reduces to
\begin{equation}\label{eq:ker-rad-flux}
 r\brho(1-\bM_1^2)X_k'
                         \cos\bigl(k(\th+f)\bigr).
\end{equation}
The second flux becomes
\begin{equation}\label{eq:ker-ang-flux}
\begin{split}
 &-\brho\bM_1\bM_2X_k'
                          \cos\bigl(k(\th+f)\bigr)
-k\frac{1}{r}\frac{1}{1-\bM_1^2}
       \brho(1-\bM^2)X_k\sin\bigl(k(\th+f)\bigr).
\end{split}
\end{equation}
After differentiation, the terms containing $X_k'\sin(k(\th+f))$
cancel. Thus \eqref{eq:ker-pot-eq} holds provided
\begin{equation}\label{eq:ker-mode-ode}
 (\mk a X_k')'-k^2\mk bX_k=0,
\end{equation}
where, only in this proof,
\begin{equation}\label{eq:ker-mode-coef}
 \mk a=r\brho(1-\bM_1^2)>0,
 \qquad
 \mk b=\frac{1}{r}\frac{1}{1-\bM_1^2}
                         \brho(1-\bM^2).
\end{equation}
At the sonic radius $\mk b$ vanishes but $\mk a$ stays positive, so
the radial equation is regular there.
Take the initial values
\begin{equation}\label{eq:ker-mode-in}
 X_k(r_1)=0,\qquad X_k'(r_1)=1.
\end{equation}
The ordinary differential equation has a unique smooth nonzero solution.
The first condition ensures $V_2(r_1,\th)=0$; the second merely
normalizes a nonzero solution and is not an additional boundary
condition in \eqref{eq:ker-bc}. The other three entrance
conditions already follow from \eqref{eq:ker-pot-state}.

\emph{Step 3. Choose the inner radius in the supersonic region.}
Fix a closed interval $I$ of positive length inside the prescribed
open supersonic interval. There $\mk b<0$. Put
\begin{equation}\label{eq:ker-Y}
 Y_k=\frac{1}{k}\mk a X_k'.
\end{equation}
Then
\begin{equation}\label{eq:ker-phase-sys}
 X_k'=\frac{1}{\mk a}kY_k,
 \qquad Y_k'=k\mk bX_k.
\end{equation}
The pair $(X_k,Y_k)$ never vanishes simultaneously, by uniqueness
for the ordinary differential equation. Hence on $I$ write
$X_k=R_k\sin\vartheta_k$, $Y_k=R_k\cos\vartheta_k$, where
$R_k>0$ and the phase is continuous. Direct differentiation gives
\begin{equation}\label{eq:ker-phase-grow}
\begin{split}
 \vartheta_k'
 &=\frac{1}{X_k^2+Y_k^2}(X_k'Y_k-X_kY_k')
 =k\left(\frac{1}{\mk a}\cos^2\vartheta_k
                           -\mk b\sin^2\vartheta_k\right)\\
 &\ge k\min_I\left\{\frac{1}{\mk a},-\mk b\right\}>0.
\end{split}
\end{equation}
Set $c_0=\min_{r\in I}\min\{1/\mk a(r),-\mk b(r)\}>0$. Since $I$ has
positive length, we may take an integer $k$ with $k c_0|I|>\pi$.
By \eqref{eq:ker-phase-grow}, $\vartheta_k$ then increases by more
than $\pi$ on $I$, so $\cos\vartheta_k$ vanishes at an interior point
$r_0$. Thus $Y_k(r_0)=0$ and
\begin{equation}\label{eq:ker-crit-point}
 X_k'(r_0)=0.
\end{equation}

\emph{Step 4. Verify the exit condition and the excluded coefficient.}
For $l_3=0$, \eqref{eq:ker-mode-der} gives
\begin{equation}\label{eq:ker-exit-ver}
\begin{split}
 V_1+l_2V_2={}&X_k'\cos\bigl(k(\th+f)\bigr)
 -k\left(f'+\frac{1}{r} l_2\right)
                     X_k\sin\bigl(k(\th+f)\bigr).
\end{split}
\end{equation}
The first term vanishes at $r_0$ by
\eqref{eq:ker-crit-point}; the second vanishes by
\eqref{eq:ker-coef} and \eqref{eq:ker-ang-shift}.
By \eqref{eq:ker-pot-state} and \eqref{eq:ker-mode-der}, the solution
$V^*$ has components
\begin{equation}\label{eq:ker-explicit-state}
 \begin{cases}
 V_1^*=X_k'\cos\bigl(k(\th+f)\bigr)-kf'X_k\sin\bigl(k(\th+f)\bigr),\\
 V_2^*=-\dfrac{k}{r}X_k\sin\bigl(k(\th+f)\bigr),\qquad V_3^*=0,\\
 V_4^*=-\brho(\bU_1V_1^*+\bU_2V_2^*),\qquad V_5^*=0.
 \end{cases}
\end{equation}
At $r_1$, \eqref{eq:ker-mode-in} gives $V_1^*=\cos(k\th)$ and
$V_4^*=-\brho(r_1)\bU_1(r_1)\cos(k\th)$. Moreover,
$X_k(r_0)\ne0$ by \eqref{eq:ker-crit-point} and uniqueness for
\eqref{eq:ker-mode-ode}, so $V_2^*(r_0,\cdot)\not\equiv0$.
Thus $V_1^*,V_2^*,V_4^*$ are all nontrivial and $V_3^*=V_5^*=0$.
The solution satisfies \eqref{eq:ker-bc} and, being independent of
$x_3$, is periodic for every axial period $L$.

Finally, with all Mach numbers now evaluated at $r_0$, substitution
of \eqref{eq:ker-coef} gives
\begin{equation}\label{eq:ker-out-ell}
\begin{split}
 (1-\bM_1^2)
 \left(\frac{(\bM_1l_2-\bM_2)^2}{\bM_1^2+\bM_2^2}
          +l_3^2\right)
%&=\frac{1}{(1-\bM_1^2)(\bM_1^2+\bM_2^2)}\bM_2^2\\
 &=1+\frac{\bM_1^2+\bM_2^2-1}{(1-\bM_1^2)(\bM_1^2+\bM_2^2)}
          \bM_1^2>1.
\end{split}
\end{equation}
This uses $0<\bM_1^2<1<\bM_1^2+\bM_2^2$.

\emph{Step 5. A small exit datum for which there is no solution.}
Fix $r_0,l_2,l_3$ and $k$ as above. For any $H^1$ periodic solution
of $\ml L V=0$ with homogeneous entrance data, set
\begin{equation}\label{eq:ker-fourier-def}
 \hat V_j(r)=\frac{1}{2\pi L}\int_0^L\!\int_0^{2\pi}
 V_j(r,\th,x_3)e^{-\mathrm{i}k\th}\dd\th\dd x_3,
 \qquad j=1,\ldots,5,
\end{equation}
where $\mathrm{i}^2=-1$. Write $\hat V=(\hat V_1,\ldots,\hat V_5)^T$
and define $\hat V^*=(\hat V_1^*,\ldots,\hat V_5^*)^T$ by
\eqref{eq:ker-fourier-def} with $V^*$ in place of $V$.
By periodicity, taking this Fourier coefficient of $\ml L V=0$ gives
\begin{equation}\label{eq:ker-fourier-ivp}
 \bar{\ml A}_1\hat V'
 +\left(\frac{\mathrm{i}k}{r}\bar{\ml A}_2+\bar{\ml A}_0\right)\hat V=0.
\end{equation}
The same equation holds for $\hat V^*$. The entrance conditions in
\eqref{eq:ker-bc} and the identity \eqref{eq:lin-B} give
\[
 \hat V(r_1)=\hat V_1(r_1)
 \bigl(1,0,0,-\brho(r_1)\bU_1(r_1),0\bigr)^T.
\]
This identity also holds for $\hat V^*$, with $\hat V_1^*(r_1)=1/2$
by \eqref{eq:ker-mode-in} and \eqref{eq:ker-explicit-state}.
Since $\bar{\ml A}_1$ is invertible,
the Fourier coefficients satisfy a regular ordinary differential
equation, and uniqueness for \eqref{eq:ker-fourier-ivp} yields
\[
 \hat V(r)=2\hat V_1(r_1)\hat V^*(r),\qquad r_0\le r\le r_1.
\]
Thus \eqref{eq:ker-bc} gives
\begin{equation}\label{eq:ker-zero-trace}
 \hat V_1(r_0)+l_2\hat V_2(r_0)
 =2\hat V_1(r_1)\bigl(\hat V_1^*(r_0)+l_2\hat V_2^*(r_0)\bigr)=0.
\end{equation}
For the exit datum $\eta\cos(k\th)$, \eqref{eq:ker-fourier-def} instead gives
\[
 \hat V_1(r_0)+l_2\hat V_2(r_0)
 =\frac{\eta}{2\pi}\int_0^{2\pi}\cos(k\th)e^{-\mathrm{i}k\th}\dd\th
 =\frac{\eta}{2}.
\]
This contradicts \eqref{eq:ker-zero-trace} for every real $\eta\ne0$.
\end{proof}

The first counterexample shows the failure of uniqueness.
The second shows the failure of existence even for arbitrarily small
exit data. Thus, for these oblique exit velocity conditions, even the
linearized problem is ill-posed. Building on this counterexample, we proceed to derive the nonlinear instability.

\begin{proof}[Proof of Theorem~\ref{thm:oblique-instability}]
Fix the radius and coefficients constructed in
Proposition~\ref{prop:lin-nonuniq}. The second counterexample
uses the exit datum $U_1^0=\eta\cos(k\th)$.
Choose $\eta\ne0$ such that
$\norm{\eta\cos(k\th)}{H^4(\Si)}\le1$.

Suppose, to the contrary, that along a sequence
$\eps\to0^+$, the Euler system admits solutions
$\ml U^\eps$ satisfying
\[
 \begin{cases}
 (U_2^\eps,U_3^\eps,B^\eps,A^\eps)
 =(\bU_2(r_1),0,\bB,\bA),&\text{on }\Ga_1,\\
 U_1^\eps+l_2U_2^\eps
 =\bU_1(r_0)+l_2\bU_2(r_0)+\eps\eta\cos(k\th),
 &\text{on }\Ga_0,
 \end{cases}
\]
and
\[
 \norm{\ml U^\eps-\bar{\ml U}}{H^4(\Om)}\le C\eps
\]
with a constant independent of $\eps$.
Set $V^\eps=\ml U^\eps-\bar{\ml U}$. Since $V^\eps/\eps$ is bounded in
$H^4(\Om)$, we may pass to a subsequence such that
\[
 V^\eps/\eps\rightharpoonup V
 \quad\text{in }H^4(\Om),\qquad
 V^\eps/\eps\to V
 \quad\text{in }H^3(\Om).
\]
By \eqref{eq:nl-phy-mat}, \eqref{eq:nl-phy-srcBnd} and Sobolev embedding,
\[
 \norm{\ml L V^\eps}{L^2(\Om)}\le C\eps^2.
\]
Dividing by $\eps$ and passing to the limit yields
\[
 \ml L V=0\qquad\text{in }\Om.
\]
On $\Ga_1$, the Bernoulli condition and the expansion
\eqref{eq:B-exp} give
\[
 \dB(V^\eps/\eps)=O(|V^\eps|^2/\eps)\to0,
\]
where the convergence is uniform by the $H^4$ bound.
Passing to the limit in the boundary conditions, we obtain
\[
 \begin{cases}
 V_2=V_3=V_5=\dB(V)=0,&\text{on }\Ga_1,\\
 V_1+l_2V_2=\eta\cos(k\th),&\text{on }\Ga_0.
 \end{cases}
\]
This contradicts the second conclusion of
Proposition~\ref{prop:lin-nonuniq}. Hence no such sequence
of nonlinear solutions exists, proving
Theorem~\ref{thm:oblique-instability}.
\end{proof}

{\bf Acknowledgment.} Weng is supported by National Natural Science Foundation of China (Grants No. 12571240, 12221001). Yang is supported by the National Natural Science Foundation of China under grant 12601414.  The authors used AI-assisted tools, principally ChatGPT, for brainstorming and manuscript editing. AI output was not treated as a mathematical authority. The authors independently worked and verified all theorem statements, proofs, calculations, constants, citations, and final prose, and take full responsibility for the contents of the paper.
	
{\bf Data Availability Statement.} No data, models or code were generated or used during the study.

\end{document}